\documentclass{amsart}
\usepackage{marktext}
\newtheorem{theorem}{Theorem}[section]
\newtheorem{proposition}[theorem]{Proposition}
\newtheorem{corollary}[theorem]{Corollary}

\newtheorem{lemma}[theorem]{Lemma}
\newtheorem{remark}[theorem]{Remark}
\usepackage{svmacro}
\usepackage{parskip}
\makeatletter
\renewcommand\paragraph{\@startsection{paragraph}{4}%
  \z@                                  %
  {.5\linespacing\@plus.7\linespacing}%
  {-.5em}%
{\normalfont\bfseries}}              %
\makeatother
\patchcmd{\section}{\bfseries\large}{\scshape\centering}{}{}
\renewcommand{\leq}{\le}
\renewcommand{\geq}{\ge}
\hypersetup{colorlinks=false}
\usepackage{graphicx}
\usepackage[style=numeric, sorting=nyt, backend=biber, maxbibnames=99,
isbn=false, url=false]{biblatex}
\DeclareBibliographyAlias{preprint}{online}
\AtEveryBibitem{\clearlist{language}\clearfield{note}}
\AtBeginBibliography{\setlength{\emergencystretch}{2em}}

\newcommand{\Id}{\mathrm{Id}}

\newcommand{\ip}[2]{\left\langle #1,#2\right\rangle}

\newcommand{\restartsteps}[1][0]{\setcounter{SVStep}{#1}}
\renewcommand{\step}[1][\relax]{\smallskip\par\noindent\stepcounter{SVStep}{\bf
Step \arabic{SVStep}: \ifx#1\relax\relax\else#1.\fi}}
\providecommand{\cB}{\mathcal{B}}
\providecommand{\cD}{\mathcal{D}}
\newcommand{\cH}{\mathcal{H}}
\newcommand{\cI}{\mathcal{I}}
\providecommand{\cK}{\mathcal{K}}
\providecommand{\cL}{\mathcal{L}}
\providecommand{\cM}{\mathcal{M}}
\newcommand{\cO}{\mathcal{O}}
\newcommand{\cS}{\mathcal{S}}
\newcommand{\cT}{\mathcal{T}}
\newcommand{\fK}{\mathfrak{K}}
\newcommand{\fS}{\mathfrak{S}}
\makeatletter
\renewcommand\paragraph{\@startsection{paragraph}{4}%
  \z@                                  %
  {.5\linespacing\@plus.7\linespacing}%
  {-.5em}%
{\normalfont\bfseries}}              %
\makeatother

\title[Sharp stationary diffusion approximation]{Sharp stationary
  advection-diffusion approximation for kinetic Langevin dynamics in
arbitrary dimension}

\author[Mori]{Yoichiro Mori}
\address[Mori]{Department of Mathematics, Department of Biology,
University of Pennsylvania, Philadelphia PA, USA}
\email{y1mori@sas.upenn.edu}
\author[Sintavanuruk]{Chanoknun Sintavanuruk}
\address[Sintavanuruk]{Department of Mathematics, University of
Pennsylvania, Philadelphia PA, USA}
\address{Department of Physiology, Faculty of Medicine Siriraj
Hospital, Mahidol University, Bangkok, Thailand}
\email{aidensin@sas.upenn.edu}
\author[Van]{Truong-Son P. Van}
\address[Van]{Ho Chi Minh University of Technology, Vietnam National
University Ho Chi Minh, Ho Chi Minh City, Vietnam}
\email{truongson.vanp@gmail.com}

\date{\today}

\subjclass[2020]{Primary 35Q84;
Secondary 35B25, 35B40, 35Q49, 60J60}
\keywords{Kinetic Fokker--Planck equation,
  Langevin dynamics, diffusion approximation,
  invariant measures, inertial particles,
preferential concentration, singular perturbations}
\begin{document}

\begin{abstract}
  We study the stationary distribution of inertial particles governed by
  Langevin dynamics in a smooth divergence-free background flow on the
  torus in arbitrary dimension. We consider a distinguished asymptotic
  regime in which the dimensionless velocity relaxation time $\eps$ is
  small and the competing effects of inertia and diffusion may lead to
  particle clustering.
  We prove that the stationary phase-space density differs by
  $\cO(\eps)$ in a Gaussian-weighted $L^2$ norm from the
  product of a local Maxwellian and the stationary density of a
  well-known acceleration-corrected advection--diffusion approximation.
  This rate is sharp for every nonconstant background flow.
  As $\eps$ tends to zero, the spatial marginal converges strongly in $H^1$ to a
  limiting density characterized by a weak elliptic equation on the space
  of first integrals of the background flow. We also characterize the
  rate of convergence to this limiting density. Finally, we obtain a
  necessary and sufficient condition for the limiting density to be
  spatially non-uniform and exhibit families of background flows for
  which particle clustering persists even in the limit of vanishing
  inertia.
\end{abstract}

\maketitle

\section{Introduction}

\subsection{Inertial particle transport and the averaging regime}

An incompressible flow preserves a uniform distribution of passive
tracers. Particles with inertia, however, lag behind the surrounding
fluid as it accelerates. Heavy particles tend to concentrate in regions
of high strain and low vorticity, a phenomenon of interest in aerosol
transport, cloud physics, and particle
dispersion~\cite{Maxey1987,SquiresEaton1991,EatonFessler1994,ShawPARTICLETURBULENCEINTERACTIONS2003,BecGustavssonMehlig2024}.
Even a small lag can have a substantial cumulative effect, as early
studies of particle motion in cellular flows
illustrate~\cite{MaxeyCorrsin1986,MaxeyCellular1987}. Without
molecular diffusion, inertial particles can form
fractal clusters in turbulent and random
flows~\cite{BalkovskyFalkovichFouxon2001,Bec2003,BecGustavssonMehlig2024}.

We study the stationary distribution when inertia and diffusion are both
small and compete on the same time scale. How accurately can an
advection--diffusion equation with a small correction to the drift
describe the stationary distribution of the kinetic model? As inertia
and diffusion vanish together, which spatial density is selected, and
when does particle clustering persist? The first question concerns the
error of an approximation that depends on the relaxation time. The
second concerns convergence to a fixed limiting profile.

We consider a particle subject to linear drag relative to a prescribed
steady flow and to a random force. This simplified model retains the
dominant drag force on a heavy particle~\cite{MaxeyRiley1983,Maxey1987}.
To describe the scaling, let $L_*$ and $b_*$ be a characteristic length
and speed of the flow, and let $T_*=L_*/b_*$ be the advection time.
Let $\tau_p$ be the relaxation time of the particle velocity and
$\kappa$ the long-time spatial diffusivity of the particle in a fluid
at rest. The corresponding diffusion time over a distance $L_*$ is
$T_D=L_*^2/\kappa$. The \emph{Stokes number} and the \emph{P\'eclet
number} are the ratios
\[
  \mathrm{St}=\frac{\tau_p}{T_*}=\frac{\tau_p b_*}{L_*},
  \qquad
  \mathrm{Pe}=\frac{T_D}{T_*}=\frac{b_*L_*}{\kappa}.
\]
Thus $\mathrm{St}\ll1$ means that the particle velocity relaxes rapidly
on the advection time scale, while $\mathrm{Pe}\gg1$ means that
diffusion takes many advection times to move a particle a distance
comparable to $L_*$.

To see how these numbers enter the equations, write the dimensional
Langevin system for a background velocity $B$ as
\[
  dX_t=V_t\,dt,\qquad
  \tau_p\,dV_t=\bigl(B(X_t)-V_t\bigr)\,dt+\sqrt{2\kappa}\,dW_t,
\]
where $W_t$ is standard $n$-dimensional Brownian motion. In the notation
of~\cite{MoriSintavanurukVanErrorAnalysis2025}, a particle of mass $m$
with drag coefficient $\gamma$ and random force of amplitude $\sqrt{2D}$
has $\tau_p=m/\gamma$ and $\kappa=D/\gamma^2$. Indeed, when $B=0$,
$d(X_t+\tau_p V_t)=\sqrt{2\kappa}\,dW_t$. Since the velocity variance
stays bounded, each component of the displacement has asymptotic
variance $2\kappa t$. Measuring length, velocity and time in units of $L_*,b_*$
and $T_*$, respectively, gives the dimensionless equations
\[
  dX_t=V_t\,dt,\qquad
  \mathrm{St}\,dV_t=\bigl(b(X_t)-V_t\bigr)\,dt
  +\sqrt{2/\mathrm{Pe}}\,dW_t,
\]
where $b(x)=B(L_*x)/b_*$ and we have reused the symbols for the rescaled
processes.

As we explain below, the inertial correction to the drift is of order
$\mathrm{St}$, while the dimensionless spatial diffusivity is
$\mathrm{Pe}^{-1}$. The two effects are comparable when
$\mathrm{St}\,\mathrm{Pe}$ stays bounded above and away from zero as
$\mathrm{St}\to0$. Pavliotis, Stuart and
Zygalakis~\cite{PavliotisStuartZygalakis2009} and Renaud and
Vanneste~\cite{RenaudVanneste2020} studied this balance in connection
with effective diffusivity. Here we set the product equal to one and
write
\[
  \mathrm{St}\,\mathrm{Pe}=1,\qquad
  \mathrm{St}=\mathrm{Pe}^{-1}=\eps\ll1.
\]

We take $x\in\T^n:=\R^n/\Z^n$ and $v\in\R^n$, and assume throughout
that $b\in C^\infty(\T^n;\R^n)$ is time independent and satisfies
$\grad_x\cdot b=0$. In one dimension incompressibility forces $b$ to
be constant, so we take $n\geq2$. Dividing the velocity equation by
$\mathrm{St}$ gives the system studied here,
\[
  \begin{cases}
    dX_t^\eps=V_t^\eps\,dt,\\[1mm]
    \displaystyle dV_t^\eps=\frac{1}{\eps}
    \bigl(b(X_t^\eps)-V_t^\eps\bigr)\,dt
    +\sqrt{\frac{2}{\eps}}\,dW_t.
  \end{cases}
\]
The probability density $\rho^\eps(x,v,t)$ of $(X_t^\eps,V_t^\eps)$
satisfies the kinetic Fokker--Planck equation
\begin{equation}\label{eq:kfp}
  \partial_t\rho^\eps+\cK_\eps\rho^\eps=0,
\end{equation}
where
\[
  \cK_\eps f:=\grad_x\cdot(vf)
  +\frac{1}{\eps}\grad_v\cdot\bigl((b-v)f\bigr)
  -\frac{1}{\eps}\Delta_v f.
\]
The drag rate $\mathrm{St}^{-1}$ and the velocity diffusion coefficient
$(\mathrm{St}^2\mathrm{Pe})^{-1}$ both equal $\eps^{-1}$.
With position held fixed, the velocity is an Ornstein--Uhlenbeck process
with stationary mean $b(x)$, identity covariance and correlation time
$\eps$. Following our previous work~\cite{MoriSintavanurukVanErrorAnalysis2025},
we refer to this scaling as the \emph{averaging regime}, since the
leading-order dynamics of the particle position, $\dot x=b(x)$, are
obtained by averaging over the fast velocity process.

The size of the spatial diffusion can be seen directly in a constant
flow. For each component, the integral of the stationary
velocity autocovariance is
\[
  \int_0^\infty e^{-t/\eps}\,dt=\eps=\mathrm{Pe}^{-1}.
\]
Thus order-one velocity fluctuations produce a small spatial diffusivity
because they decorrelate rapidly.

\subsection{Diffusion approximation and stationary selection}

A fluid parcel moving with the steady flow $b$ has acceleration
$a=(b\cdot\grad_x)b=(D_xb)b$, where $(D_xb)_{ij}=\partial_{x_j}b_i$.
Over one relaxation time the fluid velocity changes, to first order,
by $\mathrm{St}\,a$. The particle lags behind this change. Accounting
for the lag and for spatial diffusion gives the approximate spatial flux
\[
  \bigl(b-\mathrm{St}\,a\bigr)u-\mathrm{Pe}^{-1}\grad_xu
  =bu-\eps\bigl(au+\grad_xu\bigr).
\]
The two occurrences of $\eps$ in the reduced equation thus have
different origins. The coefficient of $a$ measures inertia, and the
coefficient of the Laplacian measures spatial diffusion. With
\[
  F:=b-\eps a,\qquad
  \cL_\eps w:=\grad_x\cdot(Fw)-\eps\Delta_xw,
\]
the acceleration-corrected advection--diffusion equation is
\begin{equation}\label{eq:approx}
  \partial_t u^\eps+\cL_\eps u^\eps=0.
\end{equation}
It is the Fokker--Planck equation for
\[
  dZ_t^\eps=\bigl(b(Z_t^\eps)-\eps a(Z_t^\eps)\bigr)\,dt
  +\sqrt{2\eps}\,dW_t.
\]

The deterministic drift correction goes back to Maxey~\cite{Maxey1987}.
Haller and Sapsis~\cite{HallerSapsis2008} give a slow-manifold analysis
of deterministic inertial particle dynamics. The combination of this
correction with small spatial diffusion also appears in models of
turbulent
transport~\cite{ElperinKleeorinRogachevskiiSelfExcitationFluctuations1996,RogachevskiiIntroductionTurbulent2021}.
Pavliotis, Stuart and Zygalakis~\cite[Result 11 and
Eq.~(4.10)]{PavliotisStuartZygalakis2009} obtained the same drift
correction by formal asymptotics in their modified passive-tracer model,
with a different constant multiplying the diffusion coefficient.

The corresponding uncorrected diffusion approximation is
\[
  \partial_t\widetilde u^\eps+b\cdot\grad_x\widetilde u^\eps
  =\eps\Delta_x\widetilde u^\eps.
\]
Although $b$ is incompressible, the corrected drift $F$ can compress
volume. To see where this occurs, write
\[
  S:=\tfrac12\bigl(D_xb+(D_xb)^\top\bigr),\qquad
  \Omega:=\tfrac12\bigl(D_xb-(D_xb)^\top\bigr).
\]
Here $S$ is the strain-rate tensor and $\Omega$ is the antisymmetric part of
the velocity gradient. In two dimensions, with scalar vorticity
$\omega=\partial_{x_1}b_2-\partial_{x_2}b_1$, we have $|\Omega|^2=\omega^2/2$.
Incompressibility gives $\grad_x\cdot F=-\eps(|S|^2-|\Omega|^2)$, where matrix
norms are Frobenius norms (see \eqref{eq:strain-rotation} below). Thus the
corrected drift locally compresses volume where strain dominates rotation, and
expands it where rotation dominates strain. This provides a reduced
description of the tendency of heavy particles to be expelled from
vortices~\cite{Maxey1987,SquiresEaton1991,HallerSapsis2008}. It does not, by
itself, determine the stationary density, since the local compressibility is
sampled along the trajectories of the background flow and is opposed by
diffusion.

For a finite-time comparison, start the processes at the same position
and drive them by the same Brownian motion. Assume that $V_0^\eps-b(X_0^\eps)$
is centered, independent of the Brownian motion and uniformly bounded
in fourth moment, with $X_0^\eps=x$ fixed. On each fixed interval $[0,T]$,
both approximations have strong error $\cO(\eps)$, while the drift
correction improves the general weak error bound from $\cO(\eps)$ to
$\cO(\eps^2)$~\cite[Theorem~1.1 and
Table~1]{MoriSintavanurukVanErrorAnalysis2025}.
In particular, for every smooth test function $\varphi$ we have
\begin{equation}\label{eq:approx-2}
  \sup_{0<t\le T}\left|
  \int_{\T^n}\varphi(z)\left(\int_{\R^n}\rho^\eps(z,v,t)\,dv
  -u^\eps(z,t)\right)dz\right|
  \le C_{T,\varphi}\eps^2.
\end{equation}

\begin{figure}[tbp]
  \centering
  \includegraphics[width=0.8\textwidth]{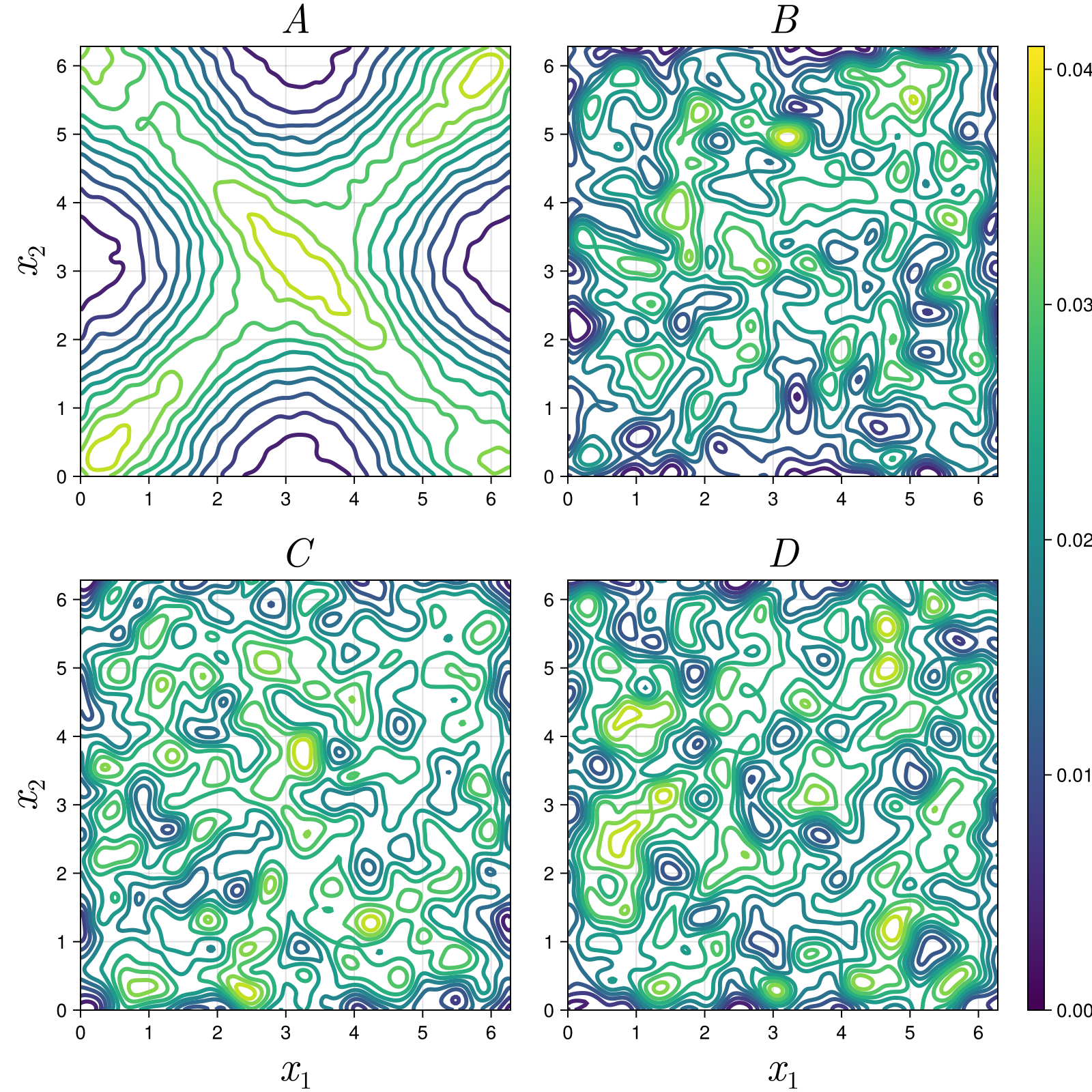}
  \caption{Long-time spatial densities for different approximations,
    reproduced from~\cite[Figure~2]{MoriSintavanurukVanErrorAnalysis2025}.
    The background flow is $b(x)=(\sin x_2,\sin x_1)$, with
    $\eps=2^{-4}$ and final time $T=100$, in $2\pi$-periodic coordinates.
    Panel A shows the acceleration corrected diffusion approximation,
    panel B the uncorrected advection--diffusion approximation, and
    panels C and D the other stochastic approximations compared in
    that work.
  All panels use the same color scale.}
  \label{fig:methods-comparison-longtime}
\end{figure}

The dependence on $T$ prevents us from passing directly to stationarity
in \eqref{eq:approx-2}. For the uncorrected equation, multiplying the
stationary equation by the density and integrating by parts shows that
$\widetilde u_\infty^\eps\equiv1$ is the unique normalized stationary
density for every $\eps>0$. The corrected density can retain order-one
spatial variations as $\eps\to0$. Figure~\ref{fig:methods-comparison-longtime}
illustrates the difference at large times.
In~\cite[Section~1.3]{MoriSintavanurukVanErrorAnalysis2025}
we also observed numerically that the corrected density agrees closely
with the kinetic spatial marginal.

To formulate the stationary problem, let $\rho_\infty^\eps$ and
$u_\infty^\eps$ denote the normalized stationary densities solving,
respectively,
\begin{equation}\label{eq:stationary-kfp}
  \cK_\eps\rho_\infty^\eps
  =\grad_x\cdot(v\rho_\infty^\eps)
  +\frac{1}{\eps}\grad_v\cdot\bigl((b-v)\rho_\infty^\eps\bigr)
  -\frac{1}{\eps}\Delta_v\rho_\infty^\eps=0
\end{equation}
and
\begin{equation}\label{eq:stationary-approx}
  \cL_\eps u_\infty^\eps
  =\grad_x\cdot(Fu_\infty^\eps)-\eps\Delta_xu_\infty^\eps=0.
\end{equation}
For fixed $\eps>0$, the latter problem has a unique smooth positive normalized
solution by elliptic theory on the compact torus. Existence, uniqueness and
smoothness of the stationary kinetic density follow from the results of Hairer
and Pavliotis~\cite[Section~3.1]{HairerPavliotisPeriodicHomogenization2004};
see Appendix~\ref{app:weighted-smoothness}.

Define $G:H^1(\T^n)\to H^{-1}(\T^n)$ by
\begin{equation}\label{eq:limiting-residual}
  Gw:=\Delta_x w+\grad_x\cdot(aw).
\end{equation}
Since $\grad_x\cdot b=0$, the corrected stationary equation is
\begin{equation}\label{eq:stationary-u}
  b\cdot\grad_x u_\infty^\eps=\eps Gu_\infty^\eps,
\end{equation}
and, more generally,
\begin{equation}\label{eq:Leps-def}
  \cL_\eps w=b\cdot\grad_xw-\eps Gw.
\end{equation}
Setting $\eps=0$ in \eqref{eq:stationary-u} only requires the density to be a
first integral of $b$. It does not in general determine a unique normalized
profile. Diffusion and the inertial drift, both of order $\eps$ in the
original time variable, select a particular density from this transport
kernel. Equivalently, on introducing the slow time $s=\eps t$ and
$U^\eps(x,s)=u^\eps(x,s/\eps)$, equation \eqref{eq:approx} becomes
\[
  \partial_s U^\eps+\eps^{-1}b\cdot\grad_xU^\eps
  =G U^\eps.
\]
This is a fast transport problem with order-one transverse drift and
diffusion, related to the classical averaging of small random perturbations of
conservative
systems~\cite{Wolansky1988I,Wolansky1988II,FreidlinWentzellHamiltonian1994,FreidlinWentzellRandomPerturbations2012}.
On this time scale both diffusion and the drift correction enter with
order-one coefficients. This observation motivates the stationary
selection problem. Our results concern invariant densities and do not
require a dynamical convergence theorem on the slow time scale.

\subsection{Quantitative stationary approximation}

Put $y=v-b(x)$ and define
\[
  M(y):=(2\pi)^{-n/2}e^{-|y|^2/2},\qquad M_b(x,v):=M(v-b(x)).
\]
The local Maxwellian $M_b(x,\cdot)$ is the invariant density of the velocity
process with the spatial position held fixed. For every spatial function
$f=f(x)$, the velocity terms of \eqref{eq:stationary-kfp} vanish on $M_bf$.
Spatial transport, however, does not in general preserve this local
equilibrium. We use the Gaussian-weighted norm
\[
  \|\Psi\|_{L^2(M_b^{-1})}^2
  :=\int_{\T^n\times\R^n}\frac{|\Psi(x,v)|^2}{M_b(x,v)}\,dx\,dv.
\]
Since $M_b$ has total mass one, $\|\Psi\|_{L^1}\leq\|\Psi\|_{L^2(M_b^{-1})}$,
so the estimates in this norm also imply estimates in total variation for the
associated probability measures.

\begin{theorem}\label{thm:intro-weighted-L2}
  Assume $n\geq2$, $b\in C^\infty(\T^n;\R^n)$ and $\grad_x\cdot b=0$. Let
  $\rho_\infty^\eps$ and $u_\infty^\eps$ be the normalized stationary solutions
  of \eqref{eq:stationary-kfp} and \eqref{eq:stationary-approx}, respectively.
  There exist $C_b,\eps_b>0$ such that, for $0<\eps\leq\eps_b$,
  \begin{equation}\label{eq:approx-est}
    \|\rho_\infty^\eps-M_bu_\infty^\eps\|_{L^2(M_b^{-1})}\leq C_b\eps.
  \end{equation}
  If $b$ is non-constant, there is also $c'_b>0$ such that, for
  $0<\eps\leq\eps_b$,
  \begin{equation}\label{eq:intro-sharp-rate}
    \|\rho_\infty^\eps-M_bu_\infty^\eps\|_{L^2(M_b^{-1})}\geq c'_b\eps.
  \end{equation}
  If $b$ is constant, then $\rho_\infty^\eps=M_b$ and $u_\infty^\eps\equiv1$,
  and the error is identically zero.
\end{theorem}

To understand the origin and sharpness of this estimate, introduce
the Maxwellian projection
\[
  \Pi f(x):=\int_{\R^n}f(x,y)M(y)\,dy,
\]
identifying $\Pi f(x)$ with its extension independent of $y$. The stationary
kinetic spatial marginal is
\[
  m_\infty^\eps(x):=\int_{\R^n}\rho_\infty^\eps(x,v)\,dv.
\]
For every $f\in L^2(\T^n)$, orthogonality gives
\begin{equation}\label{eq:intro-splitting}
  \|\rho_\infty^\eps-M_b f\|_{L^2(M_b^{-1})}^2
  =\|m_\infty^\eps-f\|_{L^2}^2
  +\|\rho_\infty^\eps-M_bm_\infty^\eps\|_{L^2(M_b^{-1})}^2.
\end{equation}
The first term measures the macroscopic error and the second measures the
departure from local velocity equilibrium. Thus the exact spatial marginal
$m_\infty^\eps$ minimizes the error over all choices of $f$. The remaining
error is entirely due to the velocity distribution.

For a spatial density $f$, define the kinetic corrector
\begin{equation}\label{eq:intro-corrector}
  g[f]:=-y\cdot(\grad_x f+af)-\tfrac12 f(y\otimes y-\Id):S,
\end{equation}
where $\Id$ is the $n\times n$ identity matrix and the colon denotes the
Frobenius inner product. The corrector satisfies $\Pi g[f]=0$. The
Chapman--Enskog calculation in Section~\ref{sec:formal} gives the formal
expansion
\begin{equation}\label{eq:rho-approx-m}
  \rho_\infty^\eps=M_b\bigl(m_\infty^\eps+\eps
  g[m_\infty^\eps]\bigr)+\cO(\eps^2),
  \qquad\text{(formal)}.
\end{equation}
In particular, a natural auxiliary profile for the kinetic density is
\begin{equation}\label{eq:rho-approx-u}
  M_b\bigl(u_\infty^\eps+\eps g[u_\infty^\eps]\bigr).
\end{equation}
We use this profile in the analysis without assuming the existence of an
asymptotic expansion of $m_\infty^\eps$ or $u_\infty^\eps$ in powers of
$\eps$. The estimate below quantifies the actual microscopic remainder; the
formal order-$\eps^2$ bound in \eqref{eq:rho-approx-m} is not asserted
uniformly in $\eps$.

The two terms in \eqref{eq:intro-corrector} have different physical roles. The
linear term in $y$ shifts the mean velocity and therefore corrects the spatial
flux. The quadratic term describes a distortion of the velocity spread through
the strain tensor; its first velocity moment vanishes. In fact, the physical
flux associated with $M_b(f+\eps g[f])$ is $Ff-\eps\grad_x f$, which we call
the corrected flux of $f$ (Lemma~\ref{lem:corrector-identities}). Imposing on
the corrected flux the same divergence-free condition satisfied by the
stationary kinetic flux yields \eqref{eq:stationary-approx} at the level of
the reduced model.

The next theorem estimates the two terms in \eqref{eq:intro-splitting}
separately for $f=u_\infty^\eps$. The key step is to compare the
kinetic flux with the corrected flux evaluated at the exact kinetic
marginal $m_\infty^\eps$.

\begin{theorem}\label{thm:intro-structure}
  Under the assumptions of Theorem~\ref{thm:intro-weighted-L2}, there exist
  $C_b,\eps_b>0$ such that the following hold for $0<\eps\leq\eps_b$.
  \begin{enumerate}
    \item[(a)] The flux of $\rho_\infty^\eps$ agrees with the corrected flux of
      its marginal up to order $\eps^2$:
      \begin{equation}\label{eq:intro-flux}
        \left\|\int_{\R^n}v\rho_\infty^\eps\,dv
        -\bigl(Fm_\infty^\eps-\eps\grad_xm_\infty^\eps\bigr)\right\|_{L^2}
        \leq C_b\eps^2.
      \end{equation}
      Furthermore,
      \begin{equation}\label{eq:intro-projection}
        \|m_\infty^\eps-u_\infty^\eps\|_{H^1}\leq C_b\eps.
      \end{equation}
    \item[(b)] The microscopic part satisfies
      \[
        \|\rho_\infty^\eps-M_bm_\infty^\eps\|_{L^2(M_b^{-1})}\leq C_b\eps.
      \]
      If $b$ is non-constant, there exists $c'_b>0$ such that
      \[
        \|\rho_\infty^\eps-M_bm_\infty^\eps\|_{L^2(M_b^{-1})}\geq c'_b\eps.
      \]
  \end{enumerate}
\end{theorem}

Theorem~\ref{thm:intro-structure}(b) shows that even the optimal spatial
factor leaves an error of order $\eps$ for every nonconstant flow.
For example, consider a shear $b=U(x')e_1$, where $x'=(x_2,\ldots,x_n)$.
Then $m_\infty^\eps=u_\infty^\eps\equiv1$ for every $\eps>0$, yet the
phase-space error has exact order $\eps$ whenever $U$ is nonconstant
(Section~\ref{sec:examples-shear}).

The order-$\eps^2$ flux estimate gives the order-$\eps$ marginal estimate
because the macroscopic resolvent on mean-zero functions loses a factor
of $\eps^{-1}$ (Lemma~\ref{lem:resolvent}).
Proposition~\ref{prop:microscopic-correction} gives the finer estimate
\[
  \|\rho_\infty^\eps-M_b(m_\infty^\eps+\eps g[m_\infty^\eps])\|_{L^2(M_b^{-1})}
  \leq C_b\eps^{3/2}.
\]
The first-order change of the second velocity moment about $b(x)$ is
$-\eps m_\infty^\eps S$, with an $\cO(\eps^{3/2})$ error in $L^2$
(Proposition~\ref{prop:second-moment}). This distortion of the velocity
distribution suffices to establish the lower bound in
Theorem~\ref{thm:intro-weighted-L2}, since $S$ cannot vanish identically
on the torus unless $b$ is constant.

\subsection{The selected limiting density and persistent non-uniformity}

Theorem~\ref{thm:intro-structure} reduces the problem of determining the
limiting kinetic spatial density to the analysis of the singular elliptic
equation \eqref{eq:stationary-u}. We define the closed subspace of Sobolev
first integrals
\begin{equation}\label{eq:first-integral-space}
  \cI_b:=\{\varphi\in H^1(\T^n):b\cdot\grad_x\varphi=0\text{ almost
  everywhere}\}.
\end{equation}
Recall the strain--rotation identity
\begin{equation}\label{eq:strain-rotation}
  \begin{aligned}
    \grad_x\cdot a&=\operatorname{tr}\bigl((D_xb)^2\bigr)=|S|^2-|\Omega|^2,\\
    \grad_x\cdot F&=-\eps\grad_x\cdot a.
  \end{aligned}
\end{equation}
The following result identifies a unique limiting profile without making any
assumptions on the geometry of the trajectories of $b$.

\begin{theorem}[Selection of the stationary
  limit]\label{thm:selected-stationary-limit}
  Under the assumptions of Theorem~\ref{thm:intro-weighted-L2}, there is
  exactly one function $u_0\in\cI_b$ that satisfies
  \begin{equation}\label{eq:selected-limit-weak}
    \int_{\T^n}u_0\,dx=1,\qquad
    \int_{\T^n}(\grad_xu_0+au_0)\cdot\grad_x\varphi\,dx=0
    \quad\text{for every }\varphi\in\cI_b.
  \end{equation}
  This function is bounded above and away from zero almost
  everywhere. As $\eps\to0$,
  \begin{equation}\label{eq:selected-limit-H1}
    u_\infty^\eps\longrightarrow u_0\quad\text{strongly in }H^1(\T^n).
  \end{equation}
  Furthermore,
  \begin{equation}\label{eq:limit-uniformity-criterion}
    u_0\equiv1\quad\Longleftrightarrow\quad
    \int_{\T^n}\varphi\,\grad_x\cdot a\,dx=0
    \quad\text{for every }\varphi\in\cI_b.
  \end{equation}
\end{theorem}

The selection equation \eqref{eq:selected-limit-weak} is a weak elliptic
equation posed on the kernel of the transport operator, rather than on the
whole Sobolev space. Testing the corrected stationary equation with a first
integral eliminates the fast transport term exactly, leaving the balance
between diffusion and the acceleration correction. The uniformity criterion
\eqref{eq:limit-uniformity-criterion}, together with
\eqref{eq:strain-rotation}, shows that the limiting density is uniform
precisely when the local difference between strain and rotation is orthogonal
in $L^2$ to every Sobolev first integral. In particular, the existence of
regions where $\grad_x\cdot a$ is nonzero is not sufficient for persistent
non-uniformity: an imbalance must survive averaging by the background flow. If
$\cI_b$ consists only of constants, then the limiting density is uniform. This
applies, for example, to an ergodic background flow with respect to Lebesgue
measure. At fixed positive $\eps$, in contrast, the corrected stationary
density is uniform if and only if $\grad_x\cdot a\equiv0$ (see
\eqref{eq:exact-uniformity-criterion}).

Combining Theorems~\ref{thm:intro-structure} and
\ref{thm:selected-stationary-limit}, we obtain
\[
  m_\infty^\eps\longrightarrow u_0\quad\text{in }H^1(\T^n),
  \qquad \rho_\infty^\eps\longrightarrow M_bu_0\quad\text{in }L^2(M_b^{-1}).
\]
The boundedness of $g$ as a map from $H^1$ to $L^2(M\,dx\,dy)$
(Lemma~\ref{lem:corrector-coercivity}) and
Proposition~\ref{prop:microscopic-correction} also imply that
\[
  \frac{\rho_\infty^\eps-M_bm_\infty^\eps}{\eps}
  \longrightarrow M_bg[u_0]\quad\text{in }L^2(M_b^{-1}).
\]
In particular, the two diffusion approximations have very different stationary
errors whenever $u_0\not\equiv1$:
\[
  \|m_\infty^\eps-u_\infty^\eps\|_{L^2}\leq C_b\eps,
  \qquad
  \lim_{\eps\to0}\|m_\infty^\eps-\widetilde u_\infty^\eps\|_{L^2}
  =\|u_0-1\|_{L^2}>0.
\]
The first-order drift correction can therefore be necessary even to obtain the
leading-order stationary spatial density. This is a concrete instance in which
an approximation valid on fixed time intervals does not approximate the
invariant measure in the same asymptotic regime. For the corrected diffusion
itself, the limits $t\to\infty$ and $\eps\to0$ need not commute. With uniform
initial density, fixed-time convergence to the incompressible transport
equation gives the density $1$ in the latter limit, whereas relaxation at
fixed $\eps$ followed by $\eps\to0$ gives $u_0$. The stationary comparison
above establishes the corresponding discrepancy between the invariant spatial
densities of the kinetic model and the uncorrected approximation.

In the plane, we can identify a geometric mechanism guaranteeing that the
limit is non-uniform. If $x_0$ is a nondegenerate elliptic stagnation point,
i.e., $b(x_0)=0$ and $\det D_xb(x_0)>0$, then $\grad_x\cdot a<0$ near $x_0$.
There exists a smooth nonnegative first integral supported near $x_0$ for
which the pairing in \eqref{eq:limit-uniformity-criterion} is nonzero. More
precisely, Proposition~\ref{prop:nonuniform-witness} and
Corollary~\ref{cor:intro-elliptic} show that $u_0\not\equiv1$ and that, for
every $1\leq p\leq\infty$,
\[
  \inf_{\eps>0}\|u_\infty^\eps-1\|_{L^p(\T^2)}>0.
\]
Moreover, $u_0$ has a continuous representative near $x_0$, with a strict
local minimum at $x_0$, and increases strictly from inner to outer closed
orbits surrounding $x_0$. Persistent local depletion at vortex centers,
relative to the surrounding closed orbits, thus follows from the stationary
kinetic model, through its corrected diffusion approximation. This is a result
about the limiting profile; no pointwise convergence of the kinetic marginal
at the stagnation point is needed or asserted.

\begin{figure}[tbp]
  \centering
  \includegraphics[width=0.8\textwidth]{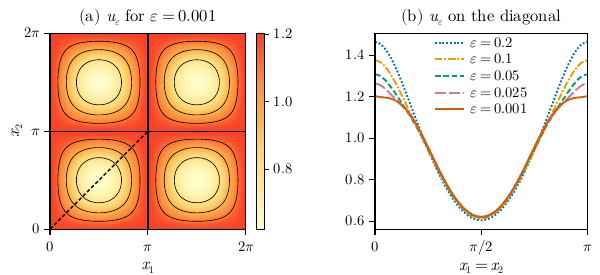}
  \caption{Corrected stationary density $u_\infty^\eps$ of the
    cellular flow with streamfunction $\psi(x)=\sin x_1\sin x_2$.
    We computed $u_\infty^\eps$ by solving \eqref{eq:stationary-approx} with
    a Fourier spectral method on a $512\times512$ grid.
    The solutions on a $256\times256$ grid differ from these by less
    than $10^{-7}$.
    Panel (a) shows $u_\infty^\eps$ for $\eps=0.001$ and the level curves of
    $\psi$ at $0,\pm1/4,\pm1/2,\pm3/4$.
    The thick lines are the separatrices, on which $\psi=0$.
    Panel (b) shows $u_\infty^\eps$ on the diagonal from $(0,0)$ to
  $(\pi,\pi)$, dashed in (a), for $\eps=0.2,0.1,0.05,0.025,0.001$.}
  \label{fig:cellular}
\end{figure}

Figure~\ref{fig:cellular} illustrates this selection for the planar cellular
flow with streamfunction $\psi(x)=\sin x_1\sin x_2$ in $2\pi$-periodic
coordinates. As $\eps$ decreases, the corrected density becomes nearly
constant along the streamlines while retaining appreciable variation across
them. In this particular example, the limiting density has its minimum at the
vortex centers and its maximum on the separatrices
(Section~\ref{sec:examples-planar}). In the normalization of the example, we
obtain the explicit bounds
\[
  e^{-1}<\frac{u_0(\text{cell center})}{u_0(\text{separatrix})}<e^{-1/2}.
\]
These bounds are consistent with the numerical profiles.

Renaud and Vanneste~\cite[Section~4.1, Eqs.~(4.5)--(4.8)]{RenaudVanneste2020}
obtained the leading stationary density of the reduced diffusion in
this cellular flow by streamline averaging in their calculation of the
effective diffusivity. To see the connection, consider a planar annulus
foliated by closed streamlines, with a smooth first integral $H$ whose
regular levels $\Gamma_k=\{H=k\}$ are single orbits. On this annulus,
$u_0=U(H)$, and testing \eqref{eq:selected-limit-weak} with functions
of $H$ gives (Lemma~\ref{lem:orbit-balance})
\[
  \begin{gathered}
    p(k)U'(k)+\Phi_a(k)U(k)=C,\\
    p(k)=\int_{\Gamma_k}|\grad_x H|\,d\ell,\qquad
    \Phi_a(k)=\int_{\Gamma_k}a\cdot\frac{\grad_xH}{|\grad_xH|}\,d\ell .
  \end{gathered}
\]
In each cell of Figure~\ref{fig:cellular}, $C=0$ and we recover their
orbit-averaged equation with the coefficients of the present model.
Theorem~\ref{thm:intro-structure} connects this reduced profile to the
stationary kinetic marginal. The same weak formulation allows $C\ne0$
on families of noncontractible closed streamlines
(Section~\ref{sec:examples-winding-flux}).
Section~\ref{sec:examples-3d} gives three-dimensional examples of
persistent non-uniformity.

\subsection{Convergence rates and transport correctors}

The kinetic comparison is of order $\eps$ relative to the $\eps$-dependent
profile $M_bu_\infty^\eps$. The rate of convergence to the fixed limiting
profile $M_bu_0$ may be different. In particular, the residual $Gu_0$ of the
limit in \eqref{eq:stationary-u} need not be zero. By
\eqref{eq:selected-limit-weak} this residual annihilates $\cI_b$.
To determine whether the convergence is of order $\eps$ in $H^1$, we
ask whether $Gu_0$ belongs to the range of the transport operator on
$H^1$. This leads to the equation
\begin{equation}\label{eq:limit-transport-corrector}
  b\cdot\grad_x\chi=Gu_0,
\end{equation}
understood in $H^{-1}(\T^n)$. It is a cohomological equation along the flow
generated by $b$. We refer to a solution as a transport corrector, to
distinguish it from the kinetic corrector $g$ in \eqref{eq:intro-corrector}.
Formally, $\chi$ is the coefficient of $\eps$ in an expansion of the corrected
stationary density about $u_0$.

\begin{theorem}[Convergence rate and transport correctors]\label{thm:intro-rate}
  Under the assumptions of Theorem~\ref{thm:intro-weighted-L2}, let $u_0$ be
  the profile selected in Theorem~\ref{thm:selected-stationary-limit}. Then
  \[
    \|u_\infty^\eps-u_0\|_{H^1}=\cO(\eps)
  \]
  if and only if \eqref{eq:limit-transport-corrector} admits a solution
  $\chi\in H^1(\T^n)$. Under this condition,
  \[
    \|\rho_\infty^\eps-M_bu_0\|_{L^2(M_b^{-1})}=\cO(\eps),
  \]
  and the kinetic rate is sharp whenever $b$ is non-constant.
\end{theorem}

The same criterion applies to the kinetic spatial marginal. Indeed,
the reverse triangle inequality and \eqref{eq:intro-projection} give
\[
  \left|\|m_\infty^\eps-u_0\|_{H^1}
  -\|u_\infty^\eps-u_0\|_{H^1}\right|
  \le \|m_\infty^\eps-u_\infty^\eps\|_{H^1}\le C_b\eps.
\]
Thus $m_\infty^\eps$ converges to $u_0$ at rate $\cO(\eps)$ in $H^1$
if and only if \eqref{eq:limit-transport-corrector} has an $H^1$ solution.

Theorem~\ref{thm:limit-corrector-rate} gives a quantitative version of the
criterion for the corrected density. Let $V$ be the mean-zero
subspace of $H^1(\T^n)$. With constants of
comparison independent of $\eps$, it states that
\[
  \|u_\infty^\eps-u_0\|_{H^1}\asymp
  \inf_{\chi\in V}\left(
    \|Gu_0-b\cdot\grad_x\chi\|_{H^{-1}}^2
  +\eps^2\|\chi\|_{H^1}^2\right)^{1/2}.
\]
Thus, even when an exact $H^1$ corrector is unavailable, the quality of
approximate solutions of \eqref{eq:limit-transport-corrector} determines the
macroscopic convergence rate up to constants. The kernel of the transport
operator determines the equation for the limit. The rate also depends
on the range of the operator. If $Gu_0=0$, then $u_\infty^\eps=u_0$
for every $\eps>0$. Otherwise Proposition~\ref{prop:macroscopic-rate} gives a
lower bound of order $\eps$ in $L^2$ for $u_\infty^\eps-u_0$.

Proposition~\ref{prop:kinetic-limit} further shows that, for non-constant $b$,
\[
  \|\rho_\infty^\eps-M_bu_0\|_{L^2(M_b^{-1})}
  \asymp\eps+\|u_\infty^\eps-u_0\|_{L^2}.
\]
For non-constant $b$, the kinetic error relative to the fixed limiting profile
is therefore $\cO(\eps)$ if and only if the macroscopic $L^2$ error is
$\cO(\eps)$. Existence of an $H^1$ transport corrector suffices for this
kinetic rate, but the absence of such a corrector does not on its own rule out
a first-order $L^2$ rate. This distinction is important when transport
correctors lose regularity.

\subsection{Relation to previous work and mathematical difficulties}

Two features of the stationary problem shape our analysis. The local
velocity equilibrium depends on position, and the limiting spatial
equation can admit many stationary densities.

\paragraph{Fast--slow approximations and invariant measures.}
The reduction of a system with separated time scales to an effective equation
for its slow variables is a central problem in stochastic averaging. Diffusion
approximations with improved accuracy over leading-order averaging have, for
example, been developed for coupled fast--slow diffusions by Bakhtin and
Kifer~\cite{BakhtinKifer2004}. Higher-order reductions of Langevin equations
in a small-mass regime have been studied by Birrell and
Wehr~\cite{BirrellWehr2020}. Such approximations are often justified on
bounded time intervals. The question of whether small-mass approximations and
small perturbations correctly describe long-time behavior has also been
studied in other settings, including charged-particle dynamics in a magnetic
field by Cerrai and Freidlin~\cite{CerraiFreidlin2011} and stochastic wave
equations by Cerrai, Freidlin and Salins~\cite{CerraiFreidlinSalins2017}.

Of particular relevance to the first part of our paper is the work of
Monmarch\'e and Ramil~\cite{MonmarcheRamil2022} on the overdamped limit at
stationarity for non-equilibrium Langevin diffusions. They prove quantitative
convergence in Wasserstein distance of the invariant phase-space measure to
the product of a Gaussian measure and the invariant measure of the overdamped
diffusion. In their scaling the limiting spatial diffusion is nondegenerate
and has a unique invariant measure. In the averaging regime considered here,
the limiting position dynamics on the original time scale are deterministic,
and the stationary transport equation may have a large kernel. We
therefore approximate
the invariant density by a local Maxwellian
with an $\eps$-dependent spatial factor that retains the terms responsible for
selecting the limiting density. Our quantitative comparison is in a
Gaussian-weighted $L^2$ norm and is coupled to the analysis of this separate
selection problem.

\paragraph{Kinetic methods and weakly compressible transport.}
The kinetic model \eqref{eq:kfp} has also been studied in the context of
periodic homogenization, where the objective is to describe effective particle
transport on large spatial and temporal
scales~\cite{HairerPavliotisPeriodicHomogenization2004,PavliotisStuartInertial2005}.
At the level of reduced diffusion equations, Coti Zelati and
Pavliotis~\cite{CotiZelatiPavliotis2020} obtain quantitative homogenization
and relaxation estimates for weakly compressible shear flows. Here we
study the stationary density within a periodicity cell
as the velocity relaxation time and the spatial diffusivity in the
reduced equation vanish together. We do not require a shear structure
or centering condition on the
mean drift of the background field.

The local-equilibrium decomposition and velocity dissipation estimates used
here are related to the theory of
hypocoercivity~\cite{Villani2009,DolbeaultMouhotSchmeiser2015}.
Albritton, Armstrong, Mourrat and
Novack~\cite{AlbrittonArmstrongMourratNovack2024} give a functional-analytic
treatment of kinetic Fokker--Planck equations. The explicit microscopic
correction is obtained by a Chapman--Enskog procedure, a standard technique in
kinetic model
reduction~\cite{CercignaniMathematicalMethods1990,ChavanisLaurencotLemouChapmanEnskog2004,LemouPicassoDegondViscoelasticFluid2002}.
However, for a non-constant background flow, free transport does not preserve
$M_b$, and the transport operator is not skew-symmetric in the natural
Gaussian-weighted space (Lemma~\ref{lem:T-structure}). Nor is the stationary
kinetic density explicitly known. On the macroscopic side, inversion of
$\cL_\eps$ on mean-zero functions costs a factor of order $\eps^{-1}$ in the
norms used here, a loss that cannot in general be improved when a non-constant
Sobolev first integral exists. Thus a naive estimate based on the size of the
residual of the kinetic approximation does not yield the desired stationary
accuracy.

We overcome these difficulties by separating the error in the spatial density
from the microscopic error relative to a first-order kinetic profile and
exploiting an identity for the flux defect. This defect measures the
difference between the kinetic flux and the corrected flux of its marginal.
The macroscopic resolvent bounds the marginal error in terms of the defect.
Fast velocity relaxation controls the microscopic error. Taking the first
velocity moment of the error equation then expresses the defect in terms
of the microscopic error and the residual. The resulting estimates
close for small
$\eps$ and distinguish the order-$\eps^2$ flux error from the order-$\eps$
density error. The uniform upper and positive lower bounds for the corrected
stationary density in Theorem~\ref{thm:stationary-bounds} are essential to the
macroscopic resolvent estimate. They follow from global energy estimates and
Moser iteration, using the cancellation of the incompressible transport term,
in arbitrary dimension.

\paragraph{Averaging along trajectories and large drift limits.}
The selection problem for the corrected stationary density belongs to the
theory of averaging for small perturbations of conservative dynamics.
Wolansky~\cite{Wolansky1988I,Wolansky1988II} studied invariant distributions
of small stochastic perturbations of planar conservative systems. Freidlin and
Wentzell~\cite{FreidlinWentzellHamiltonian1994,FreidlinWentzellRandomPerturbations2012}
characterized the slow motion of perturbed planar Hamiltonian systems by a
diffusion on the graph of connected components of Hamiltonian level sets.
Ishii and Souganidis~\cite{IshiiSouganidis2012} developed a PDE approach to
this graph-averaging problem, including degenerate second-order perturbations.
Functional-analytic averaging approaches using Dirichlet forms and their
convergence have been developed by Barret and von
Renesse~\cite{BarretVonRenesse2014} and, in a more general setting, by Barret
and Raimond~\cite{BarretRaimond2022}.

The role of first integrals in singular elliptic and parabolic problems with
large incompressible drift is also well established. Berestycki, Hamel and
Nadirashvili~\cite{BerestyckiHamelNadirashvili2005} characterize limiting
principal eigenvalues by a variational problem involving first integrals.
Constantin, Kiselev, Ryzhik and
Zlato\v{s}~\cite{ConstantinKiselevRyzhikZlatos2008} characterize
relaxation-enhancing flows through the Sobolev eigenfunctions of the transport
operator. In our stationary problem it is the zero eigenspace $\cI_b$ that
determines the selection equation, and approximate solvability of the
transport equation with the selected residual determines the convergence rate.
There is also a classical fluid-mechanical analogy with the Prandtl--Batchelor
principle and the studies of closed-streamline homogenization by Rhines and
Young~\cite{Batchelor1956,RhinesYoung1982,RhinesYoung1983}. Here, the
acceleration correction contributes to the transverse flux balance at the same
order as diffusion, so the density selected on a region of closed streamlines
need not be constant.

The selection equation \eqref{eq:selected-limit-weak} applies in every
dimension without requiring closed trajectories or the construction of
an orbit graph. Together with the stationary kinetic estimate, it
identifies the limiting spatial distribution of the inertial particles.
Convergence of the time-dependent projected processes on the slow time
scale and the calculation of effective diffusivities are separate
questions.

\subsection{Notation and outline}\label{sec:notation}

Throughout, $b$ is fixed, smooth and divergence-free, $a=(D_xb)b$, and
$|\T^n|=1$. Constants such as $C_b$, $c_b$ and $c'_b$ depend only on the
dimension and finitely many derivatives of $b$; their values may change from
line to line, but they do not depend on $\eps$. We write $A\lesssim B$ when
$A\leq C_b B$ and $A\asymp B$ when both $A\lesssim B$ and $B\lesssim A$. Other
subscripts indicate the permitted dependence of constants. We write
$\delta_{ij}$ for the Kronecker delta, and repeated coordinate indices are
summed from $1$ to $n$ unless an explicit sum is written. The symbol $I$
denotes the identity operator, so $(I-\Pi)f=f-\Pi f$.

Unless another domain is specified, Sobolev spaces are on $\T^n$. We
use the norm
\[
  \|w\|_{H^1}^2=\|w\|_{L^2}^2+\|\grad_x w\|_{L^2}^2,
\]
its full dual norm
\[
  \|\ell\|_{H^{-1}}=\sup_{\substack{\varphi\in
  H^1\\\|\varphi\|_{H^1}\leq1}}|\langle\ell,\varphi\rangle|,
\]
and the mean-zero subspace
\[
  V=\left\{w\in H^1:\int_{\T^n}w\,dx=0\right\}.
\]
For $w,\varphi\in H^1$, the transport and diffusion operators act weakly by
\begin{equation}\label{eq:weak-operators}
  \langle b\cdot\grad_xw,\varphi\rangle=-\int_{\T^n}w\,b\cdot\grad_x\varphi\,dx,
  \qquad
  \langle Gw,\varphi\rangle=-\int_{\T^n}(\grad_xw+aw)\cdot\grad_x\varphi\,dx.
\end{equation}
The first identity uses $\grad_x\cdot b=0$. With
$C_G=1+\|a\|_{L^\infty}$, we have
\begin{equation}\label{eq:rate-operator-bounds}
  \|b\cdot\grad_xw\|_{H^{-1}}\leq\|b\|_{L^\infty}\|w\|_{L^2},
  \qquad \|Gw\|_{H^{-1}}\leq C_G\|w\|_{H^1}.
\end{equation}
Both operators annihilate the constant test function $1$. The symbol $u_0$
always denotes the limit selected in
Theorem~\ref{thm:selected-stationary-limit}.

Section~\ref{sec:formal-ideas} gives the formal derivation of the corrected
stationary equation and the selection rule, and outlines the proofs.
Section~\ref{sec:approximation} derives the explicit kinetic corrector and the
exact error equation. Section~\ref{sec:macroscopic-bounds} establishes the
uniform bounds for $u_\infty^\eps$ and its derivatives, together with the
macroscopic resolvent estimate. Section~\ref{sec:conditional-stationary-flux}
proves a general kinetic stability estimate through the flux defect, and
Section~\ref{sec:sharp-stationary-approximation} applies it to prove
Theorems~\ref{thm:intro-weighted-L2} and \ref{thm:intro-structure}.

Section~\ref{sec:wolansky-limit} proves
Theorem~\ref{thm:selected-stationary-limit}, gives criteria for persistent
non-uniformity, and derives the orbit balance near planar elliptic stagnation
points. Section~\ref{sec:convergence-rates} characterizes macroscopic
convergence rates, and Section~\ref{sec:kinetic-limit} combines the results of
the kinetic and macroscopic analyses. Section~\ref{sec:examples} gives
examples of uniform and non-uniform stationary limits, including a flow with
nonzero transverse flux across closed streamlines.
Appendix~\ref{app:weighted-smoothness} establishes the weighted regularity of
the stationary kinetic density for fixed $\eps>0$.

\subsection*{Acknowledgments}
YM and CS were supported in part by the NSF Materials Research
Science and Engineering Center (DMR-2309034).
\subsection*{Declaration of generative AI use}
The authors used ChatGPT Astra and Claude Opus in developing the proofs
and preparing the manuscript. We formalized
Theorems~\ref{thm:intro-weighted-L2}--\ref{thm:intro-rate} in Lean~4
with the aid of Scott Armstrong's
\href{https://github.com/scottnarmstrong/LeanAutoformalizationSkills}{\emph{LeanAutoformalizationSkills}}.
The formalized kinetic estimates assume the weighted regularity obtained
in Appendix~\ref{app:weighted-smoothness} from the theorem of Hairer and
Pavliotis~\cite{HairerPavliotisPeriodicHomogenization2004}. That external
theorem lies outside the scope of the formalization. The code and the
precise hypotheses are available at
\url{https://github.com/sonv/StationaryKFP-LEAN}.
The authors take full responsibility for the contents of the paper.

\section{Formal expansion and proof ideas}
\label{sec:formal-ideas}

In this section, we derive \eqref{eq:stationary-approx}
via the Chapman--Enskog expansion.
Equation~\eqref{eq:stationary-approx} is obtained by retaining the
flux through order $\eps$ and interpret the
microscopic correction through a local Gaussian.
We then use a separate formal expansion of the corrected stationary
density to explain the selection rule.
For more systematic treatments of the Chapman--Enskog expansion, we
refer the reader
to\cite{ChavanisLaurencotLemouChapmanEnskog2004,
LemouPicassoDegondViscoelasticFluid2002, CercignaniMathematicalMethods1990}.

\subsection{Formal expansion}
\label{sec:formal}

We write $\rho_\infty^\eps=M_b\phi_\infty^\eps$ and regard
$\phi_\infty^\eps$ as a function of $x$ and the centered variable $y=v-b(x)$.
Let $L=\Delta_y-y\cdot\grad_y$ be the Ornstein--Uhlenbeck operator in $y$.
Since $\grad_y M=-yM$, we have $Lf=M^{-1}\grad_y\cdot(M\grad_y f)$.
Integration by parts gives
\begin{equation*}
  \int_{\R^n}(Lf)gM\,dy
  =-\int_{\R^n}\grad_y f\cdot\grad_y g\,M\,dy
  =\int_{\R^n}f(Lg)M\,dy
\end{equation*}
Hence, $L$ is self-adjoint in $L^2(M\,dy)$.
On the other hand,
the formal adjoint of $L$ with respect to Lebesgue measure is
\begin{equation*}
  L^*f=\Delta_yf+\grad_y\cdot(yf) \,.
\end{equation*}
We have
\begin{equation*}
  L^*M=0,\qquad L^*(\phi_\infty^\eps M)=ML\phi_\infty^\eps \,.
\end{equation*}
We write $\grad_x^{(v)}$ for differentiation at fixed physical
velocity $v$, with the resulting expression evaluated at $v=b(x)+y$.
Then \eqref{eq:stationary-kfp} is equivalent to
\begin{equation}
  \label{eq:phi-1}
  \frac{1}{\eps} L\phi_\infty^\eps
  =\frac{1}{M}\grad_x^{(v)}\cdot\bigl(v M \phi_\infty^\eps \bigr)
  = \cT \phi_\infty^\eps \,,
\end{equation}
where the centered transport operator
is defined by
\begin{equation*}
  \cT f:= \frac{1}{M}\grad_x^{(v)}\cdot(vMf),
\end{equation*}
From here, it is natural to introduce
the weighted space
\begin{equation*}
  \qquad \cH=L^2(\T^n\times\R^n;M\,dx\,dy) \,.
\end{equation*}

Integration by parts gives
\begin{equation*}
  -\int_{\R^n}f L f \,M\,dy=\int_{\R^n}|\grad_yf|^2M \,dy \,.
\end{equation*}
Thus the kernel of $L$ in $L^2(M\,dy)$ consists of functions independent of $y$.
Since $m_\infty^\eps=\Pi\phi_\infty^\eps$ and $\Pi L=0$, the
microscopic and macroscopic parts of \eqref{eq:phi-1} are
\begin{equation*}
  L(\phi_\infty^\eps-m_\infty^\eps)
  =\eps(I-\Pi)\cT\phi_\infty^\eps,
  \qquad \Pi\cT\phi_\infty^\eps=0.
\end{equation*}
We seek a formal expansion
\begin{equation*}
  \phi_\infty^\eps=m_\infty^\eps+\eps\phi_1+\eps^2\phi_2+\cdots,
\end{equation*}
where the corrections depend on $m_\infty^\eps$ and satisfy
$\Pi\phi_i=0$ for $i=1,2,\dots$.
At first order in this construction, the microscopic equation gives
\begin{align*}
  L\phi_1
  &=(I-\Pi)\cT m_\infty^\eps\\
  &=y\cdot(\grad_xm_\infty^\eps+am_\infty^\eps)
  +m_\infty^\eps\,(y\otimes y-\Id):S.
\end{align*}
The Maxwellian projection $\Pi\cT m_\infty^\eps
=b\cdot\grad_xm_\infty^\eps$ remains in the macroscopic equation,
where it is balanced by the divergence of the microscopic flux.

To solve the equation at order $\eps$, we use
\begin{equation*}
  Ly=-y,\qquad L(y\otimes y-\Id)=-2(y\otimes y-\Id).
\end{equation*}

It follows that
\begin{align*}
  \phi_1
  &= -y\cdot(\grad_xm_\infty^\eps + a m_\infty^\eps)
  -\frac12m_\infty^\eps (y\otimes y-\Id):S \\
  &= g[m_\infty^\eps],
\end{align*}
where $g$ is defined in \eqref{eq:intro-corrector}.
The approximation~\eqref{eq:rho-approx-m} then follows.

By integration by parts and the vanishing of odd Gaussian moments, we have
\begin{gather*}
  \int_{\R^n}y_iy_jM\,dy =-\int_{\R^n}y_i\partial_{y_j}M\,dy =
  \delta_{ij} \,, \\
  \int_{\R^n}y_i(y_jy_k-\delta_{jk})M\,dy = 0 \,.
\end{gather*}
It follows that
\begin{align*}
  \int_{\R^n} y_i \phi_1 M \,dy
  &=-\sum_{j=1}^n \left( \partial_{x_j} m_\infty^\eps + a_jm_\infty^\eps \right)
  \int_{\R^n}y_iy_jM\,dy\\
  &\qquad-\frac12 m_\infty^\eps\sum_{j,k=1}^n S_{jk}
  \int_{\R^n} y_i (y_j y_k-\delta_{jk}) M \, dy\\
  &=-\partial_{x_i}m_\infty^\eps-a_im_\infty^\eps.
\end{align*}
Note that the quadratic term in $\phi_1$ contributes no flux.

The macroscopic equation is the exact conservation law
\begin{equation*}
  \grad_x\cdot\int_{\R^n}v\rho_\infty^\eps\,dv=0.
\end{equation*}
Substituting the ansatz into the flux gives, formally,
\begin{align*}
  \int_{\R^n}v\rho_\infty^\eps\,dv
  &=bm_\infty^\eps+\eps\int_{\R^n}y\phi_1M\,dy+\cO(\eps^2)\\
  &=bm_\infty^\eps-\eps(\grad_xm_\infty^\eps+am_\infty^\eps)+\cO(\eps^2)\\
  &=Fm_\infty^\eps-\eps\grad_xm_\infty^\eps+\cO(\eps^2).
\end{align*}
So, formally, up to order~$\cO(\eps^2)$,
\begin{equation*}
  \grad_x\cdot\bigl(Fm_\infty^\eps-\eps\grad_x m_\infty^\eps\bigr)=0 \,,
\end{equation*}
which is exactly \eqref{eq:stationary-approx} after replacing
$m_\infty^\eps$ by $u_\infty^\eps$.

We now make a separate formal ansatz for the corrected stationary
density,
\begin{equation*}
  u_\infty^\eps=u_0+\eps u_1+\cdots,
\end{equation*}
with
$\int_{\T^n}u_0\,dx=1$ and $\int_{\T^n}u_i\,dx=0$ for $i=1,2,\dots$.
This macroscopic expansion is not required for the Chapman--Enskog
closure, and we do not assume that it exists.
Collecting the terms of orders $1$ and $\eps$ in
equation~\eqref{eq:stationary-u} gives
\begin{align*}
  \cO(1):\quad &b\cdot\grad_xu_0=0,\\
  \cO(\eps):\quad &b\cdot\grad_xu_1=\Delta_xu_0+\grad_x\cdot(au_0)=Gu_0.
\end{align*}
Thus, $u_0$ is a first integral of $b$, and transport alone does not
determine it.
At order $\eps$, we recover \eqref{eq:limit-transport-corrector},
with $u_1$ in place of $\chi$.
With the stated normalization, this equation determines $u_1$ only up
to a zero-mean first integral of $b$.
For $\varphi\in\cI_b$, integration by parts and $\grad_x\cdot b=0$ give
\begin{equation*}
  \int_{\T^n}\varphi\,b\cdot\grad_xu_1\,dx
  =-\int_{\T^n}u_1\,b\cdot\grad_x\varphi\,dx=0.
\end{equation*}
Since $Gu_0=b\cdot\grad_xu_1$, another integration by parts on the torus gives
\begin{align*}
  0=\int_{\T^n}\varphi Gu_0\,dx
  &=\int_{\T^n}\varphi\bigl(\Delta_xu_0+\grad_x\cdot(au_0)\bigr)\,dx\\
  &=-\int_{\T^n}\grad_xu_0\cdot\grad_x\varphi\,dx
  -\int_{\T^n}au_0\cdot\grad_x\varphi\,dx\\
  &=-\int_{\T^n}(\grad_xu_0+au_0)\cdot\grad_x\varphi\,dx.
\end{align*}
Together with $\int_{\T^n}u_0\,dx=1$, this gives
\eqref{eq:selected-limit-weak}.
The selection rule of Theorem~\ref{thm:selected-stationary-limit} is
therefore a necessary condition for solving
equation~\eqref{eq:limit-transport-corrector}.

Without the acceleration correction, the same calculation gives
the formal leading profile $\widetilde u_0\in\cI_b$ and
\begin{equation*}
  \int_{\T^n}\grad_x\widetilde u_0\cdot\grad_x\varphi\,dx=0
  \qquad\text{for every }\varphi\in\cI_b.
\end{equation*}
Taking $\varphi=\widetilde u_0$, we obtain
\begin{equation*}
  \int_{\T^n}|\grad_x\widetilde u_0|^2\,dx=0.
\end{equation*}
The conditions $\int_{\T^n}\widetilde u_0\,dx=1$ and $|\T^n|=1$
then give $\widetilde u_0\equiv1$.

\begin{remark}
  \label{rem:gaussian-profile}
  Physically, the flux is the spatial density times the local mean
  velocity.
  Therefore, a local Gaussian in the velocity $v$, with
  spatial marginal $u_\infty^\eps$ and corrected flux
  $Fu_\infty^\eps-\eps\grad_xu_\infty^\eps$, has mean velocity
  \begin{equation*}
    \bar v^\eps
    =\frac{Fu_\infty^\eps-\eps\grad_xu_\infty^\eps}{u_\infty^\eps}
    =b-\eps\bigl(a+\grad_x\log u_\infty^\eps\bigr).
  \end{equation*}

  For $\eps$ sufficiently small that $\Id+\eps S$ is positive
  definite, we define
  \begin{equation*}
    (\Sigma^\eps)^{-1}=\Id+\eps S.
  \end{equation*}
  Since $\trace S=\grad_x\cdot b=0$, we have $\det\Sigma^\eps=1+\cO(\eps^2)$.
  For $y=v-b(x)$, we have
  \begin{align*}
    -\tfrac12(v-\bar v^\eps)^\top(\Sigma^\eps)^{-1}(v-\bar v^\eps)
    &=-\tfrac12|y|^2
    -\eps\left[y\cdot\bigl(a+\grad_x\log u_\infty^\eps\bigr)
    +\tfrac12y\cdot Sy\right]
    +\cO(\eps^2).
  \end{align*}
  Using $y\cdot Sy=(y\otimes y-\Id):S$, we obtain
  \begin{align*}
    & \frac{u_\infty^\eps(x)}{(2\pi)^{n/2}\sqrt{\det\Sigma^\eps}}
    \exp\Bigl(
      -\tfrac12(v-\bar v^\eps)^\top(\Sigma^\eps)^{-1}(v-\bar v^\eps)
    \Bigr)\\
    &=
    M(y)\bigl(u_\infty^\eps(x)+\eps g[u_\infty^\eps](x,y)\bigr)
    +\cO(\eps^2).
  \end{align*}
  This is another heuristic justification for~\eqref{eq:rho-approx-u}.
\end{remark}

\subsection{Strategy of the proofs}
\label{sec:ideas}

The proofs follow the computations of Section~\ref{sec:formal},
without assuming that either formal expansion exists.
Theorem~\ref{thm:stationary-bounds} gives two-sided bounds and an
$H^1$ bound for $u_\infty^\eps$, uniformly in $\eps$, for every dimension $n$.
Since $F=b-\eps a$, division of \eqref{eq:stationary-approx} by $\eps$ gives
\begin{equation*}
  \frac1\eps
  b\cdot\grad_xu_\infty^\eps-\grad_x\cdot(au_\infty^\eps)-\Delta_xu_\infty^\eps=0.
\end{equation*}
For $\Phi\in C^2((0,\infty))$, testing against $\Phi'(u_\infty^\eps)$
removes the
transport term:
\begin{equation*}
  \frac1\eps\int_{\T^n}\Phi'(u_\infty^\eps)\,b\cdot\grad_xu_\infty^\eps\,dx
  =\frac1\eps\int_{\T^n}b\cdot\grad_x\bigl(\Phi(u_\infty^\eps)\bigr)\,dx
  =-\frac1\eps\int_{\T^n}\Phi(u_\infty^\eps)\,\grad_x\cdot b\,dx=0.
\end{equation*}
Integration by parts in the diffusion and acceleration terms then gives
\begin{equation*}
  \int_{\T^n}\Phi''(u_\infty^\eps)|\grad_xu_\infty^\eps|^2\,dx
  =-\int_{\T^n}u_\infty^\eps\Phi''(u_\infty^\eps)\,a\cdot\grad_xu_\infty^\eps\,dx.
\end{equation*}
For $\Phi(s)=s^2/2$, this becomes
\begin{equation*}
  \|\grad_xu_\infty^\eps\|_{L^2}^2
  =-\int_{\T^n}au_\infty^\eps\cdot\grad_xu_\infty^\eps\,dx
  =\frac12\int_{\T^n}(\grad_x\cdot a)\bigl(u_\infty^\eps\bigr)^2\,dx.
\end{equation*}
Similar calculations with different $\Phi$'s are crucial for the Moser
iteration in Theorem~\ref{thm:stationary-bounds}.

For the kinetic comparison,
inspired by~\eqref{eq:rho-approx-u} and Remark~\ref{rem:gaussian-profile},
we use the auxiliary function
$u_\infty^\eps+\eps g[u_\infty^\eps]$ and set
\begin{equation*}
  h=\phi_\infty^\eps-u_\infty^\eps-\eps g[u_\infty^\eps],
  \qquad q=\Pi h,\qquad r=(I-\Pi)h.
\end{equation*}
The corresponding error in the physical variables is
\begin{equation*}
  \rho_\infty^\eps-M_b(u_\infty^\eps+\eps g[u_\infty^\eps])=M_b(q+r).
\end{equation*}
Since $\Pi g[u_\infty^\eps]=0$,
the marginal error satisfies
\begin{equation*}
  q=m_\infty^\eps-u_\infty^\eps \,.
\end{equation*}
For $f\in C^\infty(\T^n)$, define the kinetic residual by
\begin{equation}
  R[f]:=Gf+\cT g[f],
  \label{eq:kinetic-residual-def}
\end{equation}
where $G$ is given by \eqref{eq:limiting-residual}.
For $f=u_\infty^\eps$, the error equation is
\begin{equation*}
  \cT h-\frac1\eps Lh=-\eps R[u_\infty^\eps].
\end{equation*}

Applying the Maxwellian projection to the error equation
gives the conservation law
\begin{equation*}
  \grad_x\cdot\bigl(bq+\Pi(yr)\bigr)=0.
\end{equation*}
We write this equation in terms of the corrected diffusion operator
by defining the flux defect
\begin{align*}
  \cD_\eps
  &:=\int_{\R^n}(b+y)hM\,dy
  -\bigl[bq-\eps(\grad_xq+aq)\bigr]\\
  &=\Pi(yr)+\eps(\grad_xq+aq).
\end{align*}
Substituting $\Pi(y r)$ into the preceding conservation law gives
\begin{equation*}
  \cL_\eps q
  =\grad_x\cdot\bigl[bq-\eps(\grad_xq+aq)\bigr]
  =-\grad_x\cdot\cD_\eps.
\end{equation*}
The marginal error $q$ then satisfies
\begin{equation*}
  \|q\|_{H^1}
  \lesssim\eps^{-1}\|\cL_\eps q\|_{H^{-1}}
  \leq\eps^{-1}\|\cD_\eps\|_{L^2}.
\end{equation*}
Thus, an $\cO(\eps^2)$ bound on $\|\cD_\eps\|_{L^2}$ gives an
$\cO(\eps)$ bound on $\|m_\infty^\eps-u_\infty^\eps\|_{H^1}$.

For the selected limit, the uniform $H^1$ bound gives weak $H^1$ and
strong $L^2$ subsequential convergence.
Every limit point is a first integral of $b$, because
\begin{equation*}
  b\cdot\grad_xu_\infty^\eps=\eps Gu_\infty^\eps\longrightarrow0
  \qquad\text{in }H^{-1}.
\end{equation*}
Testing \eqref{eq:stationary-approx} against $\varphi\in\cI_b$
removes transport and gives
\begin{equation*}
  \int_{\T^n}(\grad_xu_\infty^\eps+au_\infty^\eps)\cdot\grad_x\varphi\,dx=0.
\end{equation*}
Passing to the limit yields \eqref{eq:selected-limit-weak}.
We prove uniqueness by a quotient argument with truncated test
functions (Lemma~\ref{lem:limit-uniqueness}), so every limit point is $u_0$.
The energy identities then give
\begin{equation*}
  \|\grad_xu_\infty^\eps\|_{L^2}^2
  =\frac12\int_{\T^n}(\grad_x\cdot a)\bigl(u_\infty^\eps\bigr)^2\,dx
  \longrightarrow\frac12\int_{\T^n}(\grad_x\cdot a)u_0^2\,dx
  =\|\grad_xu_0\|_{L^2}^2.
\end{equation*}
Together with weak $H^1$ convergence, this proves strong $H^1$ convergence.

For the rate, let $\chi\in V$  and set $w=u_\infty^\eps-u_0-\eps\chi\in V$.
Using $\cL_\eps u_\infty^\eps=0$ and $b\cdot\grad_xu_0=0$, we obtain
\begin{equation*}
  \cL_\eps w=\eps(Gu_0-b\cdot\grad_x\chi)+\eps^2G\chi.
\end{equation*}
The resolvent estimate and $\|G\chi\|_{H^{-1}}\lesssim\|\chi\|_{H^1}$ give
\begin{equation*}
  \|u_\infty^\eps-u_0\|_{H^1}
  \lesssim\|Gu_0-b\cdot\grad_x\chi\|_{H^{-1}}+\eps\|\chi\|_{H^1}.
\end{equation*}
An exact corrector therefore gives an $\cO(\eps)$ rate.
For the converse, the approximate corrector
\begin{equation*}
  \chi_\eps=\frac{u_\infty^\eps-u_0}{\eps}\in V
\end{equation*}
satisfies
\begin{equation*}
  b\cdot\grad_x\chi_\eps=Gu_\infty^\eps,\qquad
  Gu_0-b\cdot\grad_x\chi_\eps=-G(u_\infty^\eps-u_0).
\end{equation*}
If $\|u_\infty^\eps-u_0\|_{H^1}=\cO(\eps)$, then $\chi_\eps$ is
bounded in $H^1$,
and a weakly convergent subsequence yields an exact transport corrector.

\section{The Maxwellian projection and the kinetic corrector}
\label{sec:approximation}
In this section, we discuss basic properties of the Maxwellian
projection and the kinetic corrector.

\subsection{Maxwellian projection and centered transport}

We write $y=v-b(x)$ and
\begin{equation}
  \phi_\infty^\eps(x,y)
  =\frac{\rho_\infty^\eps(x,b(x)+y)}{M(y)}.
  \label{eq:approx-1}
\end{equation}
We use $L$ and $\cH$ from Section~\ref{sec:formal} and the Maxwellian
projection $\Pi$ defined in the introduction.
The inner product on $\cH$ is
\begin{equation*}
  \ip{f}{g}_{\cH}:=\int_{\T^n\times\R^n}fg\,M\,dx\,dy \,.
\end{equation*}
Note that
\begin{equation*}
  \left\|\frac{\Psi(x,b(x)+y)}{M(y)} \right\|_{\cH}^2
  =\int_{\T^n\times\R^n} \frac{|\Psi(x,b(x)+y)|^2}{M(y)}\,dx\,dy
  =\|\Psi\|_{L^2(M_b^{-1})}^2 \,.
\end{equation*}
In particular, for every $f\in L^2(\T^n)$,
\begin{equation}
  \|\rho_\infty^\eps-M_bf\|_{L^2(M_b^{-1})}
  =\|\phi_\infty^\eps-f\|_{\cH},
  \qquad
  \|M_bf\|_{L^2(M_b^{-1})}=\|f\|_{L^2}.
  \label{eq:centered-isometry}
\end{equation}
For $f,g\in\cH$, the identity $\int_{\R^n}M\,dy=1$ gives
\begin{equation*}
  \Pi^2f=\Pi f,
  \qquad
  \ip{\Pi f}{g}_{\cH}
  =\int_{\T^n}(\Pi f)(\Pi g)\,dx
  =\ip{f}{\Pi g}_{\cH}.
\end{equation*}
As $\Pi\phi_\infty^\eps=m_\infty^\eps$,
for every $f\in L^2(\T^n)$,
\begin{equation*}
  \|\phi_\infty^\eps-f\|_{\cH}^2
  =\|m_\infty^\eps-f\|_{\cH}^2
  +\|(I-\Pi)\phi_\infty^\eps\|_{\cH}^2
  =\|m_\infty^\eps-f\|_{L^2}^2
  +\|(I-\Pi)\phi_\infty^\eps\|_{\cH}^2 \,.
\end{equation*}
By \eqref{eq:centered-isometry}, this is \eqref{eq:intro-splitting}.

We first record a few different ways of writing the centered transport operator.

\begin{lemma}
  Let
  \begin{equation*}
    \cB(x,y):=(D_xb)(b+y),\qquad W(x,y):=y\cdot\cB(x,y) \,.
  \end{equation*}
  We then have
  \begin{align}
    \cT f
    &=M^{-1}\grad_x^{(v)}\cdot(vMf) \nonumber \\
    &=(b+y)\cdot\grad_x f-M^{-1}\grad_y\cdot(M\cB f)
    \label{eq:T}\\
    &=(b+y)\cdot\grad_x f-\cB\cdot\grad_y f+Wf.
    \label{eq:T-decomposition}
  \end{align}
\end{lemma}

\begin{proof}
  Since $y=v-b(x)$, we have
  \begin{equation}
    \grad_x^{(v)}
    =
    \grad_x-(D_xb)^\top\grad_y.
    \label{eq:chain-rule-centered}
  \end{equation}
  Applying \eqref{eq:chain-rule-centered} to
  $v\cdot\grad_x^{(v)}(Mf)$ gives \eqref{eq:T}, since
  $\grad_y\cdot\cB=\operatorname{tr}(D_xb)=0$.
  Expanding the velocity divergence with $\grad_y M=-yM$ gives
  \eqref{eq:T-decomposition}.
\end{proof}

\begin{lemma}
  \label{lem:T-structure}
  In $y$, $\cB$ is affine and $W$ is a polynomial of degree at most two.
  Moreover,
  \begin{equation*}
    \Pi W=\grad_x\cdot b=0 \,.
  \end{equation*}
  For every multi-index $\alpha$,
  \begin{equation}
    |\partial_x^\alpha\cB(x,y)|\leq C_{b,\alpha}(1+|y|),
    \qquad
    |\partial_x^\alpha W(x,y)|\leq C_{b,\alpha}(1+|y|)^2.
    \label{eq:B-W-bounds}
  \end{equation}
  For smooth $f$ for which integration by parts and differentiation
  under the integral are justified,
  \begin{align}
    \ip{\cT f}{f}_{\cH}
    &=\frac12\int_{\T^n\times\R^n}Wf^2M\,dx\,dy,
    \label{eq:T-symmetric-part}\\
    \Pi\cT f
    &=\grad_x\cdot\int_{\R^n}(b+y)fM\,dy,
    \label{eq:T-projection}\\
    \Pi(y_i\cT f)
    &=\grad_x\cdot\Pi\bigl(y_i(b+y)f\bigr)+\Pi(\cB_i f),
    \qquad 1\leq i\leq n.
    \label{eq:T-first-moment}
  \end{align}
\end{lemma}
\begin{remark}
  Equation~\eqref{eq:T-projection} says that the Maxwellian
  projection of the centered transport equals
  the spatial divergence of the physical flux, with physical velocity
  $v=b+y$.
\end{remark}

\begin{proof}
  The definitions of $\cB$ and $W$ and smoothness of $b$ give the
  polynomial degrees and bounds in \eqref{eq:B-W-bounds}.
  Since $\int_{\R^n}y_iM\,dy=0$ and $\int_{\R^n}y_i y_jM\,dy=\delta_{ij}$,
  \begin{align*}
    \Pi W
    &=\int_{\R^n}y\cdot(D_xb)(b+y)\,M\,dy\\
    &=\sum_{i,j}\partial_{x_j}b_i
    \int_{\R^n}y_i(b_j+y_j)M\,dy\\
    &=\sum_i\partial_{x_i}b_i
    =\grad_x\cdot b=0.
  \end{align*}

  Since $\grad_x^{(v)}\cdot(vM_bf)=v\cdot\grad_x^{(v)}(M_bf)$,
  integration by parts in $x$ at fixed $v$ gives
  \begin{equation*}
    \ip{\cT f}{g}_{\cH}
    =
    \int v\cdot\grad_x^{(v)}(M_bf)\,g\,dx\,dv
    =
    -\int M_bf\,v\cdot\grad_x^{(v)}g\,dx\,dv.
  \end{equation*}
  By \eqref{eq:chain-rule-centered} and $v=b+y$,
  \begin{equation*}
    v\cdot\grad_x^{(v)}g
    =
    (b+y)\cdot\bigl(\grad_xg-(D_xb)^\top\grad_yg\bigr).
  \end{equation*}
  Therefore,
  \begin{equation}
    \ip{\cT f}{g}_{\cH}
    =
    -\ip{f}{(b+y)\cdot\bigl(\grad_xg-(D_xb)^\top\grad_yg\bigr)}
    _{\cH}.
    \label{eq:T-adjoint}
  \end{equation}

  By~\eqref{eq:T-decomposition} and~\eqref{eq:T-adjoint},
  \begin{align*}
    \ip{\cT f}{f}_{\cH}
    &=\ip{(b+y)\cdot\grad_xf-\cB\cdot\grad_yf}{f}_{\cH}
    +\ip{Wf}{f}_{\cH}\\
    &= - \ip{\cT f}{f}_{\cH} + \ip{Wf}{f}_{\cH}\,,
  \end{align*}
  which is~\eqref{eq:T-symmetric-part}.

  For a polynomial $p=p(y)$, multiply \eqref{eq:T} by $pM$ and
  integrate in $y$. Using $\grad_x\cdot b=0$ and integrating by parts
  in $y$ gives
  \begin{align}
    \Pi(p\,\cT f)
    &=\int_{\R^n}p(b+y)\cdot\grad_xf\,M\,dy
    -\int_{\R^n}p\,\grad_y\cdot(M\cB f)\,dy\nonumber\\
    &=\grad_x\cdot\Pi\bigl(p(b+y)f\bigr)
    +\Pi\bigl((\cB\cdot\grad_yp)f\bigr).
    \label{eq:T-polynomial-moment}
  \end{align}
  Equations \eqref{eq:T-projection} and \eqref{eq:T-first-moment}
  follow by taking $p=1$ and $p=y_i$, respectively.
\end{proof}

\subsection{Properties of the kinetic corrector}

\begin{lemma}
  \label{lem:corrector-identities}
  For a smooth spatial function $f=f(x)$, the problem
  \begin{equation}
    Lh=(I-\Pi)\cT f,\qquad \Pi h=0
    \label{eq:corrector-cell-problem}
  \end{equation}
  has a unique solution $h\in\cH$, given by the kinetic corrector
  $h=g[f]$ defined in \eqref{eq:intro-corrector}.
  Its moments satisfy
  \begin{equation}
    \begin{gathered}
      \Pi g[f]=0,\qquad
      \int_{\R^n}yMg[f]\,dy=-(\grad_xf+af),\\
      \int_{\R^n}y\otimes y\,Mg[f]\,dy=-fS.
    \end{gathered}
    \label{eq:g-corrector-moments}
  \end{equation}
  The physical flux associated with $f+\eps g[f]$ is
  \begin{equation}
    \int_{\R^n}(b+y)M(y)(f+\eps g[f])\,dy
    =bf-\eps(\grad_xf+af)
    =Ff-\eps\grad_xf.
    \label{eq:Q-flux}
  \end{equation}
\end{lemma}

\begin{proof}
  For existence, we show that
  \begin{equation*}
    Lg[f] = (I - \Pi)\cT f \,. %
  \end{equation*}
  Since $L=\Delta_y-y\cdot\grad_y$, we have
  \begin{equation*}
    Ly=-y,\qquad
    L(y\otimes y-\Id)=-2(y\otimes y-\Id).
  \end{equation*}
  Applying these identities to \eqref{eq:intro-corrector} gives
  \begin{equation}
    \label{eq:gf}
    Lg[f]=y\cdot(\grad_xf+af)+f(y\otimes y-\Id):S \,.
  \end{equation}
  Since $f$ is independent of $y$, we have $\grad_yf=0$, so
  \eqref{eq:T-decomposition} reduces to
  \begin{equation*}
    \cT f=(b+y)\cdot\grad_xf+Wf.
  \end{equation*}
  By the definitions of $W$ and $a=(D_xb)b$,
  \begin{equation*}
    W=y\cdot(D_xb)(b+y)=y\cdot a+(y\otimes y):D_xb.
  \end{equation*}
  Since $y\otimes y$ is symmetric and
  $\operatorname{tr}S=\grad_x\cdot b=0$, we have
  \begin{equation*}
    (y\otimes y):D_xb=(y\otimes y):S=(y\otimes y-\Id):S.
  \end{equation*}
  Substituting these identities gives
  \begin{align*}
    \cT f
    &=b\cdot\grad_xf+y\cdot\grad_xf
    +f\,y\cdot a+f(y\otimes y-\Id):S\\
    &=b\cdot\grad_xf
    +y\cdot(\grad_xf+af)+f(y\otimes y-\Id):S.
  \end{align*}
  The last two terms have zero Maxwellian projection, so
  $\Pi\cT f=b\cdot\grad_xf$.
  Combining this with~\eqref{eq:gf}  proves
  \eqref{eq:corrector-cell-problem}.
  Uniqueness follows because the kernel of $L$ consists of functions
  independent of $y$.

  The zero and first moments follow from
  $\int_{\R^n}y_iy_jM\,dy=\delta_{ij}$ and the vanishing of odd
  Gaussian moments.
  For the second moment, substituting \eqref{eq:intro-corrector} gives
  \begin{align*}
    \int_{\R^n}y_iy_jMg[f]\,dy
    &=-\sum_{k=1}^n(\partial_{x_k}f+a_kf)
    \int_{\R^n}y_iy_jy_kM\,dy\\
    &\quad-\frac f2\sum_{k,\ell=1}^n S_{k\ell}
    \int_{\R^n}y_iy_j(y_ky_\ell-\delta_{k\ell})M\,dy.
  \end{align*}
  The first integral vanishes because $y_iy_jy_k$ is odd under
  $y\mapsto-y$ and $M$ is even.
  For the remaining integral, the Gaussian fourth-moment identity gives
  \begin{align*}
    \int_{\R^n}y_iy_j(y_ky_\ell-\delta_{k\ell})M\,dy
    &=\delta_{ij}\delta_{k\ell}
    +\delta_{ik}\delta_{j\ell}+\delta_{i\ell}\delta_{jk}
    -\delta_{k\ell}\delta_{ij}\\
    &=\delta_{ik}\delta_{j\ell}+\delta_{i\ell}\delta_{jk}.
  \end{align*}
  Therefore, using the symmetry of $S$,
  \begin{align*}
    \int_{\R^n}y_iy_jMg[f]\,dy
    &=-\frac f2\sum_{k,\ell=1}^n S_{k\ell}
    (\delta_{ik}\delta_{j\ell}+\delta_{i\ell}\delta_{jk})\\
    &=-\frac f2(S_{ij}+S_{ji})
    =-fS_{ij}.
  \end{align*}
  Finally, \eqref{eq:Q-flux} follows from the zero and first moments.
\end{proof}

We now compute the exact norm of the corrector.

\begin{lemma}
  \label{lem:corrector-coercivity}
  For $f\in H^1(\T^n)$,
  \begin{equation}
    \left\|g[f]\right\|_{\cH}^2
    =\left\|\grad_xf+af\right\|_{L^2}^2
    +\frac12\left\|fS\right\|_{L^2}^2.
    \label{eq:corrector-norm}
  \end{equation}
  In particular, $\|g[f]\|_{\cH}\leq C_b\|f\|_{H^1}$.
  Furthermore, $S\equiv0$ on $\T^n$ if and only if $b$ is constant.
\end{lemma}

\begin{proof}
  To simplify our notation, we write $A=D_xb$.
  The two terms of $g[f]$ in \eqref{eq:intro-corrector} are
  orthogonal in $L^2(M\,dy)$, because one has Hermite degree one and
  the other has Hermite degree two.
  Therefore
  \begin{equation*}
    \left\|g[f]\right\|_{\cH}^2
    =
    \left\|y\cdot(\grad_xf+af)\right\|_{\cH}^2
    +
    \frac14
    \left\|f\,(y\otimes y-\Id):A\right\|_{\cH}^2.
  \end{equation*}
  Since $\int_{\R^n}y_iy_jM\,dy=\delta_{ij}$, the first term equals
  $\|\grad_xf+af\|_{L^2}^2$.
  For each fixed $x$, the Gaussian fourth-moment identity gives
  \begin{align*}
    \left\|(y\otimes y-\Id):A\right\|_{L^2(M\,dy)}^2
    & =
    A_{ij}A_{k\ell}
    \int_{\R^n}
    (y_iy_j-\delta_{ij})
    (y_ky_\ell-\delta_{k\ell})
    M\,dy                      \\
    & =
    A_{ij}A_{k\ell}
    (\delta_{ik}\delta_{j\ell}
      +
    \delta_{i\ell}\delta_{jk}) \\
    & =
    |A|^2+A:A^\top
    =
    2|S|^2.
  \end{align*}
  Thus the second term equals $\frac12\|fS\|_{L^2}^2$, which proves
  \eqref{eq:corrector-norm}.
  The bound $\|g[f]\|_{\cH}\leq C_b\|f\|_{H^1}$ follows because $a$
  and $S$ are bounded.

  It remains to identify the null case.
  If $S\equiv0$, then
  \begin{equation*}
    \partial_{x_i}b_j+\partial_{x_j}b_i=0
    \qquad\text{for all }i,j.
  \end{equation*}
  This is the Killing equation, which says that the flow of $b$
  preserves distances.
  Let $N_{kij}=\partial_{x_k}\partial_{x_i}b_j$.
  Then $N$ is symmetric in its first two indices.
  Differentiating the Killing relation shows that $N$ is
  antisymmetric in its last two indices.
  Thus
  \begin{equation*}
    N_{kij}=N_{ikj}=-N_{ijk}=-N_{jik}=N_{jki}=N_{kji}=-N_{kij},
  \end{equation*}
  so $N\equiv0$, that is, $D_x^2b\equiv0$.
  Therefore $A$ is a constant antisymmetric matrix, and $b(x)=Ax+b_0$
  for some $b_0\in\R^n$.
  Periodicity on $\T^n$ forces $A=0$.
  Thus $b$ is constant.
  The converse is immediate.
\end{proof}

\subsection{The exact residual and error equations}
Let
\begin{equation*}
  f_\infty^\eps=u_\infty^\eps+\eps g[u_\infty^\eps] \,.
\end{equation*}
By \eqref{eq:kinetic-residual-def} with $f=u_\infty^\eps$,
\begin{equation*}
  R[u_\infty^\eps]=Gu_\infty^\eps+\cT g[u_\infty^\eps].
\end{equation*}

\begin{proposition}
  \label{prop:stationary-profile}
  It is true that
  \begin{equation}
    \cT f_\infty^\eps-\frac1\eps Lf_\infty^\eps
    =\eps R[u_\infty^\eps],\qquad \Pi R[u_\infty^\eps]=0.
    \label{eq:stationary-profile-residual}
  \end{equation}
  If
  \begin{equation*}
    h^\eps=\phi_\infty^\eps-f_\infty^\eps,
  \end{equation*}
  then
  \begin{equation}
    \cT h^\eps-\frac1\eps Lh^\eps=-\eps R[u_\infty^\eps],
    \qquad
    \int_{\T^n\times\R^n}h^\eps M\,dx\,dy=0.
    \label{eq:stationary-error-equation}
  \end{equation}
\end{proposition}

\begin{proof}
  For $f\in C^\infty(\T^n)$, we have $Lf=0$, so
  \eqref{eq:corrector-cell-problem} and
  \eqref{eq:T-projection} give
  \begin{align*}
    \left(\cT-\frac1\eps L\right)(f+\eps g[f])
    &=\cT f-Lg[f]+\eps\cT g[f]\\
    &=b\cdot\grad_x f+\eps\cT g[f]\\
    &=\cL_\eps f+\eps R[f],
  \end{align*}
  by \eqref{eq:Leps-def} and \eqref{eq:kinetic-residual-def}.
  By \eqref{eq:T-projection} and \eqref{eq:g-corrector-moments},
  \begin{equation*}
    \Pi R[f]=Gf+\Pi\cT g[f]
    =Gf-\grad_x\cdot(\grad_x f+af)=0.
  \end{equation*}
  Taking $f=u_\infty^\eps$ and using $\cL_\eps u_\infty^\eps=0$
  gives \eqref{eq:stationary-profile-residual}.
  Subtracting \eqref{eq:stationary-profile-residual} from
  $\cT\phi_\infty^\eps-\eps^{-1}L\phi_\infty^\eps=0$,
  which follows from \eqref{eq:phi-1}, gives the error equation.
  The mass normalization and $\Pi g[u_\infty^\eps]=0$ give the zero total
  mass of $h^\eps$.
\end{proof}

Next, we record the weighted regularity of the relative stationary density,
the error, and the residual in the following class of smooth functions
\begin{equation*}
  \cS_M:=\left\{
    f\in C^\infty(\T^n\times\R^n):
    \begin{array}{l}
      (1+|y|)^N\partial_x^\alpha\partial_y^\beta f\in\cH\\
      \text{for all }N\geq0\text{ and }\alpha,\beta\in\mathbb{N}_0^n
    \end{array}
  \right\}.
\end{equation*}

\begin{lemma}
  \label{lem:stationary-kinetic-smoothness}
  For each fixed $0<\eps\leq1$, the functions $\phi_\infty^\eps$,
  $h^\eps$, and $R[u_\infty^\eps]$ belong to $\cS_M$.
\end{lemma}

\begin{proof}
  The statement for $\phi_\infty^\eps$ is proved in
  Appendix~\ref{app:weighted-smoothness}.
  The function $u_\infty^\eps$ is smooth on $\T^n$, so $f_\infty^\eps$ and
  $R[u_\infty^\eps]$ are polynomials in $y$ with smooth coefficients in $x$.
  Gaussian moments of all orders are finite, so both functions belong
  to $\cS_M$.
  Therefore $h^\eps=\phi_\infty^\eps-f_\infty^\eps$ belongs to $\cS_M$ as well.
\end{proof}

\section{Estimates for the corrected approximation}
\label{sec:macroscopic-bounds}

In this section,
we prove the uniform two-sided bounds
and an $H^1$ estimate
for the solution $u_\infty^\eps$ of \eqref{eq:stationary-u}.
We then obtain a resolvent estimate of $\cL_\eps$ on mean-zero
functions.
As a consequence, we can control
the second and third
derivatives of $u_\infty^\eps$.

\subsection{Uniform positivity and first derivatives}

In this subsection, we obtain upper and lower bounds to the solutioni
of~\eqref{eq:stationary-u} that are independent of $\eps$.
We use energy estimates and Moser iteration.
Many estimates in this proof start from the same cancellation.
If $\Phi\in C^1((0,\infty))$, then, since $\grad_x\cdot b=0$,
\begin{equation}
  \frac1\eps\int_{\T^n}\Phi'(u)\,b\cdot\grad_xu\,dx
  =
  \frac1\eps\int_{\T^n}b\cdot\grad_x\bigl(\Phi(u)\bigr)\,dx
  =-\frac1\eps\int_{\T^n}\Phi(u)\,\grad_x\cdot b\,dx
  =
  0.
  \label{eq:drift-cancellation}
\end{equation}
Thus the transport term vanishes for every test function of the
form $\Phi'(u)$.

\begin{theorem}
  \label{thm:stationary-bounds}
  Let $u=u_\infty^\eps$ be the normalized solution of \eqref{eq:stationary-u}.
  There are constants $0<c_b<C_b<\infty$, independent of
  $0<\eps\leq1$, such that
  \begin{equation}
    c_b\leq u(x)\leq C_b
    \label{eq:u-uniform-positive}
  \end{equation}
  and
  \begin{equation}
    \left\|\grad_xu\right\|_{L^2}\leq C_b.
    \label{eq:u-H1}
  \end{equation}
\end{theorem}

\begin{proof}
  For each fixed $\eps>0$, the function $u$ is smooth and positive (see
  the discussion after \eqref{eq:stationary-approx}).
  Therefore, all the test functions used below are admissible.

  Let
  \begin{equation}
    \mu=\frac{n}{n-2}\quad(n\geq3),
    \qquad
    \mu=2\quad(n=2) \,.
    \label{eq:mu-def}
  \end{equation}
  By Sobolev embedding~\cite{EvansPartialDifferentialEquations2010}, we have
  \begin{equation}
    \left\|f\right\|_{L^{2\mu}}^2
    \leq
    C_n
    \left(
      \left\|\grad_xf\right\|_{L^2}^2
      +
      \left\|f\right\|_{L^2}^2
    \right) \,.
    \label{eq:sobolev-chi}
  \end{equation}

  \restartsteps
  \step[Entropy bound for $\sqrt u$]
  Considering \eqref{eq:drift-cancellation} with
  $\Phi(s)=s\log s-s$, we have
  \begin{equation*}
    0=\int_{\T^n}\log u\,\Delta_xu\,dx
    +\int_{\T^n}\log u\,\grad_x\cdot(au)\,dx \,.
  \end{equation*}
  Integration by parts gives
  \begin{align*}
    \int_{\T^n}\log u\,\Delta_xu\,dx
    &=-\int_{\T^n}\grad_x\log u\cdot\grad_xu\,dx\\
    &=-\int_{\T^n}\frac{|\grad_xu|^2}{u}\,dx
    =-4\int_{\T^n}\left|\grad_x\sqrt u\right|^2dx \,,
  \end{align*}
  and
  \begin{align*}
    \int_{\T^n}\log u\,\grad_x\cdot(au)\,dx
    &=-\int_{\T^n}\grad_x\log u\cdot au\,dx\\
    &=-\int_{\T^n}a\cdot\grad_xu\,dx
    =\int_{\T^n}(\grad_x\cdot a)\,u\,dx \,.
  \end{align*}
  Substituting these identities into the tested equation and using
  $u>0$ and $\int_{\T^n}u\,dx=1$, we obtain
  \begin{equation}
    4\int_{\T^n}\left|\grad_x\sqrt u\right|^2dx
    =
    \int_{\T^n}(\grad_x\cdot a)\,u\,dx
    \leq
    \left\|\grad_x\cdot a\right\|_{L^\infty}
    \int_{\T^n}u\,dx
    =
    \left\|\grad_x\cdot a\right\|_{L^\infty}.
    \label{eq:entropy-sqrt-u}
  \end{equation}
  Since $\|\sqrt u\|_{L^2}^2=\int_{\T^n}u\,dx=1$, this gives $\|\sqrt
  u\|_{H^1}\leq C_b$.
  Applying \eqref{eq:sobolev-chi} to $f=\sqrt u$, we obtain the initial
  bound for the positive-power iteration,
  \begin{equation}
    \left\|u\right\|_{L^{\mu}}
    =
    \left\|\sqrt u\right\|_{L^{2\mu}}^2
    \leq C_b.
    \label{eq:u-seed}
  \end{equation}

  \step[Positive Moser iteration]
  Let $p>1$.
  We test \eqref{eq:stationary-u} against $u^{p-1}$.
  The transport term vanishes by \eqref{eq:drift-cancellation} with
  $\Phi(s)=s^p/p$.
  The diffusion term gives
  \begin{equation*}
    \int_{\T^n}u^{p-1}\Delta_xu\,dx
    =
    -(p-1)\int_{\T^n}u^{p-2}|\grad_xu|^2\,dx
    =
    -\frac{4(p-1)}{p^2}
    \left\|\grad_xu^{p/2}\right\|_{L^2}^2,
  \end{equation*}
  and the $a$-term gives
  \begin{equation*}
    \int_{\T^n}u^{p-1}\grad_x\cdot(au)\,dx
    =
    -\frac{p-1}{p}\int_{\T^n}a\cdot\grad_x(u^p)\,dx
    =
    \frac{p-1}{p}
    \int_{\T^n}(\grad_x\cdot a)\,u^p\,dx.
  \end{equation*}
  Therefore
  \begin{align}
    \left\|\grad_xu^{p/2}\right\|_{L^2}^2
    &=\frac p4\int_{\T^n}(\grad_x\cdot a)\,u^p\,dx\notag\\
    &\leq
    \frac p4
    \left\|\grad_x\cdot a\right\|_{L^\infty}
    \left\|u\right\|_{L^p}^p
    \leq
    C_bp\left\|u\right\|_{L^p}^p.
    \label{eq:positive-power-energy}
  \end{align}
  Applying \eqref{eq:sobolev-chi} to $f=u^{p/2}$, we obtain
  \begin{equation*}
    \left\|u\right\|_{L^{p\mu}}
    \leq
    \left(C_b(p+1)\right)^{1/p}
    \left\|u\right\|_{L^p}.
  \end{equation*}
  Starting from \eqref{eq:u-seed}, we iterate with $p_k=\mu^{k+1}$ to obtain
  \begin{equation*}
    \|u\|_{L^{p_{k+1}}}
    \leq\prod_{j=0}^{k}\bigl(C_b(p_j+1)\bigr)^{1/p_j}
    \|u\|_{L^\mu}.
  \end{equation*}
  The infinite product
  \begin{equation*}
    \prod_{k=0}^{\infty}
    \left(C_b(p_k+1)\right)^{1/p_k}
  \end{equation*}
  converges, because $\sum_kp_k^{-1}<\infty$ and
  $\sum_kp_k^{-1}\log(p_k+1)<\infty$.
  Letting $k\to\infty$, we obtain
  \begin{equation}
    \left\|u\right\|_{L^\infty}\leq C_b.
    \label{eq:u-upper}
  \end{equation}

  \step[Initial  bound for $u^{-1}$]
  The upper bound and the mass normalization imply that $u$ is
  bounded away from zero on a set of uniformly positive measure.
  To see this, let $E=\{x\in\T^n: u(x)\geq\tfrac12\}$.
  By \eqref{eq:u-upper},
  \begin{equation*}
    1
    =
    \int_{\T^n}u\,dx
    \leq
    C_b\,|E|
    +
    \frac12,
  \end{equation*}
  so that
  \begin{equation}
    |E|\geq m_b:=\frac{1}{2C_b}.
    \label{eq:anchor-set}
  \end{equation}

  We then claim that for every
  $f\in H^1(\T^n)$ and every measurable $E\subset\T^n$ with $|E|\geq m_b>0$,
  \begin{equation}
    \left\|f\right\|_{L^2(\T^n)}
    \leq
    C_{n,m_b}
    \left(
      \left\|\grad_xf\right\|_{L^2(\T^n)}
      +
      \left\|f\right\|_{L^2(E)}
    \right).
    \label{eq:anchored-poincare}
  \end{equation}
  Indeed, letting $\bar f=\int_{\T^n}f\,dx$,
  it follows by Cauchy--Schwarz on $E$ that
  \begin{equation*}
    |\bar f|
    =
    \frac1{|E|}
    \left|
    \int_E(\bar f-f)\,dx + \int_Ef\,dx
    \right|
    \leq
    m_b^{-1/2}
    \left(
    \left\|f-\bar f\right\|_{L^2(\T^n)} + \left\|f\right\|_{L^2(E)} \right) \,.
  \end{equation*}
  By the Poincar\'e inequality $\|f-\bar f\|_{L^2}\leq
  C_n\|\grad_xf\|_{L^2}$, together with $\|f\|_{L^2}\leq\|f-\bar
  f\|_{L^2}+|\bar f|$, we get \eqref{eq:anchored-poincare}.

  Now let $p>0$ and set $w_p=u^{-p/2}$.
  We test \eqref{eq:stationary-u} against $u^{-p-1}$.
  The transport term vanishes by \eqref{eq:drift-cancellation} with
  $\Phi(s)=-s^{-p}/p$.
  The diffusion term is
  \begin{equation*}
    \int_{\T^n}u^{-p-1}\Delta_xu\,dx
    =
    (p+1)\int_{\T^n}u^{-p-2}|\grad_xu|^2\,dx
    =
    \frac{4(p+1)}{p^2}
    \left\|\grad_xw_p\right\|_{L^2}^2,
  \end{equation*}
  while the $a$-term gives
  \begin{equation*}
    \int_{\T^n}u^{-p-1}\grad_x\cdot(au)\,dx
    =
    -\frac{p+1}{p}\int_{\T^n}a\cdot\grad_x(u^{-p})\,dx
    =
    \frac{p+1}{p}
    \int_{\T^n}(\grad_x\cdot a)\,u^{-p}\,dx.
  \end{equation*}
  Therefore, for every $p>0$,
  \begin{align}
    \left\|\grad_xw_p\right\|_{L^2}^2
    &=-\frac p4\int_{\T^n}(\grad_x\cdot a)\,w_p^2\,dx\notag\\
    &\leq
    \frac{p}{4}
    \left\|\grad_x\cdot a\right\|_{L^\infty}
    \left\|w_p\right\|_{L^2}^2
    \leq
    C_bp
    \left\|w_p\right\|_{L^2}^2.
    \label{eq:negative-power-energy}
  \end{align}
  On $E$, we have $w_p\leq2^{p/2}\leq\sqrt2$ for $0<p\leq1$,
  so $\|w_p\|_{L^2(E)}\leq\sqrt2$.
  Combining \eqref{eq:anchored-poincare}, applied to $w_p$, with
  \eqref{eq:negative-power-energy}, we obtain, for $0<p\leq1$,
  \begin{equation*}
    \left\|w_p\right\|_{L^2}
    \leq
    C_b\,p^{1/2}\left\|w_p\right\|_{L^2}
    +
    C_b.
  \end{equation*}
  We choose $p_0\in(0,1]$, depending only on $b$ and $n$, so small that
  $C_bp_0^{1/2}\leq\tfrac12$.
  With $p=p_0$, we absorb the first term on the right-hand side and obtain
  \begin{equation*}
    \int_{\T^n}u^{-p_0}\,dx
    =\|w_{p_0}\|_{L^2}^2\leq C_b.
  \end{equation*}
  Since $p_0$ is independent of $\eps$, this gives
  \begin{equation}
    \left\|u^{-1}\right\|_{L^{p_0}}
    =\left(\int_{\T^n}u^{-p_0}\,dx\right)^{1/p_0}
    \leq C_b.
    \label{eq:inverse-seed}
  \end{equation}

  \step[Negative Moser iteration]
  The energy inequality \eqref{eq:negative-power-energy} holds for every $p>0$.
  Applying \eqref{eq:sobolev-chi} to $w_p$ and then using
  \eqref{eq:negative-power-energy}, we obtain
  \begin{align*}
    \left\|u^{-1}\right\|_{L^{p\mu}}^p
    &=\left(\int_{\T^n}u^{-p\mu}\,dx\right)^{1/\mu}
    =\left\|w_p\right\|_{L^{2\mu}}^2\\
    &\leq C_n\left(
      \left\|\grad_xw_p\right\|_{L^2}^2
      +\left\|w_p\right\|_{L^2}^2
    \right)\\
    &\leq C_b(p+1)\left\|w_p\right\|_{L^2}^2\\
    &=C_b(p+1)\int_{\T^n}u^{-p}\,dx
    =C_b(p+1)\left\|u^{-1}\right\|_{L^p}^p \,.
  \end{align*}
  Taking the $p$th root gives
  \begin{equation*}
    \left\|u^{-1}\right\|_{L^{p\mu}}
    \leq
    \left(C_b(p+1)\right)^{1/p}
    \left\|u^{-1}\right\|_{L^p}.
  \end{equation*}
  We now start from \eqref{eq:inverse-seed} and iterate with
  $p_k=\mu^kp_0$.
  The product of the constants converges as in the positive iteration
  and depends only on $b$ and $n$.
  Letting $k\to\infty$, we obtain $\|u^{-1}\|_{L^\infty}\leq C_b$.
  Together with \eqref{eq:u-upper}, this proves \eqref{eq:u-uniform-positive}.

  \step[First derivatives]
  We test \eqref{eq:stationary-u} against $u$ and use
  \eqref{eq:drift-cancellation} with $\Phi(s)=s^2/2$ to obtain
  \begin{align*}
    \left\|\grad_xu\right\|_{L^2}^2
    &=-\int_{\T^n}au\cdot\grad_xu\,dx
    =\frac12\int_{\T^n}(\grad_x\cdot a)u^2\,dx\\
    &\leq\frac12\left\|\grad_x\cdot a\right\|_{L^\infty}
    \left\|u\right\|_{L^\infty}\left\|u\right\|_{L^1}
    \leq C_b.
  \end{align*}
  Here we used \eqref{eq:u-upper} and the mass normalization.
  This proves \eqref{eq:u-H1}.
\end{proof}

\begin{corollary}[Uniform bounds for the corrector]
  \label{cor:corrector-coercivity}
  Let $S=\frac12\bigl(D_xb+(D_xb)^\top\bigr)$ be the strain-rate tensor.
  For $0<\eps\leq1$, the corrector satisfies
  \begin{equation}
    \frac{c_b}{\sqrt2}
    \left\|S\right\|_{L^2}
    \leq
    \left\|g[u_\infty^\eps]\right\|_{\cH}
    \leq C_b,
    \label{eq:corrector-coercivity}
  \end{equation}
  where $c_b$ is the lower bound in
  Theorem~\ref{thm:stationary-bounds}.
\end{corollary}

\begin{proof}
  Apply Lemma~\ref{lem:corrector-coercivity} with $f=u_\infty^\eps$.
  The lower bound follows from \eqref{eq:corrector-norm} and
  \eqref{eq:u-uniform-positive}.
  The upper bound follows from the same lemma and the uniform $H^1$
  bound given by \eqref{eq:u-uniform-positive} and \eqref{eq:u-H1}.
\end{proof}

\subsection{The macroscopic resolvent estimate}

The following resolvent estimate contains a factor $\eps^{-1}$.
This factor cannot be improved when $b$ has a non-constant first
integral $w\in V$.
Indeed, since $w$ is a first integral of $b$, we have
$b\cdot\grad_xw=0$, and hence \eqref{eq:rate-operator-bounds} gives
\begin{equation*}
  \cL_\eps w=-\eps Gw,
  \qquad
  \|\cL_\eps w\|_{H^{-1}}
  \leq C_G\eps\|w\|_{H^1} \,,
\end{equation*}
which is a matching upper bound in terms of $\cO(\eps)$.
We first prove an $L^2$ estimate using the positive stationary
density as a weight.
We then recover the gradient through the ordinary energy identity.

\begin{lemma}
  \label{lem:resolvent}
  There is a constant $C_R$, depending only on $b$ and the dimension,
  such that for $0<\eps\leq1$ and every $w\in V$,
  \begin{equation}
    \|w\|_{H^1}
    \leq\frac{C_R}{\eps}
    \|\cL_\eps w\|_{H^{-1}}.
    \label{eq:limit-H1-resolvent}
  \end{equation}
  For every $\eps>0$, \eqref{eq:stationary-u} has at most one
  solution in $H^1$ with mass one.
\end{lemma}

\begin{proof}
  \restartsteps
  \step[Weighted $L^2$ bound]
  Following the quadratic relative entropy
  method~\cite{DolbeaultKinderlehrerKowalczyk2002,MichelMischlerPerthame2005},
  we test $\cL_\eps w$ against $\theta:=w/u_\infty^\eps$.
  Since $u_\infty^\eps$ is smooth and strictly positive on $\T^n$,
  $\theta\in H^1$. The zero mean of $w$ gives
  \begin{equation*}
    \int_{\T^n}\theta\,u_\infty^\eps\,dx=\int_{\T^n}w\,dx=0.
  \end{equation*}
  With $\bar\theta:=\int_{\T^n}\theta\,dx$, this zero weighted mean,
  the Poincar\'e inequality, and Theorem~\ref{thm:stationary-bounds} give
  \begin{align*}
    \int_{\T^n}\theta^2u_\infty^\eps\,dx
    &=\min_{\lambda\in\R}\int_{\T^n}(\theta-\lambda)^2u_\infty^\eps\,dx\\
    &\leq\int_{\T^n}(\theta-\bar\theta)^2u_\infty^\eps\,dx
    \leq C_b\|\theta-\bar\theta\|_{L^2}^2\\
    &\leq C_b\|\grad_x\theta\|_{L^2}^2
    \leq \frac{C_b}{c_b}\|\grad_x\theta\|_{L^2(u_\infty^\eps dx)}^2 \,,
  \end{align*}
  where $c_b, C_b$ are constants in Theorem~\ref{thm:stationary-bounds}.
  Since $w=u_\infty^\eps\theta$ and $u_\infty^\eps\leq C_b$,
  \begin{equation*}
    \|w\|_{L^2}^2=\int_{\T^n}(u_\infty^\eps)^2\theta^2\,dx
    \leq C_b\|\theta\|_{L^2(u_\infty^\eps\,dx)}^2.
  \end{equation*}
  The lower bound $u_\infty^\eps\geq c_b$ gives
  \begin{align*}
    \|\theta\|_{H^1}^2
    &=\int_{\T^n}\bigl(\theta^2+|\grad_x\theta|^2\bigr)\,dx\\
    &\leq \frac{1}{c_b}\bigl(\|\theta\|_{L^2(u_\infty^\eps\,dx)}^2
    +\|\grad_x\theta\|_{L^2(u_\infty^\eps\,dx)}^2\bigr).
  \end{align*}
  Applying the weighted Poincar\'e estimate to
  $\|\theta\|_{L^2(u_\infty^\eps\,dx)}^2$
  in both inequalities, we obtain
  \begin{equation}
    \|w\|_{L^2}+\|\theta\|_{H^1}
    \leq
    C_b\|\grad_x\theta\|_{L^2(u_\infty^\eps dx)}.
    \label{eq:q-weighted-poincare}
  \end{equation}
  Let $J_\eps=Fu_\infty^\eps-\eps\grad_xu_\infty^\eps$ be the stationary flux.
  By \eqref{eq:Leps-def} and \eqref{eq:stationary-u}, $\grad_x\cdot
  J_\eps=\cL_\eps u_\infty^\eps=0$.
  By the product rule,
  \begin{align*}
    F w-\eps\grad_x(w)
    &=Fu_\infty^\eps\theta-\eps\theta\grad_x u_\infty^\eps
    -\eps u_\infty^\eps\grad_x\theta\\
    &=\theta\bigl(Fu_\infty^\eps-\eps\grad_x u_\infty^\eps\bigr)
    -\eps u_\infty^\eps\grad_x\theta\\
    &=\theta J_\eps-\eps u_\infty^\eps\grad_x\theta.
  \end{align*}

  Since $\cL_\eps w=\grad_x\cdot(Fw-\eps\grad_x w)$, integration by
  parts on $\T^n$ gives
  \begin{align}
    \ip{\cL_\eps w}{\theta}
    &=-\int_{\T^n}(Fw-\eps\grad_x w)\cdot\grad_x\theta\,dx \notag\\
    &=\frac12\int_{\T^n}(\grad_x\cdot J_\eps)\theta^2\,dx
    +\eps\int_{\T^n}u_\infty^\eps|\grad_x\theta|^2\,dx
    \notag\\
    &=\eps\int_{\T^n}u_\infty^\eps|\grad_x\theta|^2\,dx \,.
    \label{eq:Leps-dirichlet-identity}
  \end{align}
  The last equality uses $\grad_x\cdot J_\eps=0$.
  By \eqref{eq:Leps-dirichlet-identity} and \eqref{eq:q-weighted-poincare},
  \begin{equation*}
    \eps\|\grad_x\theta\|_{L^2(u_\infty^\eps dx)}^2
    \leq\|\cL_\eps w\|_{H^{-1}}\|\theta\|_{H^1}
    \leq C_b\|\cL_\eps w\|_{H^{-1}}\|\grad_x\theta\|_{L^2(u_\infty^\eps dx)}.
  \end{equation*}
  Dividing by $\eps$ and applying \eqref{eq:q-weighted-poincare} once
  more, we obtain
  \begin{equation}
    \|w\|_{L^2}\leq\frac{C_2}{\eps}\|\cL_\eps w\|_{H^{-1}},
    \label{eq:Leps-resolvent-Hminus1}
  \end{equation}
  where $C_2$ depends only on $b$ and the dimension.

  \step[Gradient]
  Testing $\cL_\eps w$ against $w$ and integrating by parts with
  $\grad_x\cdot b=0$, we obtain
  \begin{align*}
    \langle\cL_\eps w,w\rangle
    &=-\frac12\int_{\T^n}b\cdot\grad_x(w^2)\,dx
    +\eps\|\grad_xw\|_{L^2}^2
    +\frac\eps2\int_{\T^n}a\cdot\grad_x(w^2)\,dx\\
    &=\eps\|\grad_xw\|_{L^2}^2
    -\frac\eps2\int_{\T^n}(\grad_x\cdot a)w^2\,dx.
  \end{align*}
  With $A_b=1+\|\grad_x\cdot a\|_{L^\infty}/2$ and
  \eqref{eq:Leps-resolvent-Hminus1}, we obtain
  \begin{align*}
    \|w\|_{H^1}^2
    &\leq A_b\|w\|_{L^2}^2
    +\frac{1}{\eps}\|\cL_\eps w\|_{H^{-1}}\|w\|_{H^1}\\
    &\leq \frac{A_bC_2^2+1/2}{\eps^2}\|\cL_\eps w\|_{H^{-1}}^2
    +\frac12\|w\|_{H^1}^2.
  \end{align*}
  Absorbing the second term on the right, we obtain
  \eqref{eq:limit-H1-resolvent} with the constant $C_R=(2A_bC_2^2+1)^{1/2}$.

  \step[Uniqueness]
  Fix any $\eps>0$, and let $w$ be the difference of two mass-one
  solutions of \eqref{eq:stationary-u} in $H^1$.
  Then $w\in V$ and $\cL_\eps w=0$.
  With $\theta=w/u_\infty^\eps\in H^1$, the identity
  \eqref{eq:Leps-dirichlet-identity} gives
  \begin{equation*}
    0=\langle\cL_\eps w,\theta\rangle
    =\eps\int_{\T^n}u_\infty^\eps|\grad_x\theta|^2\,dx.
  \end{equation*}
  Thus $\theta$ is constant, and the mass constraint gives
  \begin{equation*}
    0=\int_{\T^n}w\,dx
    =\theta\int_{\T^n}u_\infty^\eps\,dx
    =\theta.
  \end{equation*}
  Hence $w=0$.
\end{proof}

\subsection{Higher derivatives of the corrected stationary density}

The residual $R[u_\infty^\eps]$ involves second derivatives of $u_\infty^\eps$,
and its spatial derivative involves third derivatives.
We estimate their growth as $\eps\to0$ for use in
Section~\ref{sec:sharp-stationary-approximation}.

\begin{lemma}
  \label{lem:stationary-H3-estimate}
  For $0<\eps\leq1$, the solution $u_\infty^\eps$ of
  \eqref{eq:stationary-u} satisfies
  \begin{equation}
    \left\|D_x^2u_\infty^\eps\right\|_{L^2}\leq C_b\eps^{-1/2}
    \label{eq:u-H2-eps}
  \end{equation}
  and
  \begin{equation}
    \left\|D_x^3u_\infty^\eps\right\|_{L^2}
    \leq
    C_b\eps^{-1}.
    \label{eq:stationary-H3-estimate}
  \end{equation}
\end{lemma}

\begin{proof}
  By \eqref{eq:u-uniform-positive}, \eqref{eq:u-H1}, and the mass
  normalization, $\|u_\infty^\eps\|_{H^1}\leq C_b$ uniformly for $0<\eps\leq1$.
  Recall
  \begin{equation*}
    \cL_\eps u_\infty^\eps=\grad_x\cdot(Fu_\infty^\eps)-\eps\Delta_x
    u_\infty^\eps=0 \,.
  \end{equation*}
  The derivatives of $F$ up to order two are bounded uniformly for
  $0<\eps\leq1$, since $b$ and $a$ are smooth and fixed.

  We first estimate $D_x^3 u_\infty^\eps$.
  For $i,j\in\{1,\dots,n\}$, differentiating the stationary equation
  with respect to $x_i$ and $x_j$ gives
  \begin{equation}
    \label{eq:H3-twice-differentiated-u}
    \cL_\eps(\partial_{x_i}\partial_{x_j}u_\infty^\eps)
    =-\grad_x\cdot H_{ij} \,,
  \end{equation}
  where
  \begin{equation*}
    H_{ij}=(\partial_{x_i}\partial_{x_j}F)u_\infty^\eps
    +(\partial_{x_i}F)\partial_{x_j}u_\infty^\eps
    +(\partial_{x_j}F)\partial_{x_i}u_\infty^\eps \,.
  \end{equation*}
  The uniform $H^1$ bound on $u_\infty^\eps$ gives
  \begin{gather*}
    \|H_{ij}\|_{L^2} \leq C_b\|u_\infty^\eps\|_{H^1}\leq C_b,\\
    \|\cL_\eps(\partial_{x_i}\partial_{x_j}u_\infty^\eps)\|_{H^{-1}}
    \leq\|H_{ij}\|_{L^2}\leq C_b.
  \end{gather*}
  By periodicity, $\partial_{x_i}\partial_{x_j}u_\infty^\eps$ has zero mean.
  Lemma~\ref{lem:resolvent} therefore gives
  \begin{equation*}
    \|\partial_{x_i}\partial_{x_j}u_\infty^\eps\|_{H^1}
    \leq\frac{C_R}{\eps}\|\cL_\eps(\partial_{x_i}\partial_{x_j}u_\infty^\eps)\|_{H^{-1}}
    \leq C_b\eps^{-1}.
  \end{equation*}
  Summing over $i,j$ gives \eqref{eq:stationary-H3-estimate}.

  We now interpolate to obtain the second derivative bound.
  On the flat torus, integration by parts gives
  \begin{align*}
    \|D_x^2u_\infty^\eps\|_{L^2}^2
    &=\|\Delta_x u_\infty^\eps\|_{L^2}^2
    =-\int_{\T^n}\grad_x u_\infty^\eps\cdot\grad_x\Delta_x u_\infty^\eps\,dx\\
    &\leq\|\grad_x u_\infty^\eps\|_{L^2}\|\grad_x\Delta_x
    u_\infty^\eps\|_{L^2}\\
    &\leq C_n\|\grad_x u_\infty^\eps\|_{L^2}\|D_x^3u_\infty^\eps\|_{L^2}
    \leq C_b\eps^{-1}.
  \end{align*}
  This proves \eqref{eq:u-H2-eps}.
\end{proof}

\section{Kinetic stability and the flux defect}
\label{sec:conditional-stationary-flux}

We estimate the macroscopic and microscopic parts of $h$ through its
flux defect, as outlined in Section~\ref{sec:ideas}.
The estimates apply to every pair $h,R\in\cS_M$ satisfying
\begin{equation}
  \begin{dcases}
    \cT h-\frac1\eps Lh=-\eps R,\\
    \int_{\T^n\times\R^n}hM\,dx\,dy=0,\qquad \Pi R=0.
  \end{dcases}
  \label{eq:stationary-pair-hypotheses}
\end{equation}
Thus $h$ has zero total mass and $R$ has zero velocity average at each $x$.
The estimates hold for $0<\eps\leq\eps_b$, with $\eps_b$ and the constants
depending only on $b$ and the dimension.
In Section~\ref{sec:sharp-stationary-approximation}, we apply the estimates
to $(h^\eps,R[u_\infty^\eps])$, which satisfies these hypotheses by
Proposition~\ref{prop:stationary-profile} and
Lemma~\ref{lem:stationary-kinetic-smoothness}.

We write
\begin{equation*}
  \begin{gathered}
    q=\Pi h,\qquad r=(I-\Pi)h = h - q,\\
    \Pi r=0,\qquad
    \int_{\T^n}q\,dx=\int_{\T^n\times\R^n}hM\,dx\,dy=0.
  \end{gathered}
\end{equation*}
The flux defect is
\begin{equation}
  \label{eq:flux-defect}
  \cD_\eps=\int_{\R^n}yrM\,dy+\eps(\grad_xq+aq).
\end{equation}
Indeed, the kinetic flux associated with $h$ satisfies
\begin{equation*}
  \int_{\R^n}(b+y)hM\,dy
  =bq+\int_{\R^n}yrM\,dy
  =Fq-\eps\grad_xq+\cD_\eps.
\end{equation*}
Thus $\cD_\eps$ is the difference between this flux and the corrected
flux assigned to $q$.
For the actual pair $(h^\eps,R[u_\infty^\eps])$, it is also the flux of
$\rho_\infty^\eps$ minus the corrected flux
$Fm_\infty^\eps-\eps\grad_xm_\infty^\eps$ of its own marginal (see
Lemma~\ref{lem:stationary-identities}).
Since $h,R\in\cS_M$, all integrations by parts, differentiations
under the integral, and polynomial velocity pairings below are justified.

\begin{proposition}
  \label{prop:stationary-kinetic-stability}
  Let $h,R\in\cS_M$ satisfy \eqref{eq:stationary-pair-hypotheses}, and define
  \begin{equation}
    \begin{aligned}
      \cM_R &= \left\|\int_{\R^n}yR(x,y)M(y)\,dy\right\|_{L^2},\\
      \fS_\eps[R] &= \eps^3\bigl(\|R\|_{\cH}+\|\grad_xR\|_{\cH}\bigr)
      +\eps^2\cM_R.
    \end{aligned}
    \label{eq:stationary-source-size}
  \end{equation}
  There are constants $C_b>0$ and $\eps_b\in(0,1]$ such that, for
  $0<\eps\leq\eps_b$,
  \begin{subequations}\label{eq:stationary-kinetic-stability}
    \begin{align}
      \|\cD_\eps\|_{L^2}
      &\leq C_b\fS_\eps[R], \label{eq:stationary-stability-flux}\\
      \|q\|_{H^1}
      &\leq C_b\eps^{-1}\fS_\eps[R], \label{eq:stationary-stability-q}\\
      \|r\|_{\cH}+\|\grad_yr\|_{\cH}
      &\leq C_b\bigl(\fS_\eps[R]
      +\eps^2\|R\|_{\cH}\bigr). \label{eq:stationary-stability-r}
    \end{align}
  \end{subequations}
\end{proposition}

Lemma~\ref{lem:basic-stationary-macro} bounds $q$ in terms of $\cD_\eps$.
Lemma~\ref{lem:basic-stationary-micro} bounds $r$ and $\grad_y r$ in terms
of $\cD_\eps$ and $R$.
Lemma~\ref{lem:smooth-microscopic-x-regularity} controls $\grad_xr$
through the velocity dissipation.
Finally, Lemma~\ref{lem:stationary-flux-defect-estimate} uses the
first velocity moment of the equation to estimate $\cD_\eps$ in terms
of $r$, $\grad_xr$, and the source.
We decrease $\eps_b$ as needed so that all estimates hold for
$0<\eps\leq\eps_b$.

\subsection{Gaussian estimates}

We use the Gaussian Poincar\'e inequality
(see~\cite{BakryGentilLedouxAnalysisGeometry2014})
\begin{equation}
  \|f\|_{\cH}\leq\|\grad_yf\|_{\cH}
  \qquad\text{whenever }\Pi f=0.
  \label{eq:gaussian-poincare}
\end{equation}
The next lemma collects standard estimates for functions in $\cH$.

\begin{lemma}
  \label{lem:gaussian-polynomial-estimates}
  There is a constant $C_n>0$, depending only on $n$, such that for
  every $f\in\cS_M$,
  \begin{equation}
    \left\|(1+|y|)f\right\|_{\cH}
    \leq
    C_n\left(
      \left\|f\right\|_{\cH}
      +
      \left\|\grad_yf\right\|_{\cH}
    \right).
    \label{eq:gaussian-one-weight}
  \end{equation}
  Consequently, if $P_1(x,y)$ and $P_2(x,y)$ are smooth $x$-dependent
  $y$-polynomials satisfying
  \begin{equation*}
    |P_1(x,y)|\leq C_b(1+|y|),
    \qquad
    |P_2(x,y)|\leq C_b(1+|y|)^2,
  \end{equation*}
  then, for all $f,g\in\cS_M$,
  \begin{align}
    \left|\int P_1fg\,M\,dx\,dy\right|
    & \leq
    C_b
    \left\|f\right\|_{\cH}
    \left(
      \left\|g\right\|_{\cH}
      +
      \left\|\grad_yg\right\|_{\cH}
    \right),
    \label{eq:gaussian-linear-pair} \\
    \left|\int P_2fg\,M\,dx\,dy\right|
    & \leq
    C_b
    \left(
      \left\|f\right\|_{\cH}
      +
      \left\|\grad_yf\right\|_{\cH}
    \right)
    \left(
      \left\|g\right\|_{\cH}
      +
      \left\|\grad_yg\right\|_{\cH}
    \right).
    \label{eq:gaussian-quadratic-pair}
  \end{align}
\end{lemma}

\begin{proof}
  It is enough to prove \eqref{eq:gaussian-one-weight}.
  For each coordinate, Gaussian integration by parts gives
  \begin{equation*}
    \int y_i^2f^2M\,dy
    =
    \int \partial_{y_i}(y_if^2)M\,dy
    =
    \int f^2M\,dy
    +
    2\int y_if\,\partial_{y_i}f\,M\,dy.
  \end{equation*}
  Young's inequality gives
  \begin{equation*}
    2\left|\int y_if\,\partial_{y_i}f\,M\,dy\right|
    \leq\frac12\int y_i^2f^2M\,dy
    +2\int|\partial_{y_i}f|^2M\,dy.
  \end{equation*}
  Absorbing the first term, summing in $i$, and integrating in $x$, we obtain
  \begin{equation*}
    \bigl\||y|f\bigr\|_{\cH}^2
    \leq2n\|f\|_{\cH}^2+4\|\grad_yf\|_{\cH}^2.
  \end{equation*}
  The triangle inequality now gives \eqref{eq:gaussian-one-weight}.
  For the polynomial pairings, Cauchy--Schwarz gives
  \begin{align*}
    \left|\int P_1fgM\,dx\,dy\right|
    &\leq C_b\|f\|_{\cH}\|(1+|y|)g\|_{\cH},\\
    \left|\int P_2fgM\,dx\,dy\right|
    &\leq C_b\|(1+|y|)f\|_{\cH}\|(1+|y|)g\|_{\cH}.
  \end{align*}
  Applying \eqref{eq:gaussian-one-weight} to each weighted factor
  proves \eqref{eq:gaussian-linear-pair} and \eqref{eq:gaussian-quadratic-pair}.
\end{proof}

\subsection{Macroscopic and microscopic error estimates}

\begin{lemma}[Macroscopic bound for $q$]
  \label{lem:basic-stationary-macro}
  Let $h,R\in\cS_M$ satisfy \eqref{eq:stationary-pair-hypotheses}.
  Then, for $0<\eps\leq\eps_b$,
  \begin{equation}
    \left\|q\right\|_{H^1}
    \leq
    C_b\eps^{-1}\left\|\cD_\eps\right\|_{L^2}.
    \label{eq:basic-macro-resolvent}
  \end{equation}
\end{lemma}

\begin{proof}
  \restartsteps
  \step[Macroscopic equation]
  We first show that
  \begin{equation}
    \cL_\eps q = -\grad_x \cdot \cD_\eps \,.
    \label{eq:basic-Leps-q-flux-defect}
  \end{equation}
  Applying $\Pi$ to the first equation in
  \eqref{eq:stationary-pair-hypotheses} gives
  $\Pi\cT h=\eps^{-1}\Pi Lh-\eps\Pi R=0$, since $\Pi Lh=\Pi R=0$.
  Using \eqref{eq:T-projection}, $\Pi h=q$, and $h=q+r$, we obtain
  \begin{align*}
    0=\Pi\cT h
    &=\grad_x\cdot\int_{\R^n}(b+y)hM\,dy\\
    &=\grad_x\cdot\Bigl(b\Pi h+\int_{\R^n}yhM\,dy\Bigr)\\
    &=\grad_x\cdot\Bigl(bq+q\int_{\R^n}yM\,dy+\int_{\R^n}yrM\,dy\Bigr)\\
    &=\grad_x\cdot(bq)+\grad_x\cdot\int_{\R^n}yrM\,dy\\
    &=b\cdot\grad_x q+\grad_x\cdot\int_{\R^n}yrM\,dy \,.
  \end{align*}
  Substituting $b\cdot\grad_x q=-\grad_x\cdot\int_{\R^n}yrM\,dy$
  into the definition of $\cL_\eps q$ gives
  \begin{align*}
    \cL_\eps q
    &=b\cdot\grad_x q-\eps\bigl(\Delta_x q+\grad_x\cdot(aq)\bigr)
    \notag\\
    &=-\grad_x\cdot\int_{\R^n}yrM\,dy
    -\eps\,\grad_x\cdot(\grad_x q+aq) \\
    &=-\grad_x\cdot\Bigl(\int_{\R^n}yrM\,dy
    +\eps(\grad_x q+aq)\Bigr) \\
    &=-\grad_x\cdot\cD_\eps \,.
  \end{align*}
  The last equality is the definition \eqref{eq:flux-defect}.

  \step[Macroscopic bounds]
  Since $\int_{\T^n}q\,dx=0$, we may apply Lemma~\ref{lem:resolvent} to
  \eqref{eq:basic-Leps-q-flux-defect}.
  For every $\varphi\in H^1$, integration by parts gives
  \begin{equation*}
    |\langle\grad_x\cdot\cD_\eps,\varphi\rangle|
    =\left|\int_{\T^n}\cD_\eps\cdot\grad_x\varphi\,dx\right|
    \leq\|\cD_\eps\|_{L^2}\|\varphi\|_{H^1}.
  \end{equation*}
  Therefore
  \begin{equation*}
    \|q\|_{H^1}
    \leq\frac{C_R}{\eps}\|\grad_x\cdot\cD_\eps\|_{H^{-1}}
    \leq\frac{C_R}{\eps}\|\cD_\eps\|_{L^2}.
  \end{equation*}
  This proves \eqref{eq:basic-macro-resolvent}.
\end{proof}

\begin{lemma}[Bounds for $r$ and its velocity gradient]
  \label{lem:basic-stationary-micro}
  Let $h,R\in\cS_M$ satisfy \eqref{eq:stationary-pair-hypotheses}.
  Then, for $0<\eps\leq\eps_b$,
  \begin{equation}
    \left\|r\right\|_{\cH}
    +\left\|\grad_y r\right\|_{\cH}
    \leq C_b\left\|\cD_\eps\right\|_{L^2}
    +C_b\eps^2\left\|R\right\|_{\cH}.
    \label{eq:basic-micro-by-flux}
  \end{equation}
\end{lemma}

\begin{proof}
  \restartsteps
  \step[Symmetric transport identity]
  Since $q$ depends only on $x$ and $\Pi W=0$ by
  Lemma~\ref{lem:T-structure}, we have
  \begin{equation*}
    \int_{\T^n\times\R^n}Wq^2M\,dx\,dy
    =\int_{\T^n}q(x)^2\left(\int_{\R^n}W(x,y)M(y)\,dy\right)dx
    =0.
  \end{equation*}
  Expanding $h^2=(q+r)^2$ in \eqref{eq:T-symmetric-part} gives
  \begin{align}
    \ip{\cT h}{h}_{\cH}
    &=\frac12\int_{\T^n\times\R^n}W(q+r)^2M\,dx\,dy \notag\\
    &=\frac12\int_{\T^n\times\R^n}W(q^2+2qr+r^2)M\,dx\,dy \notag\\
    &=\int_{\T^n\times\R^n}WqrM\,dx\,dy
    +\frac12\int_{\T^n\times\R^n}Wr^2M\,dx\,dy.
    \label{eq:T-h-qr-r2}
  \end{align}

  \step[Microscopic energy identity]
  We take the $\cH$-inner product of the first equation in
  \eqref{eq:stationary-pair-hypotheses} with $h=q+r$.
  Since $\grad_y M=-yM$, we can write
  $Lh=M^{-1}\grad_y\cdot(M\grad_y h)$.
  Integrating by parts in $y$ and using $\grad_y h=\grad_y r$
  because $q$ depends only on $x$, we obtain
  \begin{align*}
    -\ip{Lh}{h}_{\cH}
    &=-\int_{\T^n\times\R^n}h\,\grad_y\cdot(M\grad_y h)\,dx\,dy\\
    &=\int_{\T^n\times\R^n}|\grad_y h|^2M\,dx\,dy
    =\|\grad_y r\|_{\cH}^2.
  \end{align*}
  The source term satisfies
  \begin{align*}
    \ip{R}{h}_{\cH}
    &=\ip{R}{r}_{\cH}
    +\int_{\T^n}q(x)\left(\int_{\R^n}R(x,y)M(y)\,dy\right)dx\\
    &=\ip{R}{r}_{\cH},
  \end{align*}
  since the inner integral is $\Pi R(x)=0$.
  Combining these identities with \eqref{eq:T-h-qr-r2} and
  Equation~\eqref{eq:stationary-pair-hypotheses},
  we have
  \begin{equation}
    \frac1\eps\left\|\grad_y r\right\|_{\cH}^2
    +
    \int_{\T^n\times\R^n}WqrM\,dx\,dy
    +
    \frac12
    \int_{\T^n\times\R^n}Wr^2M\,dx\,dy
    =
    -\eps\ip{R}{r}_{\cH}.
    \label{eq:basic-microscopic-energy-identity}
  \end{equation}

  \step[Closing the microscopic estimate]
  By \eqref{eq:B-W-bounds}, $|W|\leq C_b(1+|y|)^2$.
  Since $q$ depends only on $x$,
  \begin{equation*}
    \|(1+|y|)q\|_{\cH}^2
    =\|q\|_{L^2}^2\int_{\R^n}(1+|y|)^2M(y)\,dy.
  \end{equation*}
  Splitting the weight between $q$ and $r$, we apply Cauchy--Schwarz
  and then \eqref{eq:gaussian-one-weight} to obtain
  \begin{align*}
    \left|\int WqrM\,dx\,dy\right|
    &\leq C_b\|(1+|y|)q\|_{\cH}\|(1+|y|)r\|_{\cH}\\
    &\leq C_b\|q\|_{L^2}\bigl(\|r\|_{\cH}+\|\grad_y r\|_{\cH}\bigr).
  \end{align*}
  For the $Wr^2$ term, the same pointwise bound and
  \eqref{eq:gaussian-one-weight} give
  \begin{align*}
    \left|\int Wr^2M\,dx\,dy\right|
    &\leq C_b\|(1+|y|)r\|_{\cH}^2\\
    &\leq C_b\bigl(\|r\|_{\cH}+\|\grad_y r\|_{\cH}\bigr)^2.
  \end{align*}
  Since $\Pi r=0$, \eqref{eq:gaussian-poincare} gives
  $\|r\|_{\cH}\leq\|\grad_y r\|_{\cH}$.
  The two preceding bounds therefore give
  \begin{align*}
    \left|\ip{\cT h}{h}_{\cH}\right|
    &\leq C_b\|q\|_{L^2}\|\grad_yr\|_{\cH}
    +C_b\|\grad_yr\|_{\cH}^2\\
    &\leq\left(\frac1{8\eps}+C_b\right)\|\grad_yr\|_{\cH}^2
    +C_b\eps\|q\|_{L^2}^2,
  \end{align*}
  where the last step uses Young's inequality.
  Taking $\eps_b$ small enough that $C_b\eps_b\leq1/8$, we obtain
  \begin{equation}
    \left|\ip{\cT h}{h}_{\cH}\right|
    \leq
    \frac{1}{4\eps}\left\|\grad_y r\right\|_{\cH}^2
    +
    C_b\eps\left\|q\right\|_{L^2}^2.
    \label{eq:microscopic-transport-bound}
  \end{equation}
  Also, by Cauchy--Schwarz,
  \begin{equation*}
    \eps\left|\ip{R}{r}_{\cH}\right|
    \leq
    \frac{1}{4\eps}\left\|r\right\|_{\cH}^2
    +
    C_b\eps^3\left\|R\right\|_{\cH}^2.
  \end{equation*}
  Inserting the previous two estimates into
  \eqref{eq:basic-microscopic-energy-identity}, and using
  $\|r\|_{\cH}\leq\|\grad_y r\|_{\cH}$ once more, we arrive at
  \begin{equation*}
    \frac1\eps\left\|\grad_y r\right\|_{\cH}^2
    \leq
    \frac1{2\eps}\left\|\grad_y r\right\|_{\cH}^2
    +
    C_b\eps\left\|q\right\|_{L^2}^2
    +
    C_b\eps^3\left\|R\right\|_{\cH}^2.
  \end{equation*}
  Absorbing the first term on the right, we have
  \begin{equation*}
    \left\|\grad_y r\right\|_{\cH}
    \leq
    C_b\eps\left\|q\right\|_{L^2}
    +
    C_b\eps^2\left\|R\right\|_{\cH}.
  \end{equation*}
  Combining this with \eqref{eq:basic-macro-resolvent}, we obtain
  \begin{equation*}
    \left\|\grad_y r\right\|_{\cH}
    \leq
    C_b\left\|\cD_\eps\right\|_{L^2}
    +
    C_b\eps^2\left\|R\right\|_{\cH}.
  \end{equation*}
  By \eqref{eq:gaussian-poincare}, the same bound holds for $\|r\|_{\cH}$.
  This proves \eqref{eq:basic-micro-by-flux}.
\end{proof}

\begin{lemma}[Spatial gradient bound for $r$]
  \label{lem:smooth-microscopic-x-regularity}
  Let $0<\eps\leq\eps_b$, and let $h,R\in\cS_M$ satisfy the
  hypotheses \eqref{eq:stationary-pair-hypotheses}.
  Then
  \begin{equation}
    \left\|\grad_x r\right\|_{\cH}^2
    \leq
    C_b\eps
    \left(
      \left\|\grad_x q\right\|_{L^2}^2
      +
      \left\|\grad_y r\right\|_{\cH}^2
      +
      \left\|h\right\|_{\cH}^2
    \right)
    +
    C_b\eps^4
    \left\|\grad_xR\right\|_{\cH}^2.
    \label{eq:microscopic-x-regularity}
  \end{equation}
\end{lemma}

\begin{proof}

  \restartsteps
  \step[Differentiating the equation]
  Write $\partial_k=\partial_{x_k}$ and $h_k=\partial_k h$, taking
  derivatives at fixed $y$. Since $\partial_k(Lh)=Lh_k$ and
  $[\partial_k,\cT]h=\partial_k(\cT h)-\cT h_k$,
  \begin{align}
    \cT h_k-\frac1\eps Lh_k
    &=\partial_k(\cT h)-\frac1\eps Lh_k-[\partial_k,\cT]h
    \notag\\
    &=\partial_k\left(\cT h-\frac1\eps Lh\right)-[\partial_k,\cT]h
    \notag\\
    &=-\eps\partial_k R-[\partial_k,\cT]h.
    \label{eq:x-differentiated-stationary-error}
  \end{align}
  The last equality uses \eqref{eq:stationary-pair-hypotheses}.
  Differentiating~\eqref{eq:T-decomposition}, we have
  \begin{align*}
    \partial_k(\cT h)
    &=(\partial_k b)\cdot\grad_x h+(b+y)\cdot\grad_x h_k\\
    &\quad-(\partial_k\cB)\cdot\grad_y h-\cB\cdot\grad_y h_k\\
    &\quad+(\partial_k W)h+Wh_k \,.
  \end{align*}
  The three terms involving $h_k$ sum to $\cT h_k$ by
  \eqref{eq:T-decomposition}. Subtracting $\cT h_k$ gives
  \begin{equation}
    [\partial_k,\cT]h
    =
    (\partial_kb)\cdot\grad_xh
    -
    (\partial_k\cB)\cdot\grad_yh
    +
    (\partial_kW)h \,.
    \label{eq:x-transport-commutator-expanded}
  \end{equation}

  Taking the $\cH$-inner product
  of~\eqref{eq:x-differentiated-stationary-error} with $h_k$ and
  summing over $k$,
  since $-\ip{Lh_k}{h_k}_{\cH}=\|\grad_yh_k\|_{\cH}^2$, we get
  \begin{align}
    \frac 1\eps \left\|\grad_y\grad_xh\right\|_{\cH}^2
    & =
    -\sum_k\ip{\cT h_k}{h_k}_{\cH}
    -
    \eps\sum_k\ip{\partial_kR}{h_k}_{\cH}
    \nonumber \\
    & \quad
    -
    \sum_k\ip{[\partial_k,\cT]h}{h_k}_{\cH}.
    \label{eq:x-differentiated-energy}
  \end{align}

  \step[Transport symmetric part]
  We bound the first term on the RHS of~\eqref{eq:x-differentiated-energy}.
  By \eqref{eq:T-symmetric-part}, \eqref{eq:B-W-bounds}, and
  Lemma~\ref{lem:gaussian-polynomial-estimates},
  \begin{equation}
    \left|
    \sum_k\ip{\cT h_k}{h_k}_{\cH}
    \right|
    \leq
    C_b
    \left(
      \left\|\grad_xh\right\|_{\cH}^2
      +
      \left\|\grad_y\grad_xh\right\|_{\cH}^2
    \right).
    \label{eq:x-transport-symmetric-bound}
  \end{equation}

  \step[Source term]
  We bound the second term on the RHS of~\eqref{eq:x-differentiated-energy}.
  Since $\Pi$ commutes with $\partial_k$ and $\Pi R=0$,
  $\ip{\partial_k R}{\partial_k q}_{\cH}=0$.
  Furthermore, as $\Pi(\partial_kr)=\partial_k\Pi r=0$,
  the Gaussian Poincar\'e inequality \eqref{eq:gaussian-poincare} gives
  $\|\partial_kr\|_{\cH}\leq\|\grad_y\partial_kr\|_{\cH}$.
  Cauchy--Schwarz, this Poincar\'e bound, and Young's inequality then give
  \begin{align}
    \eps
    \left|
    \sum_k\ip{\partial_k R}{\partial_k h}_{\cH}
    \right|
    &=
    \eps
    \left|
    \sum_k\ip{\partial_k R}{\partial_k r}_{\cH}
    \right|
    \leq
    \eps\|\grad_x R\|_{\cH}\|\grad_x r\|_{\cH}
    \notag\\
    &\leq
    \eps
    \left\|\grad_xR\right\|_{\cH}
    \left\|\grad_y\grad_xr\right\|_{\cH}
    \leq
    \frac{1}{8\eps}
    \left\|\grad_y\grad_xr\right\|_{\cH}^2
    +
    C_b\eps^3
    \left\|\grad_xR\right\|_{\cH}^2 \,.
    \label{eq:x-source-bound}
  \end{align}

  \step[Commutator term]
  We bound the commutator term on the RHS of~\eqref{eq:x-differentiated-energy}.
  The smoothness of $b$ gives $|\partial_k b|\leq C_b$, and
  \eqref{eq:B-W-bounds} gives
  \begin{equation*}
    |\partial_k\cB(x,y)|\leq C_b(1+|y|),
    \qquad
    |\partial_kW(x,y)|\leq C_b(1+|y|)^2.
  \end{equation*}
  In each term of \eqref{eq:x-transport-commutator-expanded}, we use
  $\sum_k |h_k|\leq\sqrt n\,|\grad_x h|$.
  The bounded coefficient $\partial_k b$ gives
  \begin{align*}
    \left|\sum_k\ip{(\partial_k b)\cdot\grad_x h}{h_k}_{\cH}\right|
    &\leq C_b\int |\grad_x h|\sum_k |h_k|\,M\,dx\,dy\\
    &\leq C_b\|\grad_x h\|_{\cH}^2.
  \end{align*}
  For $\partial_k\cB$, put the factor $1+|y|$ on $\grad_x h$.
  Cauchy--Schwarz and \eqref{eq:gaussian-one-weight} applied componentwise
  to $\grad_x h$ give
  \begin{align*}
    \left|\sum_k\ip{(\partial_k\cB)\cdot\grad_y h}{h_k}_{\cH}\right|
    &\leq C_b\int (1+|y|)|\grad_y h||\grad_x h|M\,dx\,dy\\
    &\leq C_b\|\grad_y h\|_{\cH}\|(1+|y|)\grad_x h\|_{\cH}\\
    &\leq C_b\|\grad_y h\|_{\cH}
    \bigl(\|\grad_x h\|_{\cH}+\|\grad_y\grad_x h\|_{\cH}\bigr).
  \end{align*}
  For $\partial_k W$, put one factor $1+|y|$ on each of $h$ and
  $\grad_x h$. Cauchy--Schwarz and \eqref{eq:gaussian-one-weight} give
  \begin{align*}
    \left|\sum_k\ip{(\partial_k W)h}{h_k}_{\cH}\right|
    &\leq C_b\int (1+|y|)^2|h||\grad_x h|M\,dx\,dy\\
    &\leq C_b\|(1+|y|)h\|_{\cH}\|(1+|y|)\grad_x h\|_{\cH}\\
    &\leq C_b\bigl(\|h\|_{\cH}+\|\grad_y h\|_{\cH}\bigr)
    \bigl(\|\grad_x h\|_{\cH}+\|\grad_y\grad_x h\|_{\cH}\bigr).
  \end{align*}
  Combining these three estimates, we arrive at
  \begin{align}
    \left|
    \sum_k\ip{[\partial_k,\cT]h}{h_k}_{\cH}
    \right|
    & \leq
    C_b\left\|\grad_xh\right\|_{\cH}^2 \nonumber \\
    & \quad
    +
    C_b
    \left(
      \left\|\grad_yh\right\|_{\cH}
      +
      \left\|h\right\|_{\cH}
    \right)
    \left(
      \left\|\grad_xh\right\|_{\cH}
      +
      \left\|\grad_y\grad_xh\right\|_{\cH}
    \right).
    \label{eq:x-commutator-pre-young}
  \end{align}
  Young's inequality applied to \eqref{eq:x-commutator-pre-young} gives
  \begin{align}
    \left|
    \sum_k\ip{[\partial_k,\cT]h}{h_k}_{\cH}
    \right|
    & \leq
    C_b
    \Bigl(
      \left\|\grad_y\grad_xh\right\|_{\cH}^2
      +
      \left\|\grad_xh\right\|_{\cH}^2
      +
      \left\|\grad_yh\right\|_{\cH}^2
      +
      \left\|h\right\|_{\cH}^2
    \Bigr).
    \label{eq:x-commutator-bound}
  \end{align}

  \step[Absorbing and projecting]
  Since $\grad_x q$ is independent of $y$,
  \begin{equation*}
    \grad_y\grad_x h
    =\grad_y\grad_x q+\grad_y\grad_x r
    =\grad_y\grad_x r.
  \end{equation*}

  Choose $C_b\eps_b\leq3/8$. Substituting
  \eqref{eq:x-transport-symmetric-bound}, \eqref{eq:x-source-bound}, and
  \eqref{eq:x-commutator-bound} into \eqref{eq:x-differentiated-energy}, we have
  \begin{align}
    \frac{1}{2\eps}\|\grad_y\grad_x h\|_{\cH}^2
    &\leq \left(\frac1\eps-C_b-\frac1{8\eps}\right)
    \|\grad_y\grad_x h\|_{\cH}^2 \notag\\
    &\leq C_b\bigl(\|\grad_x h\|_{\cH}^2
    +\|\grad_y h\|_{\cH}^2+\|h\|_{\cH}^2\bigr)
    +C_b\eps^3\|\grad_x R\|_{\cH}^2.
    \label{eq:x-regularity-before-projection}
  \end{align}
  Applying \eqref{eq:gaussian-poincare} to $\partial_k r$ and summing
  the squared bounds gives
  \begin{equation*}
    \left\|\grad_xr\right\|_{\cH}
    \leq
    \left\|\grad_y\grad_xr\right\|_{\cH}
    =
    \left\|\grad_y\grad_xh\right\|_{\cH}.
  \end{equation*}
  Also
  \begin{equation*}
    \left\|\grad_xh\right\|_{\cH}^2
    =
    \left\|\grad_xq\right\|_{L^2}^2
    +
    \left\|\grad_xr\right\|_{\cH}^2,
    \qquad
    \grad_yh=\grad_yr.
  \end{equation*}
  Using these identities in \eqref{eq:x-regularity-before-projection}, we obtain
  \begin{align*}
    \left\|\grad_xr\right\|_{\cH}^2
    & \leq
    C_b\eps
    \left(
      \left\|\grad_xq\right\|_{L^2}^2
      +
      \left\|\grad_xr\right\|_{\cH}^2
      +
      \left\|\grad_y r\right\|_{\cH}^2
      +
      \left\|h\right\|_{\cH}^2
    \right)  \\
    & \quad
    +
    C_b\eps^4
    \left\|\grad_xR\right\|_{\cH}^2.
  \end{align*}
  Taking $\eps_b>0$ smaller if necessary, we absorb the term
  $C_b\eps\|\grad_xr\|_{\cH}^2$ into the left-hand side.
  This proves \eqref{eq:microscopic-x-regularity}.
\end{proof}

\subsection{Closure through the flux defect}

\begin{lemma}
  \label{lem:stationary-flux-defect-estimate}
  Let $0<\eps\leq\eps_b$, and let $h,R\in\cS_M$ satisfy
  \eqref{eq:stationary-pair-hypotheses}.
  Then
  \begin{equation}
    \left\|\cD_\eps\right\|_{L^2}
    \leq
    C_b\eps\left\|r\right\|_{\cH}
    +
    C_b\eps^{7/2}\left\|R\right\|_{\cH}
    +
    C_b\eps^3
    \left\|\grad_xR\right\|_{\cH}
    +
    C_b\eps^2\cM_R.
    \label{eq:stationary-flux-defect-estimate}
  \end{equation}
\end{lemma}

\begin{proof}
  \restartsteps
  \step[Moment identity]
  Pair the first equation in \eqref{eq:stationary-pair-hypotheses}
  with $y_i$ in $L^2(M\,dy)$. By the self-adjointness of $L$ in
  $L^2(M\,  dy)$, $Ly_i=-y_i$,
  and $\Pi(y_iq)=0$,
  \begin{equation*}
    \int_{\R^n}y_i\cT h\,M\,dy
    +
    \frac1\eps\int_{\R^n}y_irM\,dy
    =
    -\eps
    \int_{\R^n}y_iR\,M\,dy.
  \end{equation*}
  Multiplying by $\eps$ and rearranging gives
  \begin{equation*}
    \int_{\R^n}y_irM\,dy
    =
    -\eps
    \int_{\R^n}y_i\cT h\,M\,dy
    -
    \eps^2
    \int_{\R^n}y_iR\,M\,dy.
  \end{equation*}
  Since $q$ is independent of $y$, \eqref{eq:T-first-moment} gives
  \begin{align*}
    \Pi(y_i\cT q)
    &=\sum_{j=1}^n \partial_{x_j}\bigl(q\,\Pi(y_i(b_j+y_j))\bigr)
    +q\,\Pi\cB_i \\
    &=\sum_{j=1}^n \delta_{ij}\,\partial_{x_j}q+a_iq \\
    &=\partial_{x_i}q+a_iq.
  \end{align*}
  Here $\Pi(y_i(b_j+y_j))=\delta_{ij}$ and $\Pi\cB=a$ by the Gaussian
  moments. Substituting $h=q+r$ into the first-moment identity gives
  \begin{align*}
    \int_{\R^n}yrM\,dy
    &=-\eps\Pi(y\cT q)-\eps\Pi(y\cT r)-\eps^2\Pi(yR)\\
    &=-\eps(\grad_x q+aq)-\eps\Pi(y\cT r)-\eps^2\Pi(yR).
  \end{align*}
  By \eqref{eq:flux-defect},
  \begin{equation}
    \begin{aligned}
      \cD_\eps
      &=\int_{\R^n}yrM\,dy+\eps(\grad_x q+aq)
      =\Pi(yr)+\eps(\grad_x q+aq)\\
      &=-\eps\Pi(y\cT r)-\eps^2\Pi(yR)\\
      &=-\eps\int_{\R^n}y\,\cT r\,M\,dy-\eps^2\int_{\R^n}yR\,M\,dy.
    \end{aligned}
    \label{eq:flux-defect-moment-identity}
  \end{equation}

  \step[First moment of $\cT r$]
  For each $i$, \eqref{eq:T-first-moment} and the product rule give
  \begin{align*}
    \Pi(y_i\cT r)
    &=\sum_{j=1}^n \partial_{x_j}\Pi\bigl(y_i(b_j+y_j)r\bigr)+\Pi(\cB_i r)\\
    &=(\grad_x\cdot b)\,\Pi(y_i r)
    +\sum_{j=1}^n \Pi\bigl(y_i(b_j+y_j)\partial_{x_j}r\bigr)+\Pi(\cB_i r)\\
    &=\Pi\bigl(y_i(b+y)\cdot\grad_x r\bigr)+\Pi(\cB_i r),
  \end{align*}
  since $\grad_x\cdot b=0$. The coefficients $y_i(b+y)$ and $\cB_i$
  have uniformly bounded
  $L^2(M\,dy)$ norms in $x$.
  Hence Cauchy--Schwarz in $y$ gives, for each fixed $x$,
  \begin{equation*}
    |\Pi(y_i\cT r)(x)|
    \leq C_b\bigl(\|\grad_xr(x,\cdot)\|_{L^2(M\,dy)}
    +\|r(x,\cdot)\|_{L^2(M\,dy)}\bigr).
  \end{equation*}
  Squaring, summing in $i$, and integrating in $x$, we obtain
  \begin{equation*}
    \left\|
    \int_{\R^n}y\,\cT r\,M\,dy
    \right\|_{L^2}
    \leq
    C_b
    \left(
      \left\|\grad_xr\right\|_{\cH}
      +
      \left\|r\right\|_{\cH}
    \right).
  \end{equation*}
  Taking the $L^2$ norm in \eqref{eq:flux-defect-moment-identity} gives
  \begin{align}
    \|\cD_\eps\|_{L^2}
    &=\left\|\int_{\R^n}yrM\,dy+\eps(\grad_xq+aq)\right\|_{L^2} \notag\\
    &\leq \eps\left\|\int_{\R^n}y\,\cT r\,M\,dy\right\|_{L^2}
    +\eps^2\cM_R \notag\\
    &\leq C_b\eps\bigl(\|\grad_xr\|_{\cH}+\|r\|_{\cH}\bigr)+\eps^2\cM_R.
    \label{eq:flux-defect-before-xr}
  \end{align}

  \step[Using microscopic $x$-regularity]
  Using the orthogonal decomposition $h=q+r$ in
  \eqref{eq:microscopic-x-regularity}
  and applying \eqref{eq:basic-macro-resolvent} and
  \eqref{eq:basic-micro-by-flux}, we obtain
  \begin{align*}
    \|\grad_xr\|_{\cH}^2
    &\leq C_b\eps\left[
      (\eps^{-2}+1)\|\cD_\eps\|_{L^2}^2
    +\eps^4\|R\|_{\cH}^2\right]
    +C_b\eps^4\|\grad_xR\|_{\cH}^2\\
    &\leq C_b\eps^{-1}\|\cD_\eps\|_{L^2}^2
    +C_b\eps^5\|R\|_{\cH}^2
    +C_b\eps^4\|\grad_xR\|_{\cH}^2,
  \end{align*}
  where the last inequality uses $\eps\leq1$.
  Taking square roots gives
  \begin{equation}
    \left\|\grad_xr\right\|_{\cH}
    \leq
    C_b\eps^{-1/2}
    \left\|\cD_\eps\right\|_{L^2}
    +
    C_b\eps^{5/2}
    \left\|R\right\|_{\cH}
    +
    C_b\eps^2
    \left\|\grad_xR\right\|_{\cH}.
    \label{eq:xr-by-flux-source}
  \end{equation}
  Substituting \eqref{eq:xr-by-flux-source} into
  \eqref{eq:flux-defect-before-xr}
  and collecting the terms in $\|\cD_\eps\|_{L^2}$ gives
  \begin{align*}
    (1-C_b\eps^{1/2})\|\cD_\eps\|_{L^2}
    &\leq C_b\eps\|r\|_{\cH}+C_b\eps^{7/2}\|R\|_{\cH}
    +C_b\eps^3\|\grad_xR\|_{\cH}+\eps^2\cM_R \,.
  \end{align*}
  Choosing $\eps_b$ so that $C_b\eps_b^{1/2}\leq1/2$ gives
  \eqref{eq:stationary-flux-defect-estimate}.
\end{proof}

\begin{proof}[Proof of Proposition~\ref{prop:stationary-kinetic-stability}]
  Substituting \eqref{eq:basic-micro-by-flux} into
  \eqref{eq:stationary-flux-defect-estimate}, we obtain
  \begin{align*}
    \|\cD_\eps\|_{L^2}
    &\leq C_b\eps\|\cD_\eps\|_{L^2}
    +C_b(\eps^3+\eps^{7/2})\|R\|_{\cH}
    +C_b\eps^3\|\grad_xR\|_{\cH}
    +C_b\eps^2\cM_R \,.
  \end{align*}
  Subtracting $C_b\eps\|\cD_\eps\|_{L^2}$ from both sides and using
  $\eps^{7/2}\leq\eps^3$ for $\eps\leq1$, we obtain
  \begin{align*}
    (1-C_b\eps)\|\cD_\eps\|_{L^2}
    &\leq C_b\bigl[2\eps^3\|R\|_{\cH}
    +\eps^3\|\grad_xR\|_{\cH}+\eps^2\cM_R\bigr]\\
    &\leq 2C_b\fS_\eps[R]
  \end{align*}
  by \eqref{eq:stationary-source-size}. Choose $\eps_b$ so that
  $C_b\eps_b\leq1/2$. Then $(1-C_b\eps)^{-1}\leq2$ for $0<\eps\leq\eps_b$, and
  \begin{equation*}
    \left\|\int_{\R^n}yrM\,dy+\eps(\grad_xq+aq)\right\|_{L^2}
    =\|\cD_\eps\|_{L^2}
    \leq\frac{2C_b}{1-C_b\eps}\fS_\eps[R]
    \leq 4C_b\fS_\eps[R]\,,
  \end{equation*}
  which is \eqref{eq:stationary-stability-flux}.
  Substituting \eqref{eq:stationary-stability-flux} into
  \eqref{eq:basic-macro-resolvent} gives
  \begin{equation*}
    \|q\|_{H^1}
    \leq C_b\eps^{-1}\|\cD_\eps\|_{L^2}
    \leq C_b^2\eps^{-1}\fS_\eps[R].
  \end{equation*}
  Substituting \eqref{eq:stationary-stability-flux} into
  \eqref{eq:basic-micro-by-flux} gives
  \begin{align*}
    \|r\|_{\cH}+\|\grad_y r\|_{\cH}
    &\leq C_b\|\cD_\eps\|_{L^2}+C_b\eps^2\|R\|_{\cH}\\
    &\leq C_b^2\fS_\eps[R]+C_b\eps^2\|R\|_{\cH}.
  \end{align*}
  Taking $\max\{C_b,C_b^2\}$ as the common constant gives
  \eqref{eq:stationary-stability-q} and \eqref{eq:stationary-stability-r}.
\end{proof}

\section{Sharp stationary approximation}
\label{sec:sharp-stationary-approximation}

We bound the residual of the auxiliary function, its spatial derivative,
and its first velocity moment, then apply
Proposition~\ref{prop:stationary-kinetic-stability} to estimate the error.
We derive identities for the marginal and the velocity moments, then estimate
the microscopic correction and the second moment. In
Subsection~\ref{sec:stationary-approximation-proofs}, we combine the error
estimates with Corollary~\ref{cor:corrector-coercivity} to prove
Theorems~\ref{thm:intro-weighted-L2} and~\ref{thm:intro-structure}.

\subsection{Bounds for the stationary residual}

Recall from \eqref{eq:kinetic-residual-def} that
\begin{equation*}
  R[u_\infty^\eps]=G u_\infty^\eps+\cT g[u_\infty^\eps].
\end{equation*}
We obtain estimates for $R[u_\infty^\eps]$ in this subsections.

\begin{lemma}
  \label{lem:stationary-residual-bound}
  For $0<\eps\leq1$,
  \begin{equation}
    \left\|R[u_\infty^\eps]\right\|_{\cH}
    \leq
    C_b\eps^{-1/2}.
    \label{eq:stationary-residual-final-bound}
  \end{equation}
\end{lemma}

\begin{proof}
  By \eqref{eq:intro-corrector},
  \begin{equation*}
    g[u_\infty^\eps]
    =-y\cdot(\grad_x u_\infty^\eps+a u_\infty^\eps)
    -\frac12 u_\infty^\eps\,(y\otimes y-\Id):S.
  \end{equation*}
  Since $a$, $S$, and their first derivatives are bounded, this formula
  and its derivatives in $y$ and $x$ give
  \begin{equation}
    |g[u_\infty^\eps](x,y)|
    \leq
    C_b(1+|y|^2)
    \left(|u_\infty^\eps(x)|+|\grad_x u_\infty^\eps(x)|\right),
    \label{eq:g-stationary-pointwise}
  \end{equation}
  \begin{equation}
    |\grad_yg[u_\infty^\eps](x,y)|
    \leq
    C_b(1+|y|)
    \left(|u_\infty^\eps(x)|+|\grad_x u_\infty^\eps(x)|\right),
    \label{eq:gy-stationary-pointwise}
  \end{equation}
  and
  \begin{equation}
    |\grad_xg[u_\infty^\eps](x,y)|
    \leq
    C_b(1+|y|^2)
    \left(
      |D_x^2 u_\infty^\eps(x)|+|\grad_x u_\infty^\eps(x)|+|u_\infty^\eps(x)|
    \right).
    \label{eq:gx-stationary-pointwise}
  \end{equation}

  By \eqref{eq:T-decomposition} and \eqref{eq:B-W-bounds}, the
  coefficients of $\cT$ satisfy
  \begin{equation*}
    |b+y|+|\cB|\leq C_b(1+|y|),
    \qquad
    |W|\leq C_b(1+|y|)^2.
  \end{equation*}
  Combining these bounds with \eqref{eq:g-stationary-pointwise},
  \eqref{eq:gy-stationary-pointwise}, and
  \eqref{eq:gx-stationary-pointwise}, we have
  \begin{equation}
    |\cT g[u_\infty^\eps](x,y)|
    \leq
    C_b(1+|y|^4)
    \left(
      |D_x^2 u_\infty^\eps(x)|+|\grad_x u_\infty^\eps(x)|+|u_\infty^\eps(x)|
    \right).
    \label{eq:Tg-stationary-pointwise}
  \end{equation}
  Squaring, integrating against $M(y)\,dy$, and using finite Gaussian
  moments, we obtain
  \begin{equation}
    \left\|\cT g[u_\infty^\eps]\right\|_{\cH}^2
    \leq
    C_b
    \left(
      \left\|D_x^2 u_\infty^\eps\right\|_{L^2}^2
      +
      \left\|\grad_x u_\infty^\eps\right\|_{L^2}^2
      +
      \left\|u_\infty^\eps\right\|_{L^2}^2
    \right).
    \label{eq:Tg-stationary-H-bound}
  \end{equation}

  Similarly,
  \begin{equation*}
    G u_\infty^\eps=\Delta_x u_\infty^\eps+a\cdot\grad_x
    u_\infty^\eps+(\grad_x\cdot a)u_\infty^\eps,
  \end{equation*}
  so
  \begin{equation}
    \left\|G u_\infty^\eps\right\|_{\cH}^2
    =
    \left\|G u_\infty^\eps\right\|_{L^2}^2
    \leq
    C_b
    \left(
      \left\|D_x^2 u_\infty^\eps\right\|_{L^2}^2
      +
      \left\|\grad_x u_\infty^\eps\right\|_{L^2}^2
      +
      \left\|u_\infty^\eps\right\|_{L^2}^2
    \right).
    \label{eq:G-stationary-H-bound}
  \end{equation}

  Combining~\eqref{eq:Tg-stationary-H-bound}
  and~\eqref{eq:G-stationary-H-bound}, we get
  \begin{equation}
    \left\|R[u_\infty^\eps]\right\|_{\cH}^2
    \leq
    C_b\left\|u_\infty^\eps\right\|_{H^2}^2 \,.
    \label{eq:stationary-residual-by-u-H2}
  \end{equation}

  By \eqref{eq:u-uniform-positive} and \eqref{eq:u-H1},
  $\|u_\infty^\eps\|_{L^2}+\|\grad_x u_\infty^\eps\|_{L^2}\leq C_b$,
  while \eqref{eq:u-H2-eps}
  gives $\|D_x^2 u_\infty^\eps\|_{L^2}^2\leq C_b\eps^{-1}$.
  Therefore
  \begin{equation*}
    \left\|u_\infty^\eps\right\|_{H^2}^2
    \leq
    C_b+C_b\eps^{-1}
    \leq
    C_b\eps^{-1}.
  \end{equation*}
  Combining this with \eqref{eq:stationary-residual-by-u-H2}, we
  obtain \eqref{eq:stationary-residual-final-bound}.
\end{proof}

\begin{lemma}
  \label{lem:stationary-residual-gradient-bound}
  For $0<\eps\leq1$,
  \begin{equation}
    \left\|\grad_xR[u_\infty^\eps]\right\|_{\cH}
    \leq
    C_b\eps^{-1}.
    \label{eq:stationary-residual-gradient-bound}
  \end{equation}
\end{lemma}

\begin{proof}
  Differentiating \eqref{eq:limiting-residual}, we have
  \begin{equation}
    \|\grad_x(G u_\infty^\eps)\|_{L^2}
    \leq \|\grad_x\Delta_x u_\infty^\eps\|_{L^2}
    +C_b\|u_\infty^\eps\|_{H^2}
    \leq C_b\|u_\infty^\eps\|_{H^3}.
    \label{eq:grad-G-by-H3}
  \end{equation}
  By \eqref{eq:intro-corrector}, \eqref{eq:T-decomposition},
  and \eqref{eq:B-W-bounds} we have
  \begin{align*}
    \bigl|\partial_{x_k}\bigl((b+y)\cdot\grad_x g[u_\infty^\eps]\bigr)\bigr|
    &\leq C_b(1+|y|^3)\sum_{j=0}^3|D_x^j u_\infty^\eps(x)| \,,\\
    \bigl|\partial_{x_k}\bigl(\cB\cdot\grad_y g[u_\infty^\eps]\bigr)\bigr|
    &\leq C_b(1+|y|^2)\sum_{j=0}^2|D_x^j u_\infty^\eps(x)| \,,\\
    \bigl|\partial_{x_k}\bigl(W g[u_\infty^\eps]\bigr)\bigr|
    &\leq C_b(1+|y|^4)\sum_{j=0}^2|D_x^j u_\infty^\eps(x)| \,.
  \end{align*}

  Summing these bounds gives
  \begin{multline}
    \left|\grad_x(\cT g[u_\infty^\eps])(x,y)\right|\\
    \leq C_b(1+|y|^4)\bigl(
      |D_x^3 u_\infty^\eps(x)|+|D_x^2 u_\infty^\eps(x)|
    +|\grad_x u_\infty^\eps(x)|+|u_\infty^\eps(x)|\bigr).
    \label{eq:grad-Tg-pointwise}
  \end{multline}
  Gaussian moment bounds then imply
  \begin{equation}
    \left\|\grad_x(\cT g[u_\infty^\eps])\right\|_{\cH}
    \leq
    C_b\left\|u_\infty^\eps\right\|_{H^3}.
    \label{eq:grad-Tg-by-H3}
  \end{equation}
  Combining \eqref{eq:grad-G-by-H3} and \eqref{eq:grad-Tg-by-H3}, we have
  \begin{equation*}
    \left\|\grad_xR[u_\infty^\eps]\right\|_{\cH}
    \leq
    C_b\left\|u_\infty^\eps\right\|_{H^3}.
  \end{equation*}
  Together with lemma~\ref{lem:stationary-H3-estimate}, this
  then gives \eqref{eq:stationary-residual-gradient-bound}.
\end{proof}

\begin{lemma}
  \label{lem:stationary-residual-first-moment}
  For $0<\eps\leq1$,
  \begin{equation}
    \left\|
    \int_{\R^n}yR[u_\infty^\eps] M\,dy
    \right\|_{L^2}
    \leq
    C_b.
    \label{eq:stationary-residual-first-moment}
  \end{equation}
\end{lemma}

\begin{proof}
  Since $\Pi y_i=0$ and $G u_\infty^\eps$ is independent of $y$,
  \begin{equation*}
    \Pi(y_i R[u_\infty^\eps])=\Pi(y_i\cT g[u_\infty^\eps]) \,.
  \end{equation*}
  By \eqref{eq:g-corrector-moments} and $\cB=a+(D_xb)y$,
  \begin{align*}
    \Pi\bigl(y_i(b_j+y_j)g[u_\infty^\eps]\bigr)
    &=-b_j(\partial_{x_i}u_\infty^\eps+a_i
    u_\infty^\eps)-u_\infty^\eps S_{ij},\\
    \Pi\bigl(\cB_i g[u_\infty^\eps]\bigr)
    &=-\sum_{j=1}^n(\partial_{x_j}b_i)
    (\partial_{x_j}u_\infty^\eps+a_j u_\infty^\eps).
  \end{align*}
  Substituting into \eqref{eq:T-first-moment} and using $\grad_x\cdot b=0$ gives
  \begin{align}
    \Pi(y_i R[u_\infty^\eps])
    &=-b\cdot\grad_x(\partial_{x_i}u_\infty^\eps+a_i u_\infty^\eps)
    -\sum_{j=1}^n\partial_{x_j}(u_\infty^\eps S_{ij}) \notag\\
    &\quad-\sum_{j=1}^n(\partial_{x_j}b_i)
    (\partial_{x_j}u_\infty^\eps+a_j u_\infty^\eps).
    \label{eq:first-moment-Tg-formula}
  \end{align}
  Differentiating
  \eqref{eq:stationary-u} gives
  \begin{equation*}
    b\cdot\grad_x\partial_{x_i}u_\infty^\eps
    =\eps\partial_{x_i}(G u_\infty^\eps)
    -(\partial_{x_i}b)\cdot\grad_x u_\infty^\eps.
  \end{equation*}
  Thus \eqref{eq:first-moment-Tg-formula} and \eqref{eq:grad-G-by-H3} give
  \begin{align*}
    \|\Pi(y R[u_\infty^\eps])\|_{L^2}
    &\leq \eps\|\grad_x(G u_\infty^\eps)\|_{L^2}
    +C_b\|u_\infty^\eps\|_{H^1}\\
    &\leq C_b\bigl(\eps\|u_\infty^\eps\|_{H^3}+\|u_\infty^\eps\|_{H^1}\bigr)
    \leq C_b,
  \end{align*}
  by \eqref{eq:u-uniform-positive}, \eqref{eq:u-H1}, and
  Lemma~\ref{lem:stationary-H3-estimate}.
\end{proof}

\subsection{Error bounds for the auxiliary function}

\begin{proposition}
  \label{prop:refined-error}
  Let $h^\eps$ be the error from
  Proposition~\ref{prop:stationary-profile}, and set $q=\Pi h^\eps$
  and $r=(I-\Pi)h^\eps$.
  Let $\cD_\eps$ be given by \eqref{eq:flux-defect}.
  There are constants $C_b,\eps_b>0$ such that, for $0<\eps\leq\eps_b$,
  \begin{equation}
    \|\cD_\eps\|_{L^2}\leq C_b\eps^2,\qquad
    \|q\|_{H^1}\leq C_b\eps,\qquad
    \|r\|_{\cH}\leq C_b\eps^{3/2}.
    \label{eq:refined-kinetic-error-bounds}
  \end{equation}
  Consequently,
  \begin{equation*}
    \|h^\eps\|_{\cH}\leq C_b\eps \,.
  \end{equation*}
\end{proposition}

\begin{proof}
  By Proposition~\ref{prop:stationary-profile} and
  Lemma~\ref{lem:stationary-kinetic-smoothness}, the pair
  $(h^\eps,R[u_\infty^\eps])$ belongs to $\cS_M\times\cS_M$ and satisfies
  \eqref{eq:stationary-pair-hypotheses}.
  Thus Proposition~\ref{prop:stationary-kinetic-stability} applies.
  Lemmas~\ref{lem:stationary-residual-bound},
  \ref{lem:stationary-residual-gradient-bound}, and
  \ref{lem:stationary-residual-first-moment}, together with
  \eqref{eq:stationary-source-size}, give
  \begin{equation*}
    \fS_\eps\bigl[R[u_\infty^\eps]\bigr]
    \leq C_b(\eps^{5/2}+\eps^2+\eps^2)
    \leq C_b\eps^2.
  \end{equation*}
  Using this bound and Lemma~\ref{lem:stationary-residual-bound} in
  \eqref{eq:stationary-stability-flux}--\eqref{eq:stationary-stability-r},
  with $\eps\leq1$, gives
  \eqref{eq:refined-kinetic-error-bounds}.
  Since $h^\eps=q+r$, it also gives
  $\|h^\eps\|_{\cH}\leq\|q\|_{L^2}+\|r\|_{\cH} \leq C_b\eps$.
\end{proof}

\subsection{Identities for the marginal and velocity moments}

Let $h^\eps$, $q$, $r$, and $\cD_\eps$ be as in
Proposition~\ref{prop:refined-error}.

\begin{lemma}
  \label{lem:stationary-identities}
  The stationary kinetic density satisfies
  \begin{equation}
    \Pi\phi_\infty^\eps=m_\infty^\eps=u_\infty^\eps+q,
    \qquad
    (I-\Pi)\phi_\infty^\eps
    =\eps g[m_\infty^\eps]+\bigl(r-\eps g[q]\bigr),
    \label{eq:stationary-splitting}
  \end{equation}
  and $\Pi(r-\eps g[q])=0$.
  Furthermore,
  \begin{equation}
    \int_{\R^n}v\rho_\infty^\eps\,dv
    =Fm_\infty^\eps-\eps\grad_xm_\infty^\eps+\cD_\eps
    \label{eq:stationary-flux-identity}
  \end{equation}
  and
  \begin{equation}
    \int_{\R^n}(v-b)\otimes(v-b)\,\rho_\infty^\eps\,dv
    =m_\infty^\eps(\Id-\eps S)
    +\int_{\R^n}(y\otimes y-\Id)\bigl(r-\eps g[q]\bigr)M\,dy.
    \label{eq:stationary-moment-identity}
  \end{equation}
\end{lemma}

\begin{proof}
  By the definition of $h^\eps$ and the identity $h^\eps=q+r$,
  \begin{equation*}
    \phi_\infty^\eps=u_\infty^\eps+q+\eps g[u_\infty^\eps]+r.
  \end{equation*}
  With $v=b(x)+y$, \eqref{eq:approx-1} gives
  $\rho_\infty^\eps(x,v)\,dv=\phi_\infty^\eps(x,y)M(y)\,dy$.
  Since $\Pi g[u_\infty^\eps]=\Pi r=0$,
  \begin{equation*}
    m_\infty^\eps=\int_{\R^n}\rho_\infty^\eps(x,v)\,dv
    =\Pi\phi_\infty^\eps=u_\infty^\eps+q.
  \end{equation*}
  Subtracting $m_\infty^\eps$ and using the linearity of $g$ gives
  \begin{align*}
    (I-\Pi)\phi_\infty^\eps
    &=\eps g[u_\infty^\eps]+r
    =\eps g[m_\infty^\eps-q]+r\\
    &=\eps g[m_\infty^\eps]+r-\eps g[q].
  \end{align*}
  Moreover, $\Pi(r-\eps g[q])=\Pi r-\eps\Pi g[q]=0$ by
  \eqref{eq:g-corrector-moments}.

  By \eqref{eq:g-corrector-moments} and \eqref{eq:flux-defect}, the
  flux of the remainder is
  \begin{equation*}
    \Pi\bigl((b+y)(r-\eps g[q])\bigr)
    =\Pi(yr)+\eps(\grad_xq+aq)=\cD_\eps.
  \end{equation*}
  Adding the flux in \eqref{eq:Q-flux} with $f=m_\infty^\eps$ gives
  \eqref{eq:stationary-flux-identity}.

  For \eqref{eq:stationary-moment-identity}, $\Pi(y\otimes y)=\Id$ and
  \eqref{eq:g-corrector-moments} give
  \begin{equation*}
    \Pi\bigl((y\otimes y)(m_\infty^\eps+\eps g[m_\infty^\eps])\bigr)
    =m_\infty^\eps(\Id-\eps S).
  \end{equation*}
  The remainder contributes $\Pi\bigl((y\otimes y-\Id)(r-\eps g[q])\bigr)$
  since $\Pi(r-\eps g[q])=0$.
\end{proof}

\subsection{Microscopic correction and the second velocity moment}

For $y=v-b(x)$, the second moment of $M_bm_\infty^\eps$ is
$m_\infty^\eps\Id$. By \eqref{eq:g-corrector-moments}, adding the
correction $\eps M_b g[m_\infty^\eps]$ changes this moment by
$-\eps m_\infty^\eps S$.

\begin{proposition}[Microscopic correction]
  \label{prop:microscopic-correction}
  Under the assumptions of Theorem~\ref{thm:intro-weighted-L2}, there
  are $C_b,\eps_b>0$ such that, for $0<\eps\leq\eps_b$,
  we have
  \begin{equation}
    \bigl\|\rho_\infty^\eps
    -M_b\bigl(m_\infty^\eps+\eps g[m_\infty^\eps]\bigr)
    \bigr\|_{L^2(M_b^{-1})}\leq C_b\eps^{3/2}.
    \label{eq:microscopic-correction}
  \end{equation}
\end{proposition}

\begin{proof}
  Subtracting $m_\infty^\eps+\eps g[m_\infty^\eps]$ from
  $\phi_\infty^\eps$ in \eqref{eq:stationary-splitting} gives $r-\eps g[q]$.
  With $y=v-b(x)$, the squared error is therefore
  \begin{equation*}
    \bigl\|\rho_\infty^\eps
    -M_b\bigl(m_\infty^\eps+\eps g[m_\infty^\eps]\bigr)\bigr\|_{L^2(M_b^{-1})}^2
    =\int_{\T^n\times\R^n}|r-\eps g[q]|^2 M\,dx\,dy.
  \end{equation*}
  By Lemma~\ref{lem:corrector-coercivity} and
  \eqref{eq:refined-kinetic-error-bounds},
  \begin{align*}
    \|r-\eps g[q]\|_{\cH}
    &\leq \|r\|_{\cH}+\eps\|g[q]\|_{\cH}
    \leq \|r\|_{\cH}+C_b\eps\|q\|_{H^1}\\
    &\leq C_b(\eps^{3/2}+\eps^2)\leq C_b\eps^{3/2} \,,
  \end{align*}
  as desired.
\end{proof}

\begin{proposition}[Strained second moment]
  \label{prop:second-moment}
  Under the assumptions of Theorem~\ref{thm:intro-weighted-L2}, there
  are $C_b,\eps_b>0$ such that, for $0<\eps\leq\eps_b$, the second
  velocity moment about $b$ satisfies
  \begin{equation}
    \Bigl\|\int_{\R^n}(v-b)\otimes(v-b)\,\rho_\infty^\eps\,dv
    -m_\infty^\eps(\Id-\eps S)\Bigr\|_{L^2}\leq C_b\eps^{3/2}.
    \label{eq:second-moment-strain}
  \end{equation}
\end{proposition}

\begin{proof}
  The Gaussian moments $\Pi(y_i^2)=1$, $\Pi(y_i^4)=3$, and
  $\Pi(y_i^2y_j^2)=1$ for $i\ne j$ give
  \begin{equation*}
    \int_{\R^n}|y\otimes y-\Id|^2M\,dy
    =\sum_{i=1}^n\Pi\bigl((y_i^2-1)^2\bigr)
    +\sum_{i\ne j}\Pi(y_i^2y_j^2)
    =2n+n(n-1)=n(n+1).
  \end{equation*}
  Applying Cauchy--Schwarz in $y$ for each $x$ gives
  \begin{equation*}
    \Bigl|\int_{\R^n}(y\otimes y-\Id)\bigl(r-\eps g[q]\bigr)M\,dy\Bigr|^2
    \leq n(n+1)\int_{\R^n}\bigl(r-\eps g[q]\bigr)^2M\,dy.
  \end{equation*}
  Integrating this inequality in $x$, taking square roots, and using
  \eqref{eq:stationary-moment-identity} gives
  \begin{align*}
    \left\|\int_{\R^n}(v-b)\otimes(v-b)\,\rho_\infty^\eps\,dv
    -m_\infty^\eps(\Id-\eps S)\right\|_{L^2}
    &\leq \sqrt{n(n+1)}\,\|r-\eps g[q]\|_{\cH}\\
    &\leq C_b\eps^{3/2}
  \end{align*}
  by the proof of Proposition~\ref{prop:microscopic-correction}.
\end{proof}

\subsection{Proofs of Theorems~\ref{thm:intro-weighted-L2}
and~\ref{thm:intro-structure}}
\label{sec:stationary-approximation-proofs}

\begin{proof}[Proof of Theorem~\ref{thm:intro-weighted-L2}]
  By \eqref{eq:centered-isometry} and the decomposition $h^\eps=q+r$,
  \begin{align*}
    \|\rho_\infty^\eps-M_bu_\infty^\eps\|_{L^2(M_b^{-1})}^2
    &=\|q+\eps g[u_\infty^\eps]+r\|_{\cH}^2\\
    &=\|q\|_{L^2}^2+\|\eps g[u_\infty^\eps]+r\|_{\cH}^2,
  \end{align*}
  since $q=q(x)$ and $\Pi g[u_\infty^\eps]=\Pi r=0$.
  Let $c_b'=\frac{c_b}{2\sqrt2}\|S\|_{L^2}$.
  By \eqref{eq:corrector-norm} and \eqref{eq:u-uniform-positive},
  \begin{equation*}
    \|g[u_\infty^\eps]\|_{\cH}^2
    \geq\frac12\|u_\infty^\eps S\|_{L^2}^2
    \geq\frac{c_b^2}{2}\|S\|_{L^2}^2
    =4(c_b')^2.
  \end{equation*}
  The triangle inequality, \eqref{eq:corrector-coercivity}, and
  \eqref{eq:refined-kinetic-error-bounds} therefore give
  \begin{equation}
    \begin{aligned}
      \|\eps g[u_\infty^\eps]+r\|_{\cH}
      &\geq\eps\|g[u_\infty^\eps]\|_{\cH}-\|r\|_{\cH}\\
      &\geq\eps(2c_b'-C_b\eps^{1/2}),
    \end{aligned}
    \label{eq:sharp-constant}
  \end{equation}
  and
  \begin{equation}
    \|\eps g[u_\infty^\eps]+r\|_{\cH}
    \leq\eps\|g[u_\infty^\eps]\|_{\cH}+\|r\|_{\cH}
    \leq C_b\eps.
    \label{eq:sharp-upper-bound}
  \end{equation}
  Combining \eqref{eq:sharp-upper-bound} and
  \eqref{eq:refined-kinetic-error-bounds} in the orthogonal decomposition
  proves \eqref{eq:approx-est}.
  For non-constant $b$, $c_b'>0$ by Lemma~\ref{lem:corrector-coercivity}.
  Reducing $\eps_b$ so that $C_b\eps_b^{1/2}\leq c_b'$ gives
  \begin{equation*}
    \|\rho_\infty^\eps-M_bu_\infty^\eps\|_{L^2(M_b^{-1})}
    \geq\|\eps g[u_\infty^\eps]+r\|_{\cH}
    \geq c_b'\eps,
  \end{equation*}
  proving \eqref{eq:intro-sharp-rate}.

  For constant $b$, it is evident that $\rho_\infty^\eps=M_b$ and
  $u_\infty^\eps \equiv 1$ for every $\eps>0$.
\end{proof}

\begin{proof}[Proof of Theorem~\ref{thm:intro-structure}]
  \restartsteps
  \step
  By \eqref{eq:stationary-splitting},
  \eqref{eq:stationary-flux-identity}
  and
  \eqref{eq:refined-kinetic-error-bounds},
  we have
  \begin{gather*}
    \|m_\infty^\eps-u_\infty^\eps\|_{H^1}
    =\|q\|_{H^1}\leq C_b\eps \,,\\
    \left\|\int_{\R^n}v\rho_\infty^\eps\,dv
    -(Fm_\infty^\eps-\eps\grad_x m_\infty^\eps)\right\|_{L^2}
    =\|\cD_\eps\|_{L^2}\leq C_b\eps^2 \,.
  \end{gather*}
  This proves part (a).

  \step
  By \eqref{eq:centered-isometry} and \eqref{eq:stationary-splitting},
  \begin{equation*}
    \|\rho_\infty^\eps-M_bm_\infty^\eps\|_{L^2(M_b^{-1})}
    =\|(I-\Pi)\phi_\infty^\eps\|_{\cH}
    =\|\eps g[u_\infty^\eps]+r\|_{\cH}.
  \end{equation*}
  Applying \eqref{eq:sharp-constant}--\eqref{eq:sharp-upper-bound} with
  the same $\eps_b$ gives part (b).
\end{proof}

\section{Selection and non-uniformity of the stationary limit}
\label{sec:wolansky-limit}

We identify the limit of $u_\infty^\eps$ as $\eps\to0$ and prove
Theorem~\ref{thm:selected-stationary-limit}.
We then characterize its uniformity and its shape near planar
elliptic stagnation points.
This section and Section~\ref{sec:convergence-rates} use only the
macroscopic estimates of Section~\ref{sec:macroscopic-bounds}.

\subsection{The selected stationary limit}

The map $b\cdot\grad_x:H^1\to L^2$ is bounded, so its kernel $\cI_b$
in \eqref{eq:first-integral-space} is closed.
The proofs below use truncated quotients and $u_0$ itself as test
functions in this space.

\begin{lemma}
  \label{lem:limit-uniqueness}
  Let $w$ and $u$ belong to $\cI_b$ and satisfy
  \eqref{eq:selected-limit-weak} with $u_0$ replaced by $w$
  and by $u$, respectively.
  Suppose that $\Lambda^{-1}\leq u\leq\Lambda$ almost everywhere for
  a constant $\Lambda\geq1$.
  Then $w=u$.
\end{lemma}

\begin{proof}
  For each integer $k\geq1$, truncate $w/u$ at $\pm k$ by setting
  \begin{equation*}
    \theta_k
    =\max\left\{-k,\min \left\{\frac{w}{u},k \right\} \right\}
    =\frac{\max\{-ku,\min\{w,ku\}\}}{u}.
  \end{equation*}
  By the chain rule and the bounds on $u$, the numerator
  and $u^{-1}$ both belong to $\cI_b\cap L^\infty$.
  The product rule gives $\theta_k,\theta_k^2/2\in\cI_b$, with
  weak derivatives
  \begin{equation*}
    \grad_x\theta_k
    =\mathbf{1}_{\{|w|<ku\}}
    \left( \frac{\grad_x w-\theta_k\grad_x u}{u} \right),
    \qquad
    \grad_x(\theta_k^2/2)=\theta_k\grad_x\theta_k \,.
  \end{equation*}

  As in the untruncated calculation
  of~\cite[Section~4.3]{DolbeaultKinderlehrerKowalczyk2002},
  we test \eqref{eq:selected-limit-weak} for $w$ with $\theta_k$ and
  for $u$ with $\theta_k^2/2$. Subtracting and using $w=u\theta_k$
  on $\{|w|<ku\}$ gives
  \begin{align*}
    0
    &=\int_{\T^n}
    \bigl[\grad_x w+aw-\theta_k(\grad_x u+au)\bigr]
    \cdot\grad_x\theta_k\,dx\\
    &=\int_{\{|w|<ku\}}
    (\grad_x w-\theta_k\grad_x u)\cdot\grad_x\theta_k\,dx
    =\int_{\T^n}u|\grad_x\theta_k|^2\,dx.
  \end{align*}
  Since $u\geq\Lambda^{-1}$, the Poincar\'e inequality gives
  $\theta_k=c_k$ almost everywhere for some constant $c_k$.

  Since $u\theta_k\to w$ almost everywhere and $|u\theta_k|\leq|w|\in L^1$,
  dominated convergence gives $c_k u=u\theta_k\to w$ in $L^1(\T^n)$.
  The mass constraints and positivity of $u$ give
  \begin{equation*}
    \|c_k u-u\|_{L^1}
    =|c_k-1|
    =\left|\int_{\T^n}(c_k u-w)\,dx\right|
    \leq\|c_k u-w\|_{L^1}\longrightarrow 0.
  \end{equation*}
  Uniqueness of the $L^1$ limit yields $w=u$ almost everywhere.
\end{proof}

\begin{proof}[Proof of Theorem~\ref{thm:selected-stationary-limit}]
  \restartsteps
  \step[Compactness]
  Let $\eps_j\to0$. By \eqref{eq:u-uniform-positive} and \eqref{eq:u-H1},
  the densities $u_\infty^{\eps_j}$ are bounded in $H^1(\T^n)$.
  By weak compactness and the compact embedding
  $H^1(\T^n)\hookrightarrow L^2(\T^n)$,
  we may pass to a subsequence such that
  \begin{equation*}
    u_\infty^{\eps_j}\rightharpoonup u_0\quad\text{in }H^1,
    \qquad
    u_\infty^{\eps_j}\to u_0\quad\text{in }L^2\text{ and almost everywhere}.
  \end{equation*}
  The pointwise bounds in \eqref{eq:u-uniform-positive} give $c_b\leq
  u_0\leq C_b$ almost everywhere.
  Since $|\T^n|=1$, convergence also holds in $L^1$, so $\int_{\T^n}u_0\,dx=1$.

  \step[The limiting equation]
  By \eqref{eq:stationary-u} and \eqref{eq:rate-operator-bounds},
  \begin{align*}
    \|b\cdot\grad_x u_0\|_{H^{-1}}
    &\leq\|b\cdot\grad_x(u_0-u_\infty^{\eps_j})\|_{H^{-1}}
    +\eps_j\|Gu_\infty^{\eps_j}\|_{H^{-1}}\\
    &\leq\|b\|_{L^\infty}\|u_0-u_\infty^{\eps_j}\|_{L^2}
    +\eps_j C_G\|u_\infty^{\eps_j}\|_{H^1}\longrightarrow0.
  \end{align*}
  Hence $b\cdot\grad_x u_0=0$ almost everywhere and $u_0\in\cI_b$.
  For every $\varphi\in\cI_b$ and $\eps>0$, integration by parts in
  \eqref{eq:stationary-u} and $\grad_x\cdot b=0$ give
  \begin{equation}
    \int_{\T^n}(\grad_x u_\infty^\eps+au_\infty^\eps)\cdot\grad_x\varphi\,dx
    =\frac1\eps\int_{\T^n}u_\infty^\eps\,b\cdot\grad_x\varphi\,dx=0.
    \label{eq:exact-first-integral-test}
  \end{equation}
  Along the subsequence, $\grad_x u_\infty^{\eps_j}\rightharpoonup\grad_x u_0$
  in $L^2$ and $au_\infty^{\eps_j}\to au_0$ in $L^2$, since $a\in L^\infty$.
  Passing to the limit gives \eqref{eq:selected-limit-weak}.

  \step[Uniqueness]
  The bounds on $u_0$ allow us to apply
  Lemma~\ref{lem:limit-uniqueness}: $u_0$ is the unique solution of
  \eqref{eq:selected-limit-weak} in $\cI_b$.
  Convergence of the whole family then follows:
  \begin{equation*}
    u_\infty^\eps\rightharpoonup u_0\quad\text{in }H^1,
    \qquad
    u_\infty^\eps\to u_0\quad\text{in }L^2.
  \end{equation*}

  \step[Strong $H^1$ convergence]
  Testing \eqref{eq:stationary-u} with $u_\infty^\eps$
  and integration by parts give
  \begin{equation}
    \|\grad_x u_\infty^\eps\|_{L^2}^2
    =-\int_{\T^n}au_\infty^\eps\cdot\grad_x u_\infty^\eps\,dx
    =\frac12\int_{\T^n}(\grad_x\cdot a)(u_\infty^\eps)^2\,dx \,.
    \label{eq:limit-energy-identity}
  \end{equation}
  Taking $\varphi=u_0\in\cI_b$ in \eqref{eq:selected-limit-weak} gives the
  same identity for $u_0$. By Cauchy--Schwarz,
  \begin{equation*}
    \|(u_\infty^\eps)^2-u_0^2\|_{L^1}
    \leq \|u_\infty^\eps-u_0\|_{L^2}\|u_\infty^\eps+u_0\|_{L^2}\longrightarrow0.
  \end{equation*}
  Since $\grad_x\cdot a\in L^\infty$, \eqref{eq:limit-energy-identity}
  yields $\|\grad_x u_\infty^\eps\|_{L^2}\to\|\grad_x u_0\|_{L^2}$.
  Since $\grad_x u_\infty^\eps\rightharpoonup\grad_x u_0$ in $L^2$,
  we have
  \begin{equation*}
    \int_{\T^n}\grad_x u_\infty^\eps\cdot\grad_x u_0\,dx
    \longrightarrow \|\grad_x u_0\|_{L^2}^2 \,.
  \end{equation*}
  Therefore,
  \begin{align*}
    \|\grad_x u_\infty^\eps-\grad_x u_0\|_{L^2}^2
    &=\|\grad_x u_\infty^\eps\|_{L^2}^2+\|\grad_x u_0\|_{L^2}^2
    -2\int_{\T^n}\grad_x u_\infty^\eps\cdot\grad_x u_0\,dx\\
    &\longrightarrow 2\|\grad_x u_0\|_{L^2}^2-2\|\grad_x u_0\|_{L^2}^2=0.
  \end{align*}
  Together with $\|u_\infty^\eps-u_0\|_{L^2}\to0$, this proves
  \eqref{eq:selected-limit-H1}.

  \step[Uniformity criterion]
  The constant $1$ belongs to $\cI_b$ and has mass one. Substituting it
  into the weak equation in \eqref{eq:selected-limit-weak} gives the pairing
  \begin{equation*}
    \int_{\T^n}a\cdot\grad_x\varphi\,dx
    =-\int_{\T^n}(\grad_x\cdot a)\varphi\,dx.
  \end{equation*}
  By uniqueness, $u_0\equiv1$ if and only if this integral vanishes
  for every $\varphi\in\cI_b$, proving \eqref{eq:limit-uniformity-criterion}.
\end{proof}

\begin{remark}
  Since $G1=\grad_x\cdot a$, the stationary equation \eqref{eq:stationary-u}
  and uniqueness in Lemma~\ref{lem:resolvent} give, for each $\eps>0$,
  \begin{equation}
    u_\infty^\eps\equiv1
    \quad\Longleftrightarrow\quad\grad_x\cdot a\equiv0.
    \label{eq:exact-uniformity-criterion}
  \end{equation}
  If $\grad_x\cdot a\not\equiv0$ but is orthogonal in $L^2$ to every
  $\varphi\in\cI_b$, then $u_\infty^\eps$ is non-uniform for every $\eps>0$
  and $u_0\equiv1$ by \eqref{eq:limit-uniformity-criterion}.
\end{remark}

\subsection{Quantitative non-uniformity}

A smooth first integral with a nonzero pairing in
\eqref{eq:limit-uniformity-criterion} gives an explicit $L^p$ lower bound
that is independent of $\eps$.

\begin{proposition}[Lower bound from a first integral]
  \label{prop:nonuniform-witness}
  Let $\varphi\in C^\infty(\T^n)$ be a real-valued first integral of $b$. Set
  \begin{equation*}
    \alpha_\varphi=\int_{\T^n}\varphi(\grad_x\cdot a)\,dx,
    \qquad A_\varphi=\Delta_x\varphi-a\cdot\grad_x\varphi.
  \end{equation*}
  If $\alpha_\varphi\ne0$, then for every $\eps>0$ and $1\leq p\leq\infty$,
  \begin{equation}
    \|u_\infty^\eps-1\|_{L^p}
    \geq\frac{|\alpha_\varphi|}{\|A_\varphi\|_{L^{p'}}}>0,
    \qquad \frac1p+\frac1{p'}=1.
    \label{eq:uniform-separation}
  \end{equation}
  The same bound holds for $\|u_0-1\|_{L^p}$.
\end{proposition}

\begin{proof}
  By periodic integration by parts and \eqref{eq:exact-first-integral-test},
  \begin{align*}
    \int_{\T^n}u_\infty^\eps A_\varphi\,dx
    &=-\int_{\T^n}(\grad_x u_\infty^\eps+au_\infty^\eps)
    \cdot\grad_x\varphi\,dx=0,\\
    \int_{\T^n}A_\varphi\,dx
    &=-\int_{\T^n}a\cdot\grad_x\varphi\,dx
    =\int_{\T^n}\varphi(\grad_x\cdot a)\,dx=\alpha_\varphi.
  \end{align*}
  Subtracting gives
  \begin{equation}
    \int_{\T^n}(u_\infty^\eps-1)A_\varphi\,dx=-\alpha_\varphi.
    \label{eq:witness-moment}
  \end{equation}
  H\"older's inequality gives
  $|\alpha_\varphi|\leq\|u_\infty^\eps-1\|_{L^p}\|A_\varphi\|_{L^{p'}}$.
  Since $A_\varphi$ has nonzero mean, $\|A_\varphi\|_{L^{p'}}>0$,
  which gives \eqref{eq:uniform-separation}.
  For $u_0$, \eqref{eq:selected-limit-weak} gives $\int_{\T^n}u_0
  A_\varphi\,dx=0$,
  so the same calculation applies.
\end{proof}

In two dimensions, a local streamfunction for $b=(b_1,b_2)$ is a function
$H$ satisfying
\begin{equation*}
  \partial_{x_1}H=b_2,\qquad \partial_{x_2}H=-b_1,
  \qquad\text{equivalently}\qquad
  b=J\grad_x H,\quad J=
  \begin{pmatrix}0&-1\\1&0
  \end{pmatrix}.
\end{equation*}
Since $\grad_x\cdot b=0$, the one-form $b_2\,dx_1-b_1\,dx_2$ is closed.
Thus $H$ exists on each coordinate ball and is unique up to an
additive constant.

\begin{proposition}[A first integral near a planar elliptic stagnation point]
  \label{prop:planar-elliptic-nonuniformity}
  Let $n=2$ and suppose that $x_0$ is a nondegenerate elliptic stagnation
  point of $b$, that is,
  \begin{equation}
    b(x_0)=0,\qquad \det D_xb(x_0)>0.
    \label{eq:elliptic-center-condition}
  \end{equation}
  There is a nonnegative $\varphi\in C^\infty(\T^2)$, equal to $1$ near $x_0$
  and supported in a neighborhood of $x_0$, such that
  \begin{equation*}
    b\cdot\grad_x\varphi=0,\qquad
    \alpha_\varphi=\int_{\T^2}\varphi(\grad_x\cdot a)\,dx<0.
  \end{equation*}
  Consequently, $u_0\not\equiv1$ and
  $\inf_{\eps>0}\|u_\infty^\eps-1\|_{L^p}>0$ for every $1\leq p\leq\infty$.
\end{proposition}

\begin{proof}
  \restartsteps
  \step[Local streamfunction]
  Choose a local streamfunction $H$ on a coordinate ball about $x_0$.
  By \eqref{eq:elliptic-center-condition}, $\grad_x H(x_0)=0$ and
  $\det D_x^2H(x_0)=\det D_xb(x_0)>0$. Thus $D_x^2H(x_0)$ is definite.
  Choose the sign of $K=\pm(H-H(x_0))$ so that $D_x^2K(x_0)$ is positive
  definite. Then $K(x_0)=0$ and $b\cdot\grad_x K=0$. By the Morse lemma,
  there are smooth local coordinates $z=(z_1,z_2)$ centered at $x_0$
  in which $K=|z|^2$.

  By \eqref{eq:strain-rotation} and the trace identity for a $2\times2$
  matrix,
  \begin{equation*}
    \grad_x\cdot a=\operatorname{tr}\bigl((D_xb)^2\bigr)
    =(\grad_x\cdot b)^2-2\det D_xb=-2\det D_xb .
  \end{equation*}
  Thus $(\grad_x\cdot a)(x_0)<0$ by \eqref{eq:elliptic-center-condition}.
  Choose $r>0$ so that $\overline{B_r(0)}$ lies in the coordinate image
  and $\grad_x\cdot a<0$ on $N=z^{-1}(B_r(0))$.

  \step[A first integral supported near $x_0$]
  Choose a smooth $\zeta:\R\to[0,1]$ equal to $1$ near $0$ and to $0$
  on $[r^2/2,\infty)$. Set $\varphi=\zeta(K)$ on $N$ and extend it by
  zero to $\T^2$. Since $K=|z|^2$, $\varphi$ vanishes near $\partial N$,
  so the extension is smooth. It equals $1$ near $x_0$ and satisfies
  $b\cdot\grad_x\varphi=\zeta'(K)b\cdot\grad_x K=0$ on $N$.
  Since $\varphi\geq0$ and $\grad_x\cdot a<0$ on $N$,
  \begin{equation*}
    \alpha_\varphi=\int_N\varphi(\grad_x\cdot a)\,dx<0 .
  \end{equation*}
  Proposition~\ref{prop:nonuniform-witness} gives the stated bounds.
\end{proof}

\subsection{Orbit balance and the density near vortex centers}
\label{sec:orbit-balance}

In two dimensions, we derive the flux balance across closed orbits and use it
to prove that $u_0$ has a strict local minimum at each nondegenerate elliptic
stagnation point.

A \emph{period annulus} is an open annulus foliated by periodic orbits of $b$
winding once around it. A streamfunction $H$ exists on this annulus since
the closed form $b_2\,dx_1-b_1\,dx_2$ has zero integral around each orbit.

\begin{lemma}[Orbit balance on a period annulus]
  \label{lem:orbit-balance}
  Let $H$ be smooth on the period annulus $A$, with $\grad_x H\ne0$,
  and suppose each level $\Gamma_k=\{H=k\}$, $k\in I=H(A)$, is a single orbit.
  With $\nu=\grad_x H/|\grad_x H|$ and $d\ell$ denoting arclength, set
  \begin{equation*}
    p(k)=\int_{\Gamma_k}|\grad_x H|\,d\ell,\qquad
    \Phi_a(k)=\int_{\Gamma_k}a\cdot\nu\,d\ell.
  \end{equation*}
  Then $u_0=U(H)$ almost everywhere on $A$ for some $U\in H^1_{\rm loc}(I)$,
  and there is a constant $C$ such that
  \begin{equation}
    p(k)U'(k)+\Phi_a(k)U(k)=C \qquad\text{for almost every }k\in I.
    \label{eq:orbit-balance}
  \end{equation}
  For each $\eps>0$, the net flux of $Fu_0-\eps\grad_x u_0$ across
  $\Gamma_k$ in the direction of $\nu$ is $-\eps C$ for almost every $k\in I$.
  If one orbit $\Gamma_{k_0}$ is the boundary of an embedded disk in
  $\T^2$, then $C=0$ on the whole annulus.
\end{lemma}

\begin{proof}
  Take an angular coordinate $s$ on one
  orbit and carry it to nearby orbits along the flow of
  $\grad_x H/|\grad_x H|^2$. In these coordinates $k=H$ increases at unit
  speed along this transverse flow, and $b\cdot\grad_x$ is a nonzero
  multiple of $\partial_s$. Since $u_0\in\cI_b$, its weak derivative in $s$
  vanishes. Hence $u_0=U(H)$ almost everywhere on the annulus, with
  $U\in H^1_{\rm loc}(I)$.

  For $\zeta\in C_c^\infty(I)$, let
  $\varphi=\zeta(H)$ on $A$ and extend it by zero. Then $\varphi\in\cI_b$ and
  \begin{equation*}
    \grad_x u_0=U'(H)\grad_x H,\qquad
    \grad_x\varphi=\zeta'(H)\grad_x H\quad\text{on }A.
  \end{equation*}
  On $\Gamma_k$ we have $H=k$, and the coarea formula gives
  $dx=|\grad_x H|^{-1}\,d\ell\,dk$. Applying it to each term in
  \eqref{eq:selected-limit-weak} yields
  \begin{align*}
    \int_A\grad_x u_0\cdot\grad_x\varphi\,dx
    &=\int_I U'(k)\zeta'(k)
    \underbrace{\int_{\Gamma_k}\frac{|\grad_x H|^2}{|\grad_x
    H|}\,d\ell}_{p(k)}\,dk,\\
    \int_A u_0\,a\cdot\grad_x\varphi\,dx
    &=\int_I U(k)\zeta'(k)
    \underbrace{\int_{\Gamma_k}\frac{a\cdot\grad_x H}{|\grad_x
    H|}\,d\ell}_{\Phi_a(k)}\,dk.
  \end{align*}
  The weak equation says that these integrals sum to zero. Thus
  for every $\zeta\in C_c^\infty(I)$,
  \begin{equation*}
    \bigl\langle(pU'+\Phi_a U)',\zeta\bigr\rangle
    =-\int_I\bigl(p(k)U'(k)+\Phi_a(k)U(k)\bigr)\zeta'(k)\,dk=0 \,.
  \end{equation*}
  Hence $pU'+\Phi_a U$ has zero weak derivative on the interval $I$.
  Its locally absolutely continuous representative is constant, proving
  \eqref{eq:orbit-balance}.

  On $\Gamma_k$, $b\cdot\nu=0$ and $\grad_x H\cdot\nu=|\grad_x H|$.
  Since $F=b-\eps a$ and $u_0=U(H)$, the normal component of the flux is,
  for almost every $k\in I$,
  \begin{align*}
    (Fu_0-\eps\grad_x u_0)\cdot\nu
    &=U(k)\,b\cdot\nu-\eps U(k)\,a\cdot\nu-\eps U'(k)\,\grad_x H\cdot\nu\\
    &=-\eps\bigl(U(k)\,a\cdot\nu+U'(k)|\grad_x H|\bigr).
  \end{align*}
  Integrating around $\Gamma_k$ and using \eqref{eq:orbit-balance} gives
  \begin{align*}
    \int_{\Gamma_k}(Fu_0-\eps\grad_x u_0)\cdot\nu\,d\ell
    &=-\eps\left(U'(k)\int_{\Gamma_k}|\grad_x H|\,d\ell
    +U(k)\int_{\Gamma_k}a\cdot\nu\,d\ell\right)\\
    &=-\eps\bigl(p(k)U'(k)+\Phi_a(k)U(k)\bigr)=-\eps C.
  \end{align*}

  Suppose $\Gamma_{k_0}$ bounds a disk. Choose $k_-<k_0<k_+$ close enough
  to $k_0$ that $\Gamma_{k_-}$ and $\Gamma_{k_+}$ bound a collar of
  $\Gamma_{k_0}$ in $A$. Since $\Gamma_{k_0}$ separates $\T^2$, the
  complement of the open collar has two components, one at each boundary
  curve. Choose $\zeta\in C^\infty([k_-,k_+])$ equal to $1$ near $k_-$
  and $0$ near $k_+$. Extending $\zeta(H)$ by these constants on the two
  components gives a smooth first integral on $\T^2$. Testing
  \eqref{eq:selected-limit-weak} with it and using \eqref{eq:orbit-balance}
  gives
  \begin{equation*}
    0=\int_{k_-}^{k_+}(pU'+\Phi_a U)\zeta'\,dk
    =C\bigl(\zeta(k_+)-\zeta(k_-)\bigr)=-C .
  \end{equation*}
\end{proof}

\begin{proposition}
  \label{prop:elliptic-depletion}
  Let $n=2$ and let $x_0$ be a nondegenerate elliptic stagnation point
  of $b$. There are a neighborhood $N$ of $x_0$, a number $k_*>0$,
  and a smooth first integral $K:N\to[0,k_*)$ whose only zero is $x_0$.
  For $0<k<k_*$, the level curve $\Gamma_k=\{x\in N:K(x)=k\}$ is a
  closed orbit bounding the disk $\{x\in N:K(x)<k\}$. On $N$ we have
  $u_0=U(K)$ almost everywhere, where $U$ is continuous and strictly
  increasing on $(0,k_*)$.
\end{proposition}

\begin{proof}
  \restartsteps
  \step[Closed orbits around $x_0$]
  Take $K=|z|^2$ on $N=z^{-1}(B_r(0))$ as in the proof of
  Proposition~\ref{prop:planar-elliptic-nonuniformity} and put $k_*=r^2$.
  For $0<k<k_*$,
  $\Gamma_k$ is the image under $z^{-1}$ of the circle $|z|=\sqrt{k}$
  and bounds the disk $z^{-1}(B_{\sqrt{k}}(0))=\{x\in N:K(x)<k\}$.
  Since $b=\pm J\grad_x K$ is tangent to $\Gamma_k$ and never vanishes
  there, this curve is a single periodic orbit. Lemma~\ref{lem:orbit-balance}
  on $N\setminus\{x_0\}$ gives $u_0=U(K)$ almost everywhere and
  $pU'+\Phi_a U=0$ on $(0,k_*)$.

  \step[Monotonicity]
  The outward unit normal to $\{K<k\}$ is $\grad_x K/|\grad_x K|$.
  Since $\grad_x\cdot a<0$ on $N$, the divergence theorem gives
  \begin{equation*}
    \Phi_a(k)=\int_{\Gamma_k}a\cdot\frac{\grad_x K}{|\grad_x K|}\,d\ell
    =\int_{\{x\in N:K(x)<k\}}\grad_x\cdot a\,dx<0.
  \end{equation*}
  Since $p>0$ and $U\geq c_b>0$, the orbit equation gives
  $U'=-\Phi_a U/p>0$ almost everywhere. Thus the locally absolutely
  continuous representative of $U$ is strictly increasing on $(0,k_*)$.
\end{proof}

\begin{corollary}[Persistent non-uniformity in the plane]
  \label{cor:intro-elliptic}
  Let $n=2$ and let $x_0$ be a nondegenerate elliptic stagnation point
  of $b$. Then $u_0\not\equiv1$ and, for every $1\leq p\leq\infty$,
  \begin{equation*}
    \inf_{\eps>0}\|u_\infty^\eps-1\|_{L^p(\T^2)}>0.
  \end{equation*}
  Near $x_0$, $u_0$ has a continuous representative with a strict
  positive local minimum at $x_0$. It is constant on each closed orbit
  around $x_0$ and increases strictly from inner to outer orbits.
\end{corollary}

\begin{proof}
  Proposition~\ref{prop:planar-elliptic-nonuniformity} gives the
  non-uniformity bounds.
  Extend the strictly increasing profile of
  Proposition~\ref{prop:elliptic-depletion}
  continuously by $U(0)=\lim_{k\downarrow0}U(k)\geq c_b>0$.
  Since $K(x)>K(x_0)=0$ on $N\setminus\{x_0\}$, the representative
  $U(K(x))$ has a strict local minimum at $x_0$.
\end{proof}

By Proposition~\ref{prop:kinetic-limit}, the spatial marginal $m_\infty^\eps$
converges to $u_0$ in $L^2(\T^2)$. The minimum at $x_0$ agrees with
the observation that inertial particles leave regions
where vorticity dominates strain~\cite{Maxey1987,SquiresEaton1991}.

\section{Convergence rates}
\label{sec:convergence-rates}

We characterize the $H^1$ convergence rate of $u_\infty^\eps$ to $u_0$
in terms of the transport equation $b\cdot\grad_x\chi=Gu_0$.
The rate is $\cO(\eps)$ exactly when this equation has an $H^1$
solution, as asserted in Theorem~\ref{thm:intro-rate}.

Since $u_0\in H^1$, we interpret \eqref{eq:limit-transport-corrector}
in $H^{-1}$ using \eqref{eq:weak-operators}.

\begin{theorem}
  \label{thm:limit-corrector-rate}
  Let $u_0$ be the limit from Theorem~\ref{thm:selected-stationary-limit}.
  There are constants $0<k_b\leq C_b$, depending only on $b$ and the
  dimension, such that for $0<\eps\leq1$ and every $\chi\in H^1(\T^n)$,
  \begin{equation}
    \|u_\infty^\eps-u_0\|_{H^1}
    \leq C_b\left(
      \|Gu_0-b\cdot\grad_x\chi\|_{H^{-1}}
      +\eps\left\|\chi-\int_{\T^n}\chi\,dx\right\|_{H^1}
    \right).
    \label{eq:approximate-transport-rate}
  \end{equation}
  With $V$ the mean-zero subspace of $H^1$, set
  \begin{equation}
    \fK_b(\eps)
    =\inf_{\chi\in V}
    \left(
      \|Gu_0-b\cdot\grad_x\chi\|_{H^{-1}}^2
      +\eps^2\|\chi\|_{H^1}^2
    \right)^{1/2}.
    \label{eq:rate-functional}
  \end{equation}
  Then $\fK_b(\eps)\to0$ as $\eps\to0$, and for every $0<\eps\leq1$,
  \begin{equation}
    k_b\fK_b(\eps)
    \leq\|u_\infty^\eps-u_0\|_{H^1}
    \leq C_b\fK_b(\eps).
    \label{eq:rate-functional-equivalence}
  \end{equation}
  In particular,
  \begin{equation}
    \|u_\infty^\eps-u_0\|_{H^1}=\cO(\eps)
    \quad\Longleftrightarrow\quad
    \text{\eqref{eq:limit-transport-corrector} has a solution in }H^1.
    \label{eq:first-order-rate-criterion}
  \end{equation}
  For any such solution $\chi$,
  \begin{equation}
    \|u_\infty^\eps-u_0\|_{H^1}
    \leq C_b\eps\left\|\chi-\int_{\T^n}\chi\,dx\right\|_{H^1}.
    \label{eq:exact-corrector-rate}
  \end{equation}
\end{theorem}

\begin{proof}
  \restartsteps
  \step[Upper bound from an approximate corrector]
  Set $e_\eps=u_\infty^\eps-u_0$. Both densities have mass one, so
  $e_\eps\in V$.
  By \eqref{eq:stationary-u} and $b\cdot\grad_xu_0=0$,
  $\cL_\eps e_\eps=-\cL_\eps u_0=\eps Gu_0$. Hence for $\chi\in V$,
  \begin{align}
    \cL_\eps(e_\eps-\eps\chi)
    &=\eps Gu_0-\eps(b\cdot\grad_x\chi-\eps G\chi)
    \nonumber\\
    &=\eps(Gu_0-b\cdot\grad_x\chi)+\eps^2G\chi.
    \label{eq:rate-error-residual}
  \end{align}
  Since $e_\eps-\eps\chi\in V$, the resolvent estimate
  \eqref{eq:limit-H1-resolvent} and \eqref{eq:rate-operator-bounds} give
  \begin{align*}
    \|e_\eps-\eps\chi\|_{H^1}
    &\leq\frac{C_R}{\eps}\|\cL_\eps(e_\eps-\eps\chi)\|_{H^{-1}}\\
    &\leq C_R\|Gu_0-b\cdot\grad_x\chi\|_{H^{-1}}
    +C_RC_G\eps\|\chi\|_{H^1}.
  \end{align*}
  The triangle inequality then gives
  \begin{equation}
    \|e_\eps\|_{H^1}
    \leq C_R\|Gu_0-b\cdot\grad_x\chi\|_{H^{-1}}
    +(1+C_RC_G)\eps\|\chi\|_{H^1}.
    \label{eq:rate-explicit-upper}
  \end{equation}
  For any $\chi\in H^1$, subtracting its mean leaves $b\cdot\grad_x\chi$
  unchanged, so \eqref{eq:rate-explicit-upper} gives
  \eqref{eq:approximate-transport-rate}. Applying Cauchy--Schwarz to the
  two terms in \eqref{eq:rate-explicit-upper} and taking the infimum over
  $\chi\in V$ gives the upper bound in \eqref{eq:rate-functional-equivalence}.

  \step[Lower bound from the rescaled error]
  Take $\chi_\eps=e_\eps/\eps\in V$ in \eqref{eq:rate-functional}.
  By \eqref{eq:stationary-u} and $b\cdot\grad_xu_0=0$,
  \begin{equation*}
    b\cdot\grad_x\chi_\eps=\eps^{-1}b\cdot\grad_xu_\infty^\eps
    =Gu_\infty^\eps,\qquad Gu_0-b\cdot\grad_x\chi_\eps=-Ge_\eps.
  \end{equation*}
  Thus \eqref{eq:rate-functional} and \eqref{eq:rate-operator-bounds} give
  \begin{align}
    \fK_b(\eps)^2
    &\leq\|Ge_\eps\|_{H^{-1}}^2+\|e_\eps\|_{H^1}^2
    \nonumber\\
    &\leq(C_G^2+1)\|e_\eps\|_{H^1}^2.
    \label{eq:rate-explicit-lower}
  \end{align}
  This gives the lower bound with $k_b=(C_G^2+1)^{-1/2}$.
  Since $e_\eps\to0$ in $H^1$ by \eqref{eq:selected-limit-H1},
  $\fK_b(\eps)\to0$.

  \step[Criterion for $\cO(\eps)$ rate]
  If $\chi\in H^1$ solves \eqref{eq:limit-transport-corrector}, the residual
  in \eqref{eq:approximate-transport-rate} vanishes, giving
  \eqref{eq:exact-corrector-rate}.
  Conversely, if $\|e_\eps\|_{H^1}=\cO(\eps)$, then $\chi_\eps=e_\eps/\eps$
  is bounded in $H^1$ as $\eps\to0$. Along a sequence $\eps_j\downarrow0$,
  $\chi_{\eps_j}\rightharpoonup\chi$ in $H^1$ for some $\chi\in V$.
  By Step~2, for every $\varphi\in H^1$,
  \begin{equation*}
    -\int_{\T^n}\chi_{\eps_j}\,b\cdot\grad_x\varphi\,dx
    =\langle Gu_\infty^{\eps_j},\varphi\rangle.
  \end{equation*}
  Passing to the limit by weak $L^2$ convergence on the left and strong
  $H^1$ convergence of $u_\infty^{\eps_j}$ on the right gives
  $b\cdot\grad_x\chi=Gu_0$ in $H^{-1}$. This proves
  \eqref{eq:first-order-rate-criterion}.
\end{proof}

The argument in Step~3 also shows that $\|u_\infty^\eps-u_0\|_{L^2}=\cO(\eps)$
implies the existence of a distributional solution $\chi\in L^2$ of
\eqref{eq:limit-transport-corrector}.

\begin{proposition}[Lower bound for macroscopic convergence]
  \label{prop:macroscopic-rate}
  Under the assumptions of Theorem~\ref{thm:intro-weighted-L2},
  if $Gu_0=0$, then $u_\infty^\eps=u_0$ for every $\eps>0$.
  If $Gu_0\neq0$, then there is $\eps_1>0$ such that
  \begin{equation*}
    \|u_\infty^\eps-u_0\|_{L^2}
    \geq\frac{\|Gu_0\|_{H^{-1}}}{2\|b\|_{L^\infty}}\,\eps
    \qquad\text{for }0<\eps\leq\eps_1.
  \end{equation*}
\end{proposition}

\begin{proof}
  If $Gu_0=0$, then $\cL_\eps u_0=b\cdot\grad_xu_0-\eps Gu_0=0$.
  Since $u_0$ has mass one, Lemma~\ref{lem:resolvent} gives $u_\infty^\eps=u_0$.

  If $Gu_0\neq0$, then $Gu_\infty^\eps\to Gu_0$ in $H^{-1}$ by
  \eqref{eq:selected-limit-H1} and \eqref{eq:rate-operator-bounds}.
  For sufficiently small $\eps$, \eqref{eq:stationary-u} and
  $b\cdot\grad_xu_0=0$ therefore give
  \begin{align*}
    0<\tfrac{\eps}{2}\|Gu_0\|_{H^{-1}}
    &\leq\eps\|Gu_\infty^\eps\|_{H^{-1}}
    =\|b\cdot\grad_x(u_\infty^\eps-u_0)\|_{H^{-1}}\\
    &\leq\|b\|_{L^\infty}\|u_\infty^\eps-u_0\|_{L^2}.
  \end{align*}
  Dividing by $\|b\|_{L^\infty}>0$ gives the lower bound.
\end{proof}

Suppose $Gu_0\neq0$ and fix an $H^1$ corrector $\chi$, normalized to have
zero mean. Proposition~\ref{prop:macroscopic-rate} and
\eqref{eq:exact-corrector-rate}
give, for all sufficiently small $\eps>0$,
\begin{equation*}
  \frac{\|Gu_0\|_{H^{-1}}}{2\|b\|_{L^\infty}}\,\eps
  \leq \|u_\infty^\eps-u_0\|_{L^2}
  \leq \|u_\infty^\eps-u_0\|_{H^1}
  \leq C_b\|\chi\|_{H^1}\,\eps.
\end{equation*}
Thus each error is bounded above and below by positive multiples of $\eps$.

\section{The limit of the stationary kinetic density}
\label{sec:kinetic-limit}

We now show that the limit of the stationary kinetic density
$\rho^\eps$ converges to $M_bu_0$.

\begin{proposition}[Limit of the stationary kinetic density]
  \label{prop:kinetic-limit}
  Under the assumptions of Theorem~\ref{thm:intro-weighted-L2}, let
  $u_0$ be the profile selected in Theorem~\ref{thm:selected-stationary-limit}.
  As $\eps\to0$,
  \begin{equation}
    \rho_\infty^\eps\longrightarrow M_bu_0
    \quad\text{in }L^2(M_b^{-1}),
    \qquad
    m_\infty^\eps\longrightarrow u_0
    \quad\text{in }L^2(\T^n).
    \label{eq:intro-kinetic-convergence}
  \end{equation}
  There are $C_b,\eps_b>0$ such that, for $0<\eps\leq\eps_b$,
  \begin{equation}
    \|m_\infty^\eps-u_0\|_{L^2}
    \leq\|\rho_\infty^\eps-M_bu_0\|_{L^2(M_b^{-1})}
    \leq C_b\eps+\|u_\infty^\eps-u_0\|_{L^2}.
    \label{eq:intro-kinetic-upper}
  \end{equation}
  If $b$ is non-constant, then there is $c_b''>0$ such that
  \begin{equation}
    \|\rho_\infty^\eps-M_bu_0\|_{L^2(M_b^{-1})}
    \geq c_b''\bigl(\eps+\|u_\infty^\eps-u_0\|_{L^2}\bigr)
    \label{eq:intro-kinetic-lower}
  \end{equation}
  for all sufficiently small $\eps>0$.
\end{proposition}

\begin{proof}
  \restartsteps
  \step[Upper bound and convergence]
  The orthogonal splitting \eqref{eq:intro-splitting} with $f=u_0$
  gives the first inequality in \eqref{eq:intro-kinetic-upper}.
  For the second inequality, add and subtract $M_bu_\infty^\eps$ to obtain
  \begin{equation*}
    \rho_\infty^\eps-M_bu_0
    =(\rho_\infty^\eps-M_bu_\infty^\eps)+M_b(u_\infty^\eps-u_0).
  \end{equation*}
  The triangle inequality in $L^2(M_b^{-1})$ bounds the norm of this sum
  by the sum of the two norms,
  \begin{equation*}
    \|\rho_\infty^\eps-M_bu_0\|_{L^2(M_b^{-1})}
    \leq\|\rho_\infty^\eps-M_bu_\infty^\eps\|_{L^2(M_b^{-1})}
    +\|M_b(u_\infty^\eps-u_0)\|_{L^2(M_b^{-1})}.
  \end{equation*}
  The first term is at most $C_b\eps$ by \eqref{eq:approx-est}.
  For the second term, by \eqref{eq:centered-isometry},
  \begin{align*}
    \|M_b(u_\infty^\eps-u_0)\|_{L^2(M_b^{-1})}^2
    &=\|u_\infty^\eps-u_0\|_{L^2}^2 \,.
  \end{align*}
  \eqref{eq:intro-kinetic-upper} then follows.
  Since $u_\infty^\eps\to u_0$ in $L^2$ by \eqref{eq:selected-limit-H1},
  \eqref{eq:intro-kinetic-upper} gives both limits in
  \eqref{eq:intro-kinetic-convergence}.

  \step[Lower bound]
  If $b$ is non-constant, Theorem~\ref{thm:intro-structure}(b) and
  the splitting \eqref{eq:intro-splitting} with $f=u_0$ give, for
  sufficiently small $\eps$,
  \begin{equation*}
    c_b'\eps\leq\|\rho_\infty^\eps-M_bm_\infty^\eps\|_{L^2(M_b^{-1})}
    \leq\|\rho_\infty^\eps-M_bu_0\|_{L^2(M_b^{-1})}.
  \end{equation*}
  Write $u_\infty^\eps-u_0=(u_\infty^\eps-m_\infty^\eps)+(m_\infty^\eps-u_0)$.
  The $L^2$ triangle inequality gives
  \begin{equation*}
    \|u_\infty^\eps-u_0\|_{L^2}
    \leq\|u_\infty^\eps-m_\infty^\eps\|_{L^2}+\|m_\infty^\eps-u_0\|_{L^2}.
  \end{equation*}
  By \eqref{eq:intro-projection}, the first term is at most
  $\|u_\infty^\eps-m_\infty^\eps\|_{H^1}\leq C_b\eps$.
  The first inequality in \eqref{eq:intro-kinetic-upper} bounds the second
  term by $\|\rho_\infty^\eps-M_bu_0\|_{L^2(M_b^{-1})}$.
  Substituting these bounds and adding $\eps$ to both sides gives
  \begin{align*}
    \eps+\|u_\infty^\eps-u_0\|_{L^2}
    &\leq(1+C_b)\eps+\|\rho_\infty^\eps-M_bu_0\|_{L^2(M_b^{-1})}\\
    &\leq\left(1+\frac{1+C_b}{c_b'}\right)\|\rho_\infty^\eps-M_bu_0\|_{L^2(M_b^{-1})}.
  \end{align*}
  This proves \eqref{eq:intro-kinetic-lower}.
\end{proof}

By \eqref{eq:rate-functional-equivalence}, the right-hand side of
\eqref{eq:intro-kinetic-upper} is at most $C_b(\eps+\fK_b(\eps))$.
For non-constant $b$, \eqref{eq:intro-kinetic-upper} and
\eqref{eq:intro-kinetic-lower}
give a first-order kinetic bound exactly when
$\|u_\infty^\eps-u_0\|_{L^2}=\cO(\eps)$.

\begin{proof}[Proof of Theorem~\ref{thm:intro-rate}]
  The macroscopic equivalence is \eqref{eq:first-order-rate-criterion}.
  For an $H^1$ corrector, \eqref{eq:exact-corrector-rate} gives
  $\|u_\infty^\eps-u_0\|_{L^2}\leq\|u_\infty^\eps-u_0\|_{H^1}=\cO(\eps)$.
  Thus \eqref{eq:intro-kinetic-upper} gives the first-order kinetic bound,
  and \eqref{eq:intro-kinetic-lower} gives a matching lower bound
  when $b$ is non-constant.
\end{proof}

For a smooth first integral $\varphi$ with $\alpha_\varphi\ne0$,
\eqref{eq:uniform-separation} with $p=2$ and \eqref{eq:intro-projection}
give, for sufficiently small $\eps$,
\begin{equation}
  \|m_\infty^\eps-1\|_{L^2}
  \geq\|u_\infty^\eps-1\|_{L^2}-\|m_\infty^\eps-u_\infty^\eps\|_{L^2}
  \geq\frac{|\alpha_\varphi|}{\|A_\varphi\|_{L^2}}
  -C_b\eps.
  \label{eq:kinetic-nonuniform-separation}
\end{equation}
Letting $\eps\to0$ in \eqref{eq:kinetic-nonuniform-separation} gives
$\|u_0-1\|_{L^2}>0$ for the planar fields of
Proposition~\ref{prop:planar-elliptic-nonuniformity}.
If $u_0=1$ by \eqref{eq:limit-uniformity-criterion}, the limiting density
is $M_b$, with uniform spatial marginal and mean velocity $b(x)$.

\section{Examples}
\label{sec:examples}

Table~\ref{tab:stationary-examples} summarizes the examples below.
For constant fields and shears, $a=0$, so testing \eqref{eq:selected-limit-weak}
with $u_0$ gives $\grad_x u_0=0$. In the last row, $u_0\in\cI_b$ and the
equation holds for every $\varphi\in\cI_b$.

\begin{table}[htbp]
  \centering
  \caption{Stationary limits and kinetic errors as $\eps\to0$.
  An $o(1)$ entry records convergence when no rate is computed here.}
  \label{tab:stationary-examples}
  \small
  \setlength{\tabcolsep}{4pt}
  \renewcommand{\arraystretch}{1.2}
  \begin{tabular}{@{}llcl@{}}
    \hline
    Flow & Limiting equation & Uniform $u_0$? &
    $\|\rho_\infty^\eps-M_bu_0\|_{L^2(M_b^{-1})}$ \\
    \hline
    Constant field & $\grad_x u_0=0$ & Yes & $0$ \\
    Shear $U(x')e_1$ & $\grad_x u_0=0$ & Yes &
    $\tfrac{\eps}{2}\|\grad_{x'}U\|_{L^2}+\cO(\eps^2)$ \\
    Cellular flow & $pU'+\Phi_a U=0$ & No & $o(1)$ \\
    Winding streamlines & $pU'+\Phi_a U=C$, $C>0$ & No & $\cO(\eps)$ (sharp) \\
    3D family \eqref{eq:three-dimensional-nonuniform-family} &
    $\langle Gu_0,\varphi\rangle=0$ & No & $o(1)$ \\
    \hline
  \end{tabular}
\end{table}

\subsection{Constant fields and shear flows}
\label{sec:examples-shear}

For constant $b$, $\rho_\infty^\eps=M_b$ and
$m_\infty^\eps=u_\infty^\eps=u_0=1$ for every $\eps>0$.
Now write $x'=(x_2,\ldots,x_n)$ and take a shear $b(x)=U(x')e_1$ with
$U$ smooth and non-constant. Since $a=U\partial_{x_1}b=0$,
\eqref{eq:exact-uniformity-criterion} gives $u_\infty^\eps=u_0=1$.

The kinetic spatial marginal also satisfies $m_\infty^\eps\equiv1$
for every $\eps>0$. Indeed, translation in $x_1$ preserves the stationary
equation, so uniqueness implies that $\rho_\infty^\eps$ is independent
of $x_1$. Put $v'=(v_2,\ldots,v_n)$ and
$P(x',v')=\int_{\R}\rho_\infty^\eps(x,v)\,dv_1$. Integrating
\eqref{eq:stationary-kfp} in $v_1$ gives
\begin{equation*}
  v'\cdot\grad_{x'}P
  =\eps^{-1}\grad_{v'}\cdot(\grad_{v'}P+v'P),\qquad
  \int_{\T^{n-1}\times\R^{n-1}}P\,dx'\,dv'=1 .
\end{equation*}
This is the stationary equation for the free Langevin process in the
transverse variables. Its unique normalized stationary density is
$P(x',v')=(2\pi)^{-(n-1)/2}e^{-|v'|^2/2}$
\cite[Section~3.1]{HairerPavliotisPeriodicHomogenization2004}.
Integration in $v'$ gives $m_\infty^\eps(x)=1$.

We can now compute the leading kinetic error. With $y=v-b(x)$ and
$y'=(y_2,\ldots,y_n)$, \eqref{eq:intro-corrector} gives
\begin{equation*}
  g[1](x,y)=-\tfrac12 y_1\,y'\cdot\grad_{x'}U(x').
\end{equation*}
Put $w=\phi_\infty^\eps-1-\eps g[1]$. Since $m_\infty^\eps=1$ and
$\Pi g[1]=0$, we have $\Pi w=0$. By \eqref{eq:phi-1} and
\eqref{eq:corrector-cell-problem}, $L g[1]=\cT1$ and
$\cT w-\eps^{-1}Lw=-\eps\cT g[1]$. Testing with $w$ and applying
\eqref{eq:microscopic-transport-bound} and \eqref{eq:gaussian-poincare}
gives, for sufficiently small $\eps$,
\begin{equation*}
  \frac{3}{4\eps}\|\grad_y w\|_{\cH}^2
  \leq\eps\|\cT g[1]\|_{\cH}\|w\|_{\cH},
  \qquad \|w\|_{\cH}\leq\|\grad_y w\|_{\cH}.
\end{equation*}
Since $\cT g[1]$ is a polynomial in $y$ with smooth coefficients, this
bounds $\|\rho_\infty^\eps-M_b(1+\eps g[1])\|_{L^2(M_b^{-1})}$ by
$C_b\eps^2$. The Gaussian identity
$\int_{\R^n}y_1^2(y'\cdot\xi)^2 M(y)\,dy=|\xi|^2$ for
$\xi\in\R^{n-1}$ therefore gives
\begin{equation*}
  \|\rho_\infty^\eps-M_b\|_{L^2(M_b^{-1})}
  =\frac{\eps}{2}\|\grad_{x'}U\|_{L^2(\T^{n-1})}+\cO(\eps^2).
\end{equation*}

\subsection{Planar flows with elliptic stagnation points}
\label{sec:examples-planar}

Corollary~\ref{cor:intro-elliptic} gives a strict local minimum of $u_0$
at each nondegenerate elliptic stagnation point. For the cellular flow in
Figure~\ref{fig:cellular}, we can follow the density from the center to the
boundary of each cell. In $2\pi$-periodic coordinates, the streamfunction
$\psi(x)=\sin x_1\sin x_2$ gives
\begin{equation*}
  b=(-\sin x_1\cos x_2,\cos x_1\sin x_2),\qquad
  a=(\sin x_1\cos x_1,\sin x_2\cos x_2).
\end{equation*}
In each open cell put $H=|\psi|$. The boundary has $H=0$, the center
has $H=1$, and each level $\Gamma_k=\{H=k\}$, $0<k<1$, is a single
closed orbit in the cell. Indeed, $-\log H=-\log|\sin x_1|-\log|\sin x_2|$
is strictly convex there and tends to infinity at the boundary.
Write $u_0=U(H)$ on the regular orbits. By Lemma~\ref{lem:orbit-balance},
\begin{equation*}
  -\frac{U'(k)}{U(k)}=\frac{\Phi_a(k)}{p(k)},\qquad
  \Phi_a(k)=\int_{\Gamma_k}\frac{a\cdot\grad_x H}{|\grad_x H|}\,d\ell,
  \qquad p(k)=\int_{\Gamma_k}|\grad_x H|\,d\ell .
\end{equation*}
The flux constant is zero by testing \eqref{eq:selected-limit-weak}
with a function of $H$ equal to one near the center and zero near the
boundary, extended by zero to the other cells.

On $\Gamma_k$ we have $a\cdot\grad_x H=k(\cos^2 x_1+\cos^2 x_2)$.
Thus the drift correction $-\eps a$ points toward lower values of $H$,
away from the center.
Using $k=|\sin x_1\sin x_2|$, we obtain
\begin{equation*}
  \begin{aligned}
    a\cdot\grad_x H-k|\grad_x H|^2
    &=2k\cos^2 x_1\cos^2 x_2,\\
    |\grad_x H|^2-a\cdot\grad_x H
    &=(1+k)(|\sin x_1|-|\sin x_2|)^2 .
  \end{aligned}
\end{equation*}
Both right-hand sides are nonnegative, and each is positive on an open
arc of $\Gamma_k$. Dividing by $|\grad_x H|$ and integrating gives
$k<\Phi_a(k)/p(k)<1$. Thus $U$ decreases strictly as $k$ increases
toward the center, and $\log U$ extends continuously to $[0,1]$.
Translation by $\pi$ in either coordinate sends $b$ to $-b$ and preserves
$a$. It therefore preserves the space of first integrals and
\eqref{eq:selected-limit-weak}. By uniqueness the four cells have the
same profile $U$. Extending $u_0=U(|\psi|)$ to the whole torus gives
its minimum $U(1)$ at the centers and its maximum $U(0)$ along the
cell boundaries, including the saddle points. Integrating the two bounds
on $\Phi_a/p$ gives
\begin{equation*}
  e^{-1}<\frac{U(1)}{U(0)}
  =\exp\!\left(-\int_0^1\frac{\Phi_a(k)}{p(k)}\,dk\right)<e^{-1/2}.
\end{equation*}

\subsection{A flow with nonzero flux across closed streamlines}
\label{sec:examples-winding-flux}

We give a smooth incompressible flow on $\T^2$ for which the constant $C$
in \eqref{eq:orbit-balance} is positive. In $2\pi$-periodic coordinates
$(x,y)$, let the streamline with label $k$ be the graph $\Gamma_k$ given by
\begin{equation*}
  y=Y(x,k):=k+h(k)\cos x,\qquad h(k)=\tfrac12\sin k.
\end{equation*}
Since $D(x,k):=Y_k(x,k)=1+h'(k)\cos x\geq\tfrac12$ and
$Y(x,k+2\pi)=Y(x,k)+2\pi$, these graphs define a smooth circle-valued
coordinate $k=k(x,y)$. Set
\begin{equation*}
  w(k)=h(k)h'(k)=\tfrac18\sin(2k),\qquad
  \lambda(k)=\sqrt{1+w(k)},\qquad b=\lambda(k)(-k_y,k_x).
\end{equation*}
The field $b$ is smooth and divergence-free. Since $b\cdot\grad k=0$ and
$b_1=-\lambda(k)/D<0$, each $\Gamma_k$ is a single closed orbit winding
once around the torus.

Write $u_0=U(k)$ and take the unit normal $\nu=\grad k/|\grad k|$ pointing
toward increasing $k$. Testing \eqref{eq:selected-limit-weak}
with smooth periodic functions of $k$ gives, by the coarea calculation in
Lemma~\ref{lem:orbit-balance},
\begin{equation*}
  p(k)U'(k)+\Phi_a(k)U(k)=C,\qquad
  p(k)=\int_{\Gamma_k}|\grad k|\,d\ell,\qquad
  \Phi_a(k)=\int_{\Gamma_k}a\cdot\nu\,d\ell .
\end{equation*}
The profile $U$ is periodic and bounded below by a positive constant by
Theorem~\ref{thm:selected-stationary-limit}. Since $p>0$ and $p,\Phi_a$
are smooth, the orbit equation gives a smooth representative of $U$.
Dividing by $pU$ and integrating over one period eliminates $(\log
U)'$ and gives
\begin{equation*}
  C\int_0^{2\pi}\frac{dk}{p(k)U(k)}
  =\int_0^{2\pi}\frac{\Phi_a(k)}{p(k)}\,dk .
\end{equation*}
Thus $C=0$ precisely when $\Phi_a/p$ has zero integral over one period.

Along a trajectory on $\Gamma_k$, differentiating $y=Y(x,k)$ twice
and using $a=(Db)b$ gives $a_2-Y_xa_1=Y_{xx}b_1^2$.
Since $\nu\,d\ell=(-Y_x,1)\,dx$ and $\grad k=(-Y_x,1)/D$, we have
\begin{equation*}
  p(k)=\int_0^{2\pi}\frac{1+Y_x^2}{D}\,dx,\qquad
  \Phi_a(k)=\lambda(k)^2\int_0^{2\pi}\frac{Y_{xx}}{D^2}\,dx .
\end{equation*}
Integration by parts in $x$ and the identity $Y_xD_x=w(k)\sin^2x$ give
\begin{equation*}
  \Phi_a(k)=2\lambda(k)^2\int_0^{2\pi}\frac{Y_xD_x}{D^3}\,dx
  =2(1+w(k))w(k)J(k),\qquad
  J(k):=\int_0^{2\pi}\frac{\sin^2x}{D^3}\,dx .
\end{equation*}
Both $J$ and $p$ are positive and even in $k$, while $w$ is odd. Hence
\begin{equation*}
  \int_0^{2\pi}\frac{\Phi_a(k)}{p(k)}\,dk
  =2\int_0^{2\pi}\frac{J(k)}{p(k)}w(k)^2\,dk>0 .
\end{equation*}
Thus $C>0$. The net flux of $Fu_0-\eps\grad u_0$ across each $\Gamma_k$
in the direction of increasing $k$ is $-\eps C$. If we take $\lambda\equiv1$
on the same streamlines, then $\Phi_a/p=2wJ/p$ is odd and $C=0$.

For $\lambda=\sqrt{1+w}$, we have $\Phi_a(0)=0$, so the orbit equation
gives $U'(0)=C/p(0)>0$. Thus $u_0$ is non-uniform.
To obtain the rate, put $f=Gu_0$, which is smooth since $u_0=U(k)$ is
smooth. Testing \eqref{eq:selected-limit-weak} with smooth periodic
functions of $k$ and using $dx\,dy=D\,dx\,dk$ gives
$\int_0^{2\pi}D(x,k)f(x,Y(x,k))\,dx=0$ for every $k$.
Hence the function $\chi$ defined by
\begin{equation*}
  \chi(x,Y(x,k))=-\frac{1}{\lambda(k)}
  \int_0^x D(t,k)f(t,Y(t,k))\,dt
\end{equation*}
is smooth and periodic in both coordinates. Since $\dot x=-\lambda/D$
along $\Gamma_k$, differentiating this formula along the orbit gives
$b\cdot\grad\chi=f$.
Theorem~\ref{thm:intro-rate} therefore gives the sharp rate $\cO(\eps)$.

\subsection{Three-dimensional examples}
\label{sec:examples-3d}

Write $z=(x_1,x_2)$. Take a smooth planar divergence-free field $b_0(z)$
with acceleration $a_0=(b_0\cdot\grad_z)b_0$ and a smooth first integral
$\varphi_0$ such that
$\alpha_0:=-\int_{\T^2}a_0\cdot\grad_z\varphi_0\,dz\ne0$.
Proposition~\ref{prop:planar-elliptic-nonuniformity} supplies such a
$\varphi_0$ whenever $b_0$ has a nondegenerate elliptic point.
For smooth $\beta\not\equiv0$ and $b_3$, define a field on $\T^3$ by
\begin{equation}
  b(x_1,x_2,x_3)
  =\bigl(\beta(x_3)b_0(x_1,x_2),b_3(x_1,x_2)\bigr).
  \label{eq:three-dimensional-nonuniform-family}
\end{equation}
Since $\beta$ depends only on $x_3$ and $b_3$ depends only on $z$, we have
$\grad_x\cdot b=\beta\,\grad_z\cdot b_0+\partial_{x_3}b_3=0$.
For $\varphi(x)=\varphi_0(z)$, the gradient is
$\grad_x\varphi=(\grad_z\varphi_0,0)$. Thus
$b\cdot\grad_x\varphi=\beta\,b_0\cdot\grad_z\varphi_0=0$, so $\varphi$
is a first integral of $b$.

Let $a=(D_xb)b=(b\cdot\grad_x)b$,
where $b\cdot\grad_x=\beta\,b_0\cdot\grad_z+b_3\partial_{x_3}$.
We then have
\begin{equation*}
  \begin{aligned}
    (a_1,a_2)&=(b\cdot\grad_x)(\beta b_0)
    =\beta^2(b_0\cdot\grad_z)b_0+b_3\beta' b_0
    =\beta^2a_0+b_3\beta' b_0,\\
    a_3&=(b\cdot\grad_x)b_3=\beta\,b_0\cdot\grad_z b_3 \,.
  \end{aligned}
\end{equation*}

As $b_0\cdot\grad_z\varphi_0=0$, it follows that
\begin{equation*}
  a\cdot\grad_x\varphi
  =\beta^2a_0\cdot\grad_z\varphi_0
  +b_3\beta'(b_0\cdot\grad_z\varphi_0)
  =\beta^2a_0\cdot\grad_z\varphi_0 .
\end{equation*}
Integrating first in $z$ and then in $x_3$ yields
\begin{equation*}
  -\int_{\T^3}a\cdot\grad_x\varphi\,dx
  =\alpha_0\int_\T\beta(x_3)^2\,dx_3\ne0 .
\end{equation*}
Proposition~\ref{prop:nonuniform-witness} gives $u_0\not\equiv1$, including
for fields in this family that depend on all three coordinates.

\appendix

\section{Weighted smoothness of the stationary kinetic density}
\label{app:weighted-smoothness}

We prove the weighted regularity of $\phi_\infty^\eps$ used in
Lemma~\ref{lem:stationary-kinetic-smoothness}.
The argument is for fixed $\eps>0$, and its constants need not be
uniform in $\eps$.

\begin{proof}[Proof of Lemma~\ref{lem:stationary-kinetic-smoothness}
  for $\phi_\infty^\eps$]
  We rescale the velocity to apply the results of Hairer and
  Pavliotis~\cite[Section~3.1]{HairerPavliotisPeriodicHomogenization2004}.
  Let $\xi$ denote their velocity variable, and let $\tau,\sigma>0$
  be the relaxation and noise parameters. Their generator is
  \begin{equation*}
    L_{\mathrm{HP}}
    =
    \frac1{\sqrt\tau}
    \left(
      \xi\cdot\grad_x+b(x)\cdot\grad_\xi
    \right)
    +
    \frac1\tau
    \left(
      -\xi\cdot\grad_\xi+\frac{\sigma^2}{2}\Delta_\xi
    \right).
  \end{equation*}
  We choose
  \begin{equation*}
    \tau=\eps,\qquad
    \sigma=\sqrt{2\eps},
    \qquad
    \xi=\sqrt\eps\,v.
  \end{equation*}
  For a smooth test function $f=f(x,v)$, set
  $\Phi(x,\xi)=f(x,\xi/\sqrt\eps)$. Then
  \begin{equation*}
    \grad_\xi \Phi=\frac1{\sqrt\eps}\grad_vf,
    \qquad
    \Delta_\xi \Phi=\frac1\eps\Delta_vf,
  \end{equation*}
  and therefore, with $\xi=\sqrt\eps\,v$,
  \begin{equation*}
    L_{\mathrm{HP}}\Phi(x,\xi)
    =
    v\cdot\grad_xf(x,v)
    +
    \frac1\eps(b(x)-v)\cdot\grad_vf(x,v)
    +
    \frac1\eps\Delta_vf(x,v).
  \end{equation*}
  They prove that $L_{\mathrm{HP}}$ has a unique smooth invariant
  probability density, which we denote by $\rho_{\mathrm{HP}}^\eps$
  for the chosen parameters.
  The change of variables has Jacobian $d\xi=\eps^{n/2}\,dv$, so the
  invariant densities are related by
  \begin{equation*}
    \rho_\infty^\eps(x,v)
    =
    \eps^{n/2}
    \rho_{\mathrm{HP}}^\eps(x,\sqrt\eps\,v).
  \end{equation*}
  Hence \eqref{eq:stationary-kfp}, the adjoint equation of the
  rescaled generator, has a unique normalized stationary density.

  Their Theorem~3.1 gives, for every $\delta\in(0,2\sigma^{-2})=(0,\eps^{-1})$,
  \begin{equation*}
    \rho_{\mathrm{HP}}^\eps(x,\xi)
    =
    e^{-\delta|\xi|^2/2}g_\delta(x,\xi),
  \end{equation*}
  where $g_\delta$ is smooth and periodic in $x$, and all its mixed
  derivatives decay rapidly in $\xi$, uniformly in $x$.
  We choose $\delta=\nu/\eps$, with some fixed $\nu\in(1/2,1)$.
  Then
  \begin{equation*}
    \rho_\infty^\eps(x,v)
    =
    \eps^{n/2}
    e^{-\nu|v|^2/2}
    g_{\nu/\eps}(x,\sqrt\eps\,v).
  \end{equation*}
  The Schwartz seminorms of $g_{\nu/\eps}$ may depend on $\eps$.
  Passing to our centered variable $y=v-b(x)$, we obtain
  \begin{equation*}
    \rho_\infty^\eps(x,b(x)+y)
    =
    \eps^{n/2}
    e^{-\nu|b(x)+y|^2/2}
    g_{\nu/\eps}\bigl(x,\sqrt\eps\,(b(x)+y)\bigr).
  \end{equation*}
  Since $b$ is smooth and bounded, differentiation in $x$ and $y$
  produces polynomial factors in $y$ and derivatives of
  $g_{\nu/\eps}$, with coefficients bounded for fixed $\eps$.
  After division by $M(y)$ as in \eqref{eq:approx-1}, for each pair
  of multi-indices $\alpha,\beta$ there are $C_{\eps,\alpha,\beta}>0$
  and $K\geq0$ such that
  \begin{equation*}
    \bigl|\partial_x^\alpha\partial_y^\beta\phi_\infty^\eps\bigr|^2M(y)
    \leq C_{\eps,\alpha,\beta}(1+|y|)^K
    \exp\left(-\nu|b(x)+y|^2+\frac12|y|^2\right).
  \end{equation*}
  Since $\nu>1/2$, Young's inequality gives
  \begin{align*}
    -\nu|b(x)+y|^2+\frac12|y|^2
    &=-\left(\nu-\frac12\right)|y|^2-2\nu b(x)\cdot y-\nu|b(x)|^2\\
    &\leq-\frac12\left(\nu-\frac12\right)|y|^2+C_{b,\nu}.
  \end{align*}
  This Gaussian bound is integrable with every polynomial weight, so
  \begin{equation*}
    (1+|y|)^N
    \partial_x^\alpha\partial_y^\beta\phi_\infty^\eps
    \in
    L^2(\T^n\times\R^n;M(y)\,dx\,dy)
  \end{equation*}
  for every $N\geq0$ and $\alpha,\beta\in\mathbb{N}_0^n$.
  Therefore, $\phi_\infty^\eps\in\cS_M$.
\end{proof}

\printbibliography

\end{document}